\documentclass[11pt]{article}
\usepackage[margin=1in]{geometry}
\usepackage{amsmath,amssymb,amsthm,mathtools}
\usepackage{enumitem}
\usepackage{booktabs,longtable}
\usepackage{tikz}
\usetikzlibrary{positioning,arrows.meta}
\usepackage[hidelinks]{hyperref}

\newcommand{\gensymmetric}{F}
\numberwithin{equation}{section}
\newtheorem{theorem}{Theorem}[section]
\newtheorem{conjecture}[theorem]{Conjecture}
\newtheorem{lemma}[theorem]{Lemma}
\newtheorem{proposition}[theorem]{Proposition}
\newtheorem{corollary}[theorem]{Corollary}
\theoremstyle{definition}
\newtheorem{definition}[theorem]{Definition}
\newtheorem{example}[theorem]{Example}
\newtheorem*{definition*}{Definition}
\theoremstyle{remark}
\newtheorem{remark}[theorem]{Remark}
\newtheorem*{remark*}{Remark}

\newcommand{\OO}{\mathcal O}
\newcommand{\PP}{\mathcal P}
\newcommand{\cQ}{\mathcal Q}
\newcommand{\cH}{\mathcal H}
\newcommand{\Hp}{\mathcal H_+}
\newcommand{\chains}{\mathcal F}
\newcommand{\one}{\mathbf 1}
\newcommand{\Ht}{\widetilde H}
\newcommand{\fq}{\mathbb F_Q}
\newcommand{\Z}{\mathbb Z}
\newcommand{\N}{\mathbb N}
\newcommand{\QQ}{\mathbb Q}
\newcommand{\wt}{\operatorname{wt}}
\newcommand{\Ga}[2]{\genfrac{[}{]}{0pt}{}{#1}{#2}_{Q}}
\newcommand{\sbinom}[2]{\genfrac{[}{]}{0pt}{}{#1}{#2}}
\newcommand{\std}{\mathrm{std}}
\newcommand{\Lstd}{L_\bullet^{\std}}
\newcommand{\PF}{\mathcal{PF}_+}

\DeclareMathOperator{\ch}{ch}
\DeclareMathOperator{\ev}{ev}
\DeclareMathOperator{\End}{End}
\DeclareMathOperator{\Mat}{Mat}
\DeclareMathOperator{\vol}{vol}
\DeclareMathOperator{\ex}{ex}
\DeclareMathOperator{\Adm}{Adm}
\DeclareMathOperator{\val}{val}
\DeclareMathOperator{\tr}{tr}
\DeclareMathOperator{\Av}{Av}
\DeclareMathOperator{\Hom}{Hom}

\newcommand{\goodbar}[1]{\hspace{2.3pt}\kern0.4pt%
  \overline{\kern-2.3pt#1\kern-0.4pt}\kern0.4pt}

\title{Delta Operators from Counting Lattices}
\author{%
Erik Carlsson\\[2pt]
{\small Department of Mathematics, University of California, Davis}\\
{\small\texttt{ecarlsson@ucdavis.edu}}
\and
Alexei Oblomkov\\[2pt]
{\small Department of Mathematics and Statistics, University of Massachusetts, Amherst}\\
{\small\texttt{oblomkov@math.umass.edu}}}
\date{December 2026}

\begin{document}
\maketitle

\begin{abstract}
We introduce a spanning family of symmetric functions $\mathcal Q_x$
of degree $n$ over $\mathbb Q(q)[[t]]$, indexed by the standard basis
elements $T_x$ of the positive affine Hecke algebra.
Here $x$ ranges over the extended affine permutations with positive window.
We prove that multiplication of $T_x$ by a symmetric Bernstein polynomial
$f(Y)$ corresponds to applying $\Delta_f$ to
$\mathcal{Q}_x$,
where $\Delta_f$ are the Delta operators of
Bergeron, Garsia, Haiman, and Tesler.
We then show that the $\mathcal{Q}_x$ extend several interesting families
of symmetric functions including the Hikita polynomials, 
and by varying or summing over these inputs into $\Delta_f$,
we obtain versions of shuffle-type theorems and polygraph characters
expressed in terms of matrix elements of multiplication by $f(Y)$
in the $T_x$ basis. Grouping these coefficients by $S_n$-orbits gives positive formulas
for the shuffle theorem and for polygraph characters,
which we use to conjecture a
parabolic Pieri rule that would extend the schedules 
form of the shuffle theorem
to $\Delta_{e_j}e_n$.
The proof is based on counting lattices over $F=\fq((z))$,
through which a critical weight $q^{-\ex_{\nu}(v,w)}$
that enters the definition of
$\mathcal{Q}_x$ appears as the Haar volume of the set of elements
of an Iwahori double coset in $\mathrm{GL}_n(F)$ that map
one fixed chain of lattices into another.
\end{abstract}

\setcounter{tocdepth}{2}
\tableofcontents

\section{Introduction}\label{sec:intro}

The modified Macdonald polynomials $\tilde H_\mu(X;q,t)$
of Garsia and Haiman \cite{garsia1993graded,GHT} are a renormalization of
Macdonald's symmetric functions \cite{Mac},
which were shown to measure the Frobenius character of
the Procesi bundle on
the Hilbert scheme of points in
the plane in Haiman's proof of the
$n!$
theorem \cite{HaimanJAMS}.
Haglund, Haiman and Loehr later gave a combinatorial formula for their monomial coefficients \cite{haglund2005combinatorial} 
in terms of
certain statistics on fillings of $\mu$.
In \cite{Bergeron99identitiesand},
Bergeron, Garsia, Haiman and Tesler
introduced the operators $\Delta_f$
defined in \eqref{eq:delta-definition},
which are indexed by
symmetric functions $f$ and act diagonally on the basis $\tilde H_\mu$ with
eigenvalues determined by $f$ and the cells of $\mu$. In degree $n$, the
operator $\nabla$ coincides with $\Delta_{e_n}$.

The shuffle conjecture of
Haglund, Haiman, Loehr, Remmel and Ulyanov
\cite{HaglundHaimanLoehrRemmelUlyanov05} expressed
$\nabla e_n$ as a sum over
parking functions weighted by the area and dinv
statistics. It was first proved, together with
its compositional refinement \cite{haglund2012compositional}, in
\cite{carlsson2015proof}.
Haglund, Remmel and Wilson \cite{haglund2018delta}
proposed two generalizations to $\Delta'_{e_k}e_n$, where $\Delta'_f$ is a
slight variant of $\Delta_f$. These are the rise version, in terms of parking functions
with decorated double rises, and the
valley version, in terms of decorated
contractible valleys. Both reduce to the shuffle theorem when $k=n-1$. The
rise version was proved by D'Adderio and Mellit \cite{dadderio2022compositional}
and, in an extended form, by Blasiak, Haiman, Morse, Pun and Seelinger
\cite{blasiak2023extended}. The valley version was proved
only recently, by
Bai, Gu, Lin, Qiu and Zhang \cite{bai2026theta}.

By a theorem of Haiman \cite{HaimanVan}, $\nabla e_n$ is the bigraded
Frobenius character of the ring of diagonal coinvariants $DR_n$, and the
combinatorics of the shuffle theorem has a partial
geometric explanation
in the cell
decompositions of affine Springer fibers \cite{KazhdanLusztig88},
introduced by
Lusztig and
Smelt \cite{LusztigSmelt91}. They found
an affine paving of the affine Springer fiber
in the affine Grassmannian of a homogeneous element of slope $m/n$ with $m,n$
coprime, a space closely related to the compactified Jacobian of the curve
$x^m=y^n$ \cite{Laumon06}.
Gorsky and Mazin
\cite{GorskyMazin2013,GorskyMazin13a} indexed its cells by rational Dyck paths
and related their dimensions to the $q,t$-Catalan numbers. Hikita
\cite{Hikita14} computed the homology of the corresponding fibers in the affine
flag variety, whose cells are indexed by parking functions, obtaining bigraded
$S_n$-modules whose Frobenius characters are given by the formulas of
\cite{HaglundHaimanLoehrRemmelUlyanov05} and their rational generalizations.
Gorsky, Mazin and Vazirani \cite{gorsky2014rational} described this indexing
in terms of affine permutations, and connected the combinatorics of rational slope parking functions to these cells through a pair of combinatorial bijections.

On the representation-theoretic side, Oblomkov
and Yun \cite{OblomkovYun16} realized the finite-dimensional representations of
the rational Cherednik algebra on the cohomology of homogeneous affine Springer
fibers, among them the quotient of $DR_n$ found by Gordon \cite{Gordon03}, and
Gorsky, Kivinen and Oblomkov \cite{gorsky2025sheaf} related the homology of
affine Springer fibers to sheaves on the Hilbert scheme of points. At $t=0$,
the Delta conjecture has a similar interpretation in terms of the
$\Delta$-Springer varieties of Griffin, Levinson and Woo
\cite{griffin2024springer}.
In our earlier work \cite{carlsson2018affine}, the present authors
constructed an action of $DR_n$ on the equivariant Borel-Moore homology of the
affine flag variety, given explicitly by the left and right actions of the
extended affine Weyl group together with multiplication by Chern classes. To first order this agrees with the Cherednik algebra action,
but it has a second grading recovering the $t$-statistic.
A geometric filtration
by closed subspaces recovers the descent order of Garsia and Stanton
\cite{garsia1984group}, whose leading terms gave
an explicit monomial basis of $DR_n$, and a
new proof of the shuffle theorem.

In these homological formulations, $q$ and $t$ enter as gradings.
In this paper we take a different point of view, in which $q^{-1}$ is
the cardinality of a finite field and $t$ records the colength of a lattice.
While seeking a proof of the Hecke trace formula for the characters of
certain vector bundles on the Hilbert scheme (Theorem~\ref{thm:hcpm}),
we arrived at a considerably more general interpretation of the Delta
operators in terms of lattice counting. Roughly speaking, given any matrix
$X$ over $\fq[[z]]$, we associate to it a symmetric function by counting
chains of $X$-stable lattices. Applying $\Delta_f$ amounts to replacing the
stability condition by a weighted incidence condition between two chains,
with weights determined by $f$ through the affine Hecke algebra.
It is the generality of this interpretation, allowing arbitrary matrices
$X$, that ultimately makes it possible to prove the trace formula.

Interpreting combinatorial formulas through point counts over $\mathbb{F}_{Q}$
has a long history. 
Indeed, this is how
Hall-Littlewood polynomials arise in the first place: Macdonald
\cite{Mac} obtains them from the Hall algebra of finite modules over a
discrete valuation ring with residue field $\mathbb{F}_Q$, with the
Hall-Littlewood parameter equal to $Q^{-1}$.
In a related direction, Hausel,
Letellier and Rodriguez-Villegas \cite{hausel2011arithmetic} conjectured a
formula for the cohomology of character varieties in terms of $\tilde H_\mu$,
and checked its $E$-polynomial specialization by counting points over finite
fields. Subsequently, Mellit \cite{MellitFlags} reduced the
problem to counting parabolic vector bundles with nilpotent endomorphisms.
Carrying out this count on $\mathbb{P}^1$, he found that $\tilde H_\mu$ is a
weighted count of $\mathbb{F}_Q$-points of the affine Springer fiber of a
constant nilpotent matrix of Jordan type $\mu'$.

Point counts also underlie the
elliptic Hall algebra, whose action on symmetric functions
\cite{shiff2011elliptic,shiff2013elliptic} includes the operators appearing in
the rational shuffle theorem, and which arises from the Hall algebra of
coherent sheaves on an elliptic curve over a finite field \cite{burban2012hall}.
They appear as well in harmonic analysis on $p$-adic groups, where orbital
integrals are weighted point counts of affine Springer fibers
\cite{yun2015orbital}: Kivinen and Tsai \cite{kivinen2022shalika} computed the
Shalika germs of tamely ramified regular semisimple elements of $GL_n$ by degenerating the action
of the elliptic Hall algebra on the Fock space, leading
to a presentation of the nabla operator at $t=1$. The second author
extended the results of Kivinen and Tsai to semisimple elements without
the assumption of tame ramification \cite{Oblomkov26a} and developed a
theory extending these results to the nabla operator at general $q,t$
\cite{Oblomkov26b}.

\subsection{Affine permutations and the affine Hecke algebra}\label{sec:intro-hecke}

We recall enough to state the results, leaving
the full conventions in
Sections~\ref{windows} and~\ref{heckebg}. Let $W=W_n$ be the extended affine
symmetric group whose elements are the bijections $x:\Z\to\Z$ with
$x(i+n)=x(i)+n$. The product is composition, and $x$ is determined by its window
$[x(1),\ldots,x(n)]$. The length of $x$ is the number of inversions in one
period,
\[
 \ell(x)=\#\{(i,j)\in\{1,\ldots,n\}\times\Z:\ i<j,\ x(i)>x(j)\},
\]
and its degree is $d(x)=\frac1n\sum_{i=1}^n(x(i)-i)\in\Z$. The rotation
$\rho(i)=i+1$ has length zero, and $\rho^n$ is central. Let
\[
 W_+=\{x\in W:\ x(i)\ge1\ \text{for}\ 1\le i\le n\}
\]
be the monoid of affine permutations with positive window. On $W_+$, 
the degree
is nonnegative, and there are finitely many elements of each degree.

Let $\cH$ be the affine Hecke algebra over $\QQ(q)$ with basis $\{T_w\}_{w\in W}$
and relations
\[
 T_uT_v=T_{uv}\ \ \text{if}\ \ \ell(uv)=\ell(u)+\ell(v),\qquad
 (T_s-q^{-1})(T_s+1)=0
\]
for each affine simple reflection $s$. For $h\in\cH$ we write $[T_w]h$ for the
coefficient of $T_w$ in $h$. The Bernstein elements $Y_1,\ldots,Y_n\in\cH$
commute, and for every symmetric polynomial $f\in\QQ[z_1,\ldots,z_n]^{S_n}$ the
element $f(Y)=f(Y_1,\ldots,Y_n)$ is central. For instance, 
with our normalization
(Section~\ref{heckebg}), $e_n(Y)=q^{\binom n2}T_{\rho^n}$ and, for $n=2$,
\[
 e_1(Y)=q\,T_{[3,2]}+q\,T_{[1,4]}+(q-1)\,T_{[2,3]} .
\]
The \emph{positive Hecke algebra} $\Hp$ is the span of $\{T_w:w\in W_+\}$.
It is a subalgebra, and it contains 
$f(Y)$ for every symmetric polynomial $f$.

\subsection{The symmetric functions \texorpdfstring{$\cQ_x$}{Q\_x}}\label{sec:intro-Q}

Given a partition $\nu=(\nu_1,\ldots,\nu_s)\vdash n$,
divide $\{1,\ldots,n\}$ into consecutive
blocks of sizes $\nu_1,\ldots,\nu_s$ and extend the blocks periodically to $\Z$.
For $m\in\Z$ let $\lfloor m\rfloor_\nu$ be the first integer of the block
containing $m$. Then $\lfloor m\rfloor_{(1^n)}=m$, while $\lfloor
m\rfloor_{(n)}$ is the largest integer $\le m$ congruent to $1$ modulo $n$. Let
$S_\nu\subseteq S_n\subseteq W$ be the Young subgroup preserving the blocks,
and write ${}^\nu W_+$ for the set of shortest length representatives of the cosets
$S_\nu\backslash W_+$. Equivalently, $v\in{}^\nu W_+$ when $v^{-1}$ is
increasing on each block. For positive windows $v,w\in W_+$ write
\[
 w\sqsupseteq_\nu v\quad\text{if}\quad w(i)\ge\lfloor v(i)\rfloor_\nu\
 \text{for}\ 1\le i\le n,
\]
and define
\begin{equation}
\label{ex-definition}
 \ex_\nu(v,w)=
 \#\{(i,j)\in\{1,\ldots,n\}\times\Z:\ i<j,\ \lfloor v(i)\rfloor_\nu\le w(j)<w(i)\}.
\end{equation}

This statistic, which is central to this paper, counts the inversions $(i,j)$ of $w$ with $w(j)$ not below the
block of $v(i)$. It arises in the orbit count of
Lemma~\ref{lem:iwahori-orbit-count}: $Q^{\ex_\nu(v,w)}$ is the number of
$\fq$-points in the intersection of a Schubert cell with a set of chains
containing a fixed chain, and $w\sqsupseteq_\nu v$ is the condition for this
intersection to be nonempty. We can now define the symmetric functions $\cQ_x$.

\begin{definition*}
For $x\in W_+$ let $\cQ_x$ be the symmetric function of degree $n$
with coefficients in $\QQ(q)[[t]]$ given by
\begin{equation}\label{eq:Q-combinatorial}
 \cQ_x =
 \sum_{\nu\vdash n} \omega m_\nu
 \sum_{v\in{}^\nu W_+}t^{d(v)}
 \sum_{\substack{w\in W_+\\w\sqsupseteq_\nu v}}
 q^{\ell(x)-\ex_\nu(v,w)}[T_w](T_vT_x),
\end{equation}
where $\omega m_\nu$ is the forgotten symmetric function, the Hall dual of
$e_\nu$. Equivalently, $\langle\cQ_x,e_\nu\rangle$ is the inner sum over $v$
and $w$.
\end{definition*}

Each coefficient of $t^d$ is a finite sum: there are finitely many $v\in W_+$
of degree $d$, and $T_vT_x$ is a finite combination of $T_w$'s. In the simplest
cases the definition can be evaluated by hand. 
Two special cases
illustrate the inputs used in Sections~\ref{sec:polygraph-characters}
and~\ref{sec:consequences-shuffle}. Using \eqref{Q:specializations}, we have
\[
 \cQ_{\mathrm{id}}=\frac{e_1^n}{(1-t)^n},\qquad
 \cQ_\rho=\frac{e_n}{1-t}.
\]
See Example \ref{ex:rank-two-hecke} for further
calculations in rank 2.

\subsection{Delta operators from Hecke coefficients}\label{sec:intro-main}

We use the modified Macdonald polynomials and the Delta operators in the
normalization $\Delta_f\Ht_\mu=f[B_\mu]\Ht_\mu$, where $B_\mu=\sum q^{j-1}t^{i-1}$
over the cells $(i,j)$ of $\mu$ (Section~\ref{symbg}). On symmetric functions
of degree $n$ with coefficients in $\QQ(q)[[t]]$, $\Delta_f$ is a well-defined
$\QQ(q)[[t]]$-linear operator (Remark~\ref{rem:ground-ring}).

\begin{theorem}
\label{thm:coset}
For each symmetric polynomial $f$ in $n$ variables, $\Delta_f$ is the
unique linear operator on degree-$n$ symmetric functions over
$\mathbb Q(q)[[t]]$ such that, for every $x\in W_+$,
\begin{equation}\label{eq:coset-action}
 \Delta_f\mathcal Q_x
 =\sum_{y\in W_+}q^{\ell(x)-\ell(y)}
       [T_y](f(Y)T_x)\,\mathcal Q_y .
\end{equation}
\end{theorem}

Uniqueness holds because the $\cQ_x$ span the symmetric functions of degree
$n$ (Section~\ref{coeffproof}). 
Showing the existence of any operator satisfying those relations 
is the most difficult part of the theorem: the
equations \eqref{eq:coset-action}, one for each $x\in W_+$, form an
overdetermined system, and it is not at all clear a priori that any operator
satisfies them.

Let $\Phi$ be the $\QQ(q)$-linear map from $\Hp$ to the space of
degree-$n$ symmetric functions over $\QQ(q)[[t]]$ defined by
\[
 \Phi(T_x)=q^{-\ell(x)}\cQ_x,\quad x\in W_+.
\]
Multiplying \eqref{eq:coset-action} by $q^{-\ell(x)}$ and rewriting
Theorem~\ref{thm:coset} gives
\begin{equation}\label{eq:intertwiner}
 \Phi\bigl(f(Y)\,h\bigr)=\Delta_f\,\Phi(h)
 \quad
 \text{for all }h\in\Hp
 \text{ and all symmetric }f.
\end{equation}
In other words, $\Phi$ is a homomorphism of modules over the polynomial
part of the center of $\cH$,
which acts on symmetric functions through $f(Y)\mapsto\Delta_f$. At
$q=Q^{-1}$ the map $\Phi$ has a geometric meaning: $\Phi(h)$ is the integral of
$h$ against a generating function of lattice chains (Section~\ref{sec:strategy}),
and $\cQ_x$ is the mean value of that generating function on the double coset
$I\dot xI$.

The first consequence is the simplest case $f=e_n$.

\begin{corollary}\label{cor:nabla-shift}
Let $\rho(i)=i+1$. For every $x\in W_+$ and $k\ge0$,
\[
 \nabla^k\mathcal Q_x=q^{k\binom{n}{2}}\mathcal Q_{x\rho^{kn}} .
\]
In particular, one application of $\nabla$ adds $n$ to each entry of
the window of $x$ and multiplies the resulting function by $q^{\binom{n}{2}}$.
\end{corollary}
\begin{proof}
Take $f=e_n$ in Theorem~\ref{thm:coset}, so $\Delta_f=\nabla$.
By the Bernstein normalization, $e_n(Y)=q^{\binom{n}{2}}T_{\rho^n}$.
Since $\rho^n$ is central of length zero, the product has the single
endpoint $x\rho^n$, of length $\ell(x)$. Iterating gives the formula.
\end{proof}

\begin{corollary}
\label{cor:coset-window}
For $x\in W_+$ and $\nu\vdash n$,
\begin{equation}\label{eq:coset-window}
 \langle\Delta_f\mathcal Q_x,e_\nu\rangle
 =\sum_{v\in{}^\nu W_+}t^{d(v)}
 \sum_{\substack{w\in W_+\\w\sqsupseteq_\nu v}}
 q^{\ell(x)-\ex_\nu(v,w)}[T_w](f(Y)T_vT_x).
\end{equation}
\end{corollary}
\begin{proof}
Pair \eqref{eq:coset-action} with $e_\nu$ and substitute
\eqref{eq:Q-combinatorial} for each $\langle\mathcal Q_y,e_\nu\rangle$.
The factors $q^{-\ell(y)}$ and $q^{\ell(y)}$ cancel.
For fixed $v,w$ the incidence factor is independent of $y$, and
\[
 \sum_y[T_y](f(Y)T_x)[T_w](T_vT_y)
 =[T_w]\bigl(T_v(f(Y)T_x)\bigr)=[T_w](f(Y)T_vT_x)
\]
by centrality. This gives \eqref{eq:coset-window}.
\end{proof}

\subsection{Extension to pointwise operators}\label{sec:intro-pointwise}

To prove Theorem~\ref{thm:coset}, we regard the Hecke algebra as functions on
$I\backslash G/I$ and formulate a stronger, pointwise statement, valid for all
matrices with entries in $\OO$. We then recover \eqref{eq:coset-action} by
averaging over the double cosets $IxI$, $x\in W_+$. We briefly\
summarize the definitions, 
leaving the full explanation in Sections~\ref{sec:lattices} and~\ref{sec:counts}.

Fix a prime power $Q$, specialize $q=Q^{-1}$, and let
$\OO=\fq[[z]]$, $F=\fq((z))$, and $G=\mathrm{GL}_n(F)$.
Write $G_+=G\cap\Mat_n(\OO)$. Its elements send $\OO^n$ into itself,
so $G_+$ is closed under multiplication.
For each composition $\nu=(\nu_1,\ldots,\nu_s)$
of $n$, we have the space of periodic chains
\begin{equation}
\label{eq:partialflag}
\chains_\nu=\left\{
L_0\supset L_1\supset\cdots\supset L_s=zL_0:
\dim_{\fq}(L_{i-1}/L_{i})=\nu_i,\ 1\leq i \leq s
\right\}
\end{equation}
where each $L_i$ is a \emph{lattice}, meaning an
$\OO$-submodule $L\subset F^n$ for which
$L \cap \OO^n$ has finite index in both $L$ and $\OO^n$.
We will write $L_\bullet\subseteq M_\bullet$ if
$L_i\subseteq M_i$ for every $i$, and we let
$G$ act on $\chains_\nu$ by acting on
each lattice $L_i$.
Fix compatible standard chains based at $\OO^n$ with
stabilizers
\begin{equation}
    P_\nu=\ev_{z=0}^{-1} \goodbar{P}_\nu,\quad
    \ev_{z=0} : G(\OO)\rightarrow G(\fq).
\end{equation}
Here $\goodbar{P}_\nu\subset G(\fq)$ is the standard
parabolic subgroup containing the lower-triangular Borel
$B\subset G(\fq)$
so that $I=P_{(1^n)}$ is the standard Iwahori subgroup.
The chains of type $\nu$ then form a discrete space $G/P_\nu$, since
$P_\nu$ is open, so the action is continuous.

We normalize the Haar measure on $G$ by $\vol(I)=1$, so that
$T_w=\one_{I\dot wI}$. Since $I$ preserves $\OO^n$, the double coset
$I\dot wI$ lies in $G_+$ exactly when $\dot w\OO^n\subseteq\OO^n$,
or equivalently $w\in W_+$ by the window convention of
Section~\ref{windows}. Thus a Hecke function is supported on $G_+$
if and only if it belongs to the span of $\{T_w:w\in W_+\}$.
This span is the positive Hecke algebra. For each $\mu$ we write
$a_\mu=\one_{P_\mu}/\vol(P_\mu)$.

Now we define the weight of a pair of chains. For $L_\bullet=hP_\nu$,
$M_\bullet=kP_\nu$ and $k^{-1}h\in I\dot wI$, we set
\begin{equation}\label{eq:weight-hecke}
 \wt_f(L_\bullet,M_\bullet)
 =\int_{k^{-1}hP_\nu} f(Y)(v)\,dv
 =[T_w]\bigl(f(Y)*\one_{P_\nu}\bigr).
\end{equation}
The weight depends only on the relative position of the two chains. For $f=1$ it is
the indicator of $L_\bullet=M_\bullet$, while 
for $f=e_j$ it is supported on pairs
with $L_i\subseteq M_i\subseteq z^{-1}L_i$ (Section~\ref{sec:weights}).

Now let
$\chains_\nu^+=\{L_\bullet \in \chains_{\nu}: L_0\supseteq \OO^n\}$,
and for any $L_\bullet \in \chains_\nu^+$ set
$d(L_\bullet)=\dim_{\fq}(L_0/\OO^n)$.
For each $X\in\Mat_n(\OO)$,
we define a homogeneous symmetric function of degree $n$ with coefficients in
$\mathbb{Q}[[t]]$ by requiring that for every $\nu\vdash n$,
\begin{equation}\label{eq:chain-sum}
 \langle\PP_f(X),e_\nu\rangle=
 \sum_{\substack{L_\bullet,M_\bullet\in\chains_\nu^+\\
                  XL_\bullet\subseteq M_\bullet}}
 t^{d(L_\bullet)}\,\wt_f(L_\bullet,M_\bullet).
\end{equation}
For $f=1$, the weight is the indicator function of
$L_\bullet=M_\bullet$, so that $\PP=\PP_1$ is the
$t$-weighted count of $X$-stable chains $L_\bullet$.

For $X\in\Mat_n(\OO)$ and a source
chain $L_\bullet$, let
$C_X(L_0)$ be the largest $X$-stable lattice contained in $L_0$ and
containing $\OO^n$.  We call $L_\bullet$ \emph{primitive} if
$C_X(L_0)=\OO^n$.  This is an open condition on the source chain, and we
write a superscript $\circ$ for the primitive contribution, defined by
\begin{equation}\label{eq:primitive-count}
 \langle\PP_f^\circ(X),e_\nu\rangle=
 \sum_{\substack{L_\bullet,M_\bullet\in\chains_\nu^+\\
           XL_\bullet\subseteq M_\bullet,\ C_X(L_0)=\OO^n}}
 t^{d(L_\bullet)}\,\wt_f(L_\bullet,M_\bullet).
\end{equation}
At $f=1$ the primitive count is of
the form $\PP^\circ(X)=F(\goodbar{X})$
where $\goodbar{X}$ is the evaluation at $z=0$,
since only $L_0=\OO^n$ is primitive among the $X$-stable chains,
and by Lemma~\ref{lem:primitive-criterion} below. 
For $V=\OO^n/z\OO^n$
and $A\in\End(V)$, the flag vector $F(A)$ is defined by
\begin{equation}\label{eq:flag-vector}
 \langle F(A),e_\nu\rangle=F_\nu(A)
 =\#\left\{V=V_0\supset\cdots\supset V_s=0:
 \begin{array}{l}
 \dim(V_{i-1}/V_i)=\nu_i,\\
 AV_i\subseteq V_i\text{ for all }i
 \end{array}\right\}.
\end{equation}
For nilpotent $A$, the function $\omega F(A)$, where $\omega$ is the involution
of Section~\ref{symbg}, is the generating function of $A$-stable flags studied
by Mellit \cite[\S2.6]{MellitFlags}.
For example $\PP(0)=F(0)\prod_{i=0}^{n-1}(1-Q^it)^{-1}$, where
$\langle F(0),e_\nu\rangle$ is the number of partial flags of type $\nu$ in
$\fq^n$ (Lemma~\ref{lem:counts-basic}).

To get a feeling for primitivity, suppose that $\goodbar{X}$ is split regular
semisimple and that $e_1,\ldots,e_n\in\OO^n$ lift an eigenbasis. Then
primitivity says exactly that $z^{-1}e_i\notin L_0$ for every $i$. In the
unramified affine Springer setting this is the open condition defining
$U_k=Z_k\setminus\bigcup_i Z_k^i$ in \cite{carlsson2021gkm}.

Our main pointwise result is the following.

\begin{theorem}
\label{main}
For every symmetric polynomial $f$ in $n$ variables,
we have
\begin{equation}\label{eq:main-pointwise}
 \PP_f(X)=\Delta_f\PP(X),
 \quad
 \PP_f^\circ(X)=\Delta_f\PP^\circ(X)
                              =\Delta_f F(\goodbar{X})
\end{equation}
for every $X\in\Mat_n(\OO)$. Moreover, $\Delta_f$ is the unique operator on degree-$n$ symmetric functions satisfying either relation
for all $X$.
\end{theorem}

The second identity has a striking feature: the primitive count, which a
priori depends on $X$ and on the lattices above $\OO^n$, depends only on the
reduction $\goodbar{X}$, and it is obtained from the finite flag count
$F(\goodbar X)$ by applying $\Delta_f$. Example~\ref{ex:rank-two-pointwise}
verifies this by hand for $n=2$ and $f=e_1$.
The connection of this property with primitivity 
is made precise in Lemma \ref{lem:fixed-lattice}.

\begin{corollary}\label{cor:regular-nilpotent}
For every lift $X\in\Mat_n(\OO)$ of a regular nilpotent endomorphism
of $V$ and every symmetric polynomial $f$ in $n$ variables,
\[
 \PP_f^\circ(X)=\Delta_f e_n.
\]
\end{corollary}
\begin{proof}
A regular nilpotent endomorphism has a unique invariant subspace of
each dimension, and these subspaces form a chain. Thus
$F_\nu(\goodbar X)=1$ for every $\nu\vdash n$. Since
$\langle e_n,e_\nu\rangle=\langle h_n,h_\nu\rangle=1$, we have
$F(\goodbar X)=e_n$. The result follows from Theorem~\ref{main}.
\end{proof}

For $f=e_n^k$ the central element is
$e_n(Y)^k=q^{k\binom n2}\one_{z^k I}$. The only target of nonzero
weight is $M_\bullet=z^{-k}L_\bullet$. We obtain the following
pointwise characterization.
\begin{corollary}
\label{cor:nabla-pointwise}
For every $k\ge1$, $\nabla^k$ is determined in degree $n$ by
\[
 \nabla^k\PP(X)=q^{k\binom n2}\PP(z^kX)
\]
for $X\in\Mat_n(\OO)$.
In the primitive version one sums the $z^kX$-stable chains on the right
whose source has $C_X(L_0)=\OO^n$.
\end{corollary}

\subsection{Combinatorial implications}

Taking a weighted sum of the $\mathcal Q_\sigma$ over a Young subgroup
$S_\mu$, with coefficients given by the sign idempotent $b_\mu$, gives
our third main result, Theorem~\ref{thm:hcpm}. 
The resulting formulas recover characters
of Polygraph-type modules in Haiman's theory,
as well as more general derived sections of
certain vector bundles involving two factors of the Procesi bundle $P$ 
and an arbitrary polynomial functor of the tautological bundle $B$
on the Hilbert scheme of points in the complex plane. 
Specifically, define $\goodbar{\chi}_f[X,Y]=\chi_f[X,(1-q)Y]$,
where $\chi_f$ is the derived equivariant 
$S_n\times S_n$--Frobenius character of the bundle
$P\otimes P \otimes f[B] \otimes \mathcal{O}(-1)$, and let
$\goodbar{\chi}_f(\mu,\nu)$ denote the pairing of this with the elementary
symmetric functions $e_\mu[Y]$ and $e_\nu[X]$.
\begin{theorem}[Hecke trace formula]
\label{thm:hcpm}
Let $\tau$ be the standard trace and let $a_\nu$ and $b_\mu$
be the trivial and sign idempotents defined in Section~\ref{heckebg}.
For $\mu,\nu\vdash n$ and a symmetric polynomial $f$ in $n$ variables,
we have
\begin{equation}\label{eq:hcpm}
 \bar\chi_f(\mu,\nu)
 =c_\nu\sum_{v\in{}^\nu W_+}t^{d(v)}
 \sum_{\substack{w\in{}^\nu W_+\\w\sqsupseteq_\nu v}}
 q^{\ell(w)-\ex_\nu(v,w)}
 \tau\!\left(T_{w^{-1}}a_\nu T_v f(Y)b_\mu\right),
\end{equation}
where $c_\nu=\sum_{\sigma\in S_\nu}q^{-\ell(\sigma)}$.
\end{theorem}
For $\nu=(n)$ this gives
a Pieri formula in nonsymmetric Hall--Littlewood polynomials for the $S_n\times S_\ell$-Frobenius
character of the reduced polygraph module $\goodbar R(n,\ell)
=R(n,\ell)/(x_1,...,x_n)R(n,\ell)$
(Proposition~\ref{prop:hc-vectors}). For $\mu=(1^n)$ and $\kappa=(1^\ell)$,
equation~\eqref{eq:polygraph-pieri} recovers Haiman's sum over grids
\cite[p.~37 of the preprint]{HaimanNotes}. The general formula gives Schur
positivity through LLT polynomials \cite{GrojnowskiHaiman}
(Proposition~\ref{prop:schur-multiplication}). It also gives the symmetric
Hall--Littlewood formula of \cite{CarlssonHL} (Proposition~\ref{prop:symmetric-hl}).
Since multiplication by $e_n(Y)^k$ acts on the standard basis by a
rotation and a scalar, the specialization $f=e_n^k$ leads to
the Carlsson--Mellit formula for $\nabla^k$ \cite{CM}
(Proposition~\ref{prop:nabla-chromatic}).

The second class of formulas
is related to polygraph-type
characters on the punctual Hilbert scheme $Z_n$,
and are discussed in Section \ref{sec:consequences-shuffle}.
These formulas come from
taking $x$ to be individual elements,
such as powers of the rotation 
$\rho$, which reproduce the rational shuffle theorem
at $\Delta_{e_n}=\nabla$
using the shift identity $\nabla H_{m,n}=H_{m+n,n}$ for coprime $m,n>0$, where $H_{m,n}$ is the Hikita
polynomial (Section~\ref{sec:schedules-shuffle}).
We propose a parabolic Pieri rule 
(Conjecture~\ref{conj:two-orbit-pieri})
which would extend the schedules formula for the shuffle theorem
to the symmetric functions $\Delta_{e_j}e_n$ of the Delta conjecture
(Proposition~\ref{prop:parabolic-schedules}).
This conjecture was determined by grouping
the contribution from a cellular decomposition
of the lattice count in terms of 
$\mathrm{GL}_n$-orbits, as was done in
\cite{carlsson2018affine}.

\subsection{Strategy of the proof}

\label{sec:strategy}

Each $t$-coefficient of $\PP(g)$
is a locally constant function of $g\in G_+$, invariant under conjugation by
$K=G(\mathcal{O})$, so 
$\PP$ can be integrated against Hecke functions. Grouping the
$g$-stable chains into $I$-orbits $O_v^I$, $v\in{}^\nu W_+$, and computing
$\vol(I\dot wI\cap\mathcal S_\nu\dot v)=Q^{\ex_\nu(v,w)}$ 
when $w \sqsupseteq_\nu v$
using 
echelon coordinates
(Lemma~\ref{lem:iwahori-orbit-count} and Proposition~\ref{prop:test-window})
gives
\begin{equation}\label{eq:ov-Phi}
 \int_G h(g)\,\PP(g)\,dg=\Phi(h)\Rightarrow
 \cQ_x=\frac1{\vol(I\dot xI)}\int_{I\dot xI}\PP(g)\,dg .
\end{equation}
for $h\in\Hp$.
This is the lattice counting meaning of $\ex_\nu$ and the test $w\sqsupseteq_\nu v$: $Q^{\ex_\nu(v,w)}$ counts the choices of free echelon coordinates of the cell
$I\dot wI$ that are compatible with the chain $\dot v^{-1}\Lstd$,
while the relation $w \sqsupseteq_\nu v$ determines when this count is
nonempty.

The second ingredient is the adjunction of Lemma~\ref{convolution},
\begin{equation}
\label{eq:adjunction-intro}
 \int_G\psi(g)\,\PP_f(g)\,dg=\int_G\bigl(f(Y)*\psi\bigr)(g)\,\PP(g)\,dg ,
\end{equation}
valid for every compactly supported $I$-bi-invariant $\psi$,
with chain counts extended to $G$ by \eqref{eq:chain-sum}. In $\PP_f$ the
element $f(Y)$ acts by convolution in the frame of each source chain
$h\Lstd$, and the conjugation by $h$ disappears after averaging over $I$ on
both sides because $f(Y)$ is central.
Combining these two equations with the pointwise identity
$\PP_f=\Delta_f\PP$ on $G_+$ gives $\Phi(f(Y)h)=\Delta_f\Phi(h)$, which is
\eqref{eq:intertwiner}, that is, Theorem~\ref{thm:coset} at $q=Q^{-1}$. Both
sides are rational in $q$ in each $t$-degree, so the identity holds over
$\QQ(q)$, and we obtain Theorem~\ref{thm:hcpm} by specializing
Theorem~\ref{thm:coset} to the sign idempotent $b_\mu$. Therefore, everything hinges 
on Theorem~\ref{main}, which is proved in three steps.

The first step is to construct some operator $D_f$
satisfying $\PP_f=D_f\PP$, without any use of
Macdonald polynomials.
To see how to construct such an operator, notice that
the second identity in \eqref{eq:main-pointwise}, if true,
implies that $\PP_f^\circ(X)$ depends only on the reduction
$A=\goodbar X$, and moreover that it is a linear combination
of the flag functions $F_\nu(A)$. We establish these two
properties separately.

Consider the two functions $\mathcal B_f(A)$ and
$\mathcal B_f^\circ(A)$ on $\Mat_n(\fq)$ obtained by
averaging $\PP_f(X)$ and $\PP_f^\circ(X)$, respectively,
under additive Haar measure over all lifts $X$ of $A$.
The key observation is that for a fixed primitive source
chain, averaging its contribution over all lifts of $A$
is equivalent to averaging over conjugates of $X$ by
elements of $K$ congruent to the identity modulo $z$
(Lemma~\ref{lem:fixed-lattice} and
Corollary~\ref{cor:conjugation-average}).
Since such conjugations permute the primitive sources,
we obtain $\PP_f^\circ(X)=\mathcal B_f^\circ(\goodbar X)$
(Lemma~\ref{primitive}).

On the other hand, using well-known additive Fourier
transform methods to reduce the support to the nilpotent cone 
(Section \ref{sec:finite-flags}),
we see that $\mathcal{B}_f(A)$ is in the linear span
of flag functions $F_\nu(A)$ (Lemma \ref{lem:flag-average}). In
Lemma \ref{lem:primitive-plethysm}, we show that the coefficients
in $F_\nu$ of 
$\mathcal{B}_f$ and $\mathcal{B}^\circ_f$ are related
by an explicit matrix whose elements are essentially the 
coefficients of the plethystic substitution
$X\mapsto (1-t)X$ in the elementary basis.
The function $\PP_f^\circ(X)$ is therefore a linear combination
of the functions $F_\mu(\goodbar X)$. We define $D_f(\omega m_\mu)$
to be the coefficient of $F_\mu$ in $\mathcal B_f^\circ$.
This gives the primitive identity, and a second application of the
core decomposition gives $\PP_f=D_f\PP$ (Proposition~\ref{existence}).
In particular, averaging over $P_\mu$ gives
$D_fE_\mu=\int_G a_\mu(g)\PP_f(g)\,dg$.

The second step is to show that the $D_f$ all commute.
For this, we apply the adjunction formula 
\eqref{eq:adjunction-intro}
twice to get
\[D_fD_hE_\mu=\int(f(Y)h(Y)*a_\mu)\PP=D_{fh}E_\mu,\] 
so that $f\mapsto D_f$ is an
algebra homomorphism (Proposition~\ref{composition}).
This is the second use of the centrality of $f(Y)$.

Finally, we show that these operators must actually equal the Delta operators,
$D_f=\Delta_f$. For this, we first show that
$D_{e_1} E_\mu=\Delta_{e_1} E_\mu$ 
(Lemma~\ref{lem:first-delta})
by computing the integral $\int_G a_\mu(g)\PP_{e_1}(g)\,dg$.
By adjunction and Lemma~\ref{breaks}, this reduces to a weighted
integral of $\PP(g)$ over matrices with $\val\det g=1$.
Hensel's lemma splits $\OO^n$ into a nil part of rank $R$ and a unit part.
Since the determinant of the unit block is a unit, the nil block has
determinant of valuation one. Its characteristic polynomial is therefore
Eisenstein, so its stable lattices form one
chain of fractional ideals over the discrete valuation ring $\OO[g_{\rm nil}]$,
each carrying one stable flag of each type, and
\[
 \PP(g)=\frac{e_R}{1-t}\,\PP(g_{\rm unit}).
\]
To integrate over each nil profile, we recover the splitting modulo $z^a$
as the kernel and image of $g^{aR}$. Counting compatible splittings and
regular nilpotent reductions leaves a Haar average over the unit block
(Lemma~\ref{lem:stratum-volume}). The resulting expression
\eqref{eq:valuation} agrees with the Garsia--Haiman--Tesler constant-term
formula for $\Delta_{e_1}E_\mu$.

Since the eigenvalues $B_\lambda$ of $\Delta_{e_1}$ are distinct at
$q=Q^{-1}$, commutativity now implies that every $D_f$ is diagonal in
the basis $\Ht_\lambda$. A spherical identity comparing $D_{e_j}$ and
$D_{e_n}$ determines the eigenvalues and holds lattice by lattice
(Lemma~\ref{spherical}).

\subsection{Discovery of the main results}

In part because our results involve overdetermined 
systems of operators, the biggest milestones in this project
were often about 
discovering the right statements to be proved.
Because of this, we decided it would be useful to expand on the
discovery process, including the use of computer experiments.


Theorem~\ref{thm:hcpm} was the first of our main results to be discovered.
Proving it was our goal for most of this project.
A critical step towards finding
\eqref{eq:hcpm} was the discovery
of the statistic $\ex_\nu(v,w)$ from
\eqref{ex-definition}.
One source of difficulty here is that
the higher cohomology of $P\otimes P\otimes f[B]\otimes\mathcal O(-1)$
does not vanish in general,
as we note in
Section~\ref{hilbbg}, making it impossible 
to search for the general statistic
using leading terms as in \cite{carlsson2018affine} or by counting cells.
Instead, it was discovered by reconciling
several $q$-weights for combinatorial expressions for genuine polygraph modules, described in Section
\ref{sec:polygraph-characters}.
Some unpublished formulas in the case of
$t=0$ and the Macdonald operator $\Delta_{e_1}$ turned out to be surprisingly useful
for extending an earlier form of the $\ex(\alpha,\beta)$ statistic
from \eqref{eq:list-ex}
to positive affine permutations, as well as for extending the
Pieri coefficient from Proposition
\ref{prop:hc-vectors}
to matrix elements of convolution
by central elements
in the Hecke algebra.
This process involved extensive computer searches.

Our first attempt at proving \eqref{eq:hcpm}
involved expressing the right hand side without the trace map as
a rational
function over $\mathbb{Q}(q,t)$
in the Bernstein variables $Y_i$, whose coefficients in the $t$-expansion lived in a completion of
$\mathcal{H}$. Using
certain contour integral formulas due to Opdam
\cite{Opdam04}, we were able to realize certain
collective residues of this function
in terms of a presentation of certain principal series
representations given by Ram \cite[Section~2.5]{RamAffine2003}, which 
were thought of as a sort of Plancherel formula.
These contributions represented the part coming from the
modified Macdonald polynomials $\tilde{H}_\kappa[X;q,t]$ as well as their
plethystically transformed versions for each $\kappa$,
and led to some conjectural formulas for both factors.
For $\mu=(n)$, this appeared to give a complete proof
with some arguments in common with \cite{BHMPSunder}, but for
general $\nu$, other mysteriously canceling
residues appeared, and it was not clear how to
complete the argument.

Instead, Theorem~\ref{main} arose from studying
$\goodbar{\chi}_f$ as a matrix with partitions
$\mu,\nu$ as indices, and attempting to show that
$\goodbar{\chi}_1^{-1}\goodbar{\chi}_f$ must be
the matrix of $\Delta_f$ in the forgotten basis.
By the axioms of the Macdonald polynomials,
another matrix
$\goodbar{\chi}_f \goodbar{\chi}_1^{-1}$ would necessarily
be triangular with prescribed diagonal elements,
and proving this together with symmetry would
establish the formula.
By interpreting $\goodbar{\chi}_1^{-1}$ as a sort of M\"{o}bius function for
lattice chains, we found an even more general pointwise matrix which satisfies
this triangularity for every $g\in G$, with a more intricate expression than
that of $\mathcal{P}_f$. A reduction of this matrix eventually led to the nabla
version of Corollary~\ref{cor:nabla-pointwise}, and the same reduction 
for Delta operators led to
Theorem~\ref{main}. We found Theorem~\ref{thm:coset}, which is proved by
integrating Theorem~\ref{main} over the double cosets $IxI$, by collecting
cellular point counts related to $G(\mathcal{O})$-orbits. This also led to 
the Delta-schedules prediction of Conjecture \ref{conj:two-orbit-pieri}.

\subsection{Acknowledgments} 

This material is based upon work supported by the National Science Foundation under Grant No. DMS-2424139 while the second author was in residence at the Simons Laufer Mathematical Sciences Institute in Berkeley,
California, during the Fall 2026 semester.

\emph{Statement of use of AI}:
During part of the preparation of this work, 
the authors used Claude Opus 5.5 and Fable 5.1 as well as
OpenAI GPT-5.5 and Astra 6.2 to assist with 
code generation, 
exploring proof ideas, 
and the drafting and editing of the manuscript. 
The authors have
verified all statements here and take full 
responsibility for the content of the paper.

\section{Background and conventions}\label{sec:background}

In this section we collect background and fix conventions: symmetric
functions and Macdonald polynomials, Haiman's character formulas and polygraph
modules, affine permutations, lattices and Haar measure on
$\mathrm{GL}_n(F)$, and the Iwahori--Hecke algebra.
Sections~\ref{symbg} and \ref{windows}--\ref{heckebg} are used throughout
the paper, while
Section~\ref{sec:finite-flags} is used in the existence step of the proof
of Theorem~\ref{main}, and
Sections~\ref{sec:hall-littlewood}, \ref{hilbbg} and \ref{poly-pieri} are used only
for
combinatorial applications.

\subsection{Hall--Littlewood polynomials}
\label{sec:hall-littlewood}

For the Hall--Littlewood polynomials and the Bernstein elements we use
the ring $\QQ[z_1,\ldots,z_n]^{S_n}$ of symmetric polynomials in $n$
variables. The Schur and monomial bases of this ring are indexed by
partitions of length at most $n$.

Writing $\mathbf z=(z_1,\ldots,z_n)$ and
$\mathbf z^{-1}=(z_1^{-1},\ldots,z_n^{-1})$ and
extending the ground field to $\mathbb{Q}(q)$, the finite-variable
Hall--Littlewood
inner product is
\[
 (f,g)_{q,n}=\frac{1}{n!}\operatorname{CT}_{\mathbf z}
 f(\mathbf z)g(\mathbf z^{-1})\prod_{i\ne j}\frac{1-z_i/z_j}{1-qz_i/z_j},
\]
where we expand in $q$ before taking the constant term.
The Hall--Littlewood polynomials $P_\mu(\mathbf z;q)$, $\ell(\mu)\le n$, are
the orthogonal basis with $P_\mu=m_\mu+\sum_{\lambda<\mu}
c_{\mu\lambda}(q)m_\lambda$ in dominance order. Following \cite[Chapter~III, Section~1]{Mac},
we pad $\nu$ with zeros to length $n$ and
write $m_h(\nu)=\#\{i:\nu_i=h\}$, so $m_0(\nu)=n-\ell(\nu)$.
In this notation the finite inner product satisfies
\begin{equation}\label{eq:finite-hl-norm}
 (P_\mu,P_\nu)_{q,n}=\frac{\delta_{\mu,\nu}}{v_\nu(q)},\quad
  v_\nu(q)=\prod_{h\ge0}[m_h(\nu)]_q!,
 \quad [a]_q!=\frac{(q;q)_a}{(1-q)^a},
 \quad (q;q)_a=\prod_{j=1}^a(1-q^j).
\end{equation}

\subsection{Modified Macdonald polynomials}

\label{symbg}

Let $\Lambda$ be the ring of symmetric functions over $\QQ$ in the
alphabet $X=x_1+x_2+\cdots$.
We follow the conventions of \cite{Bergeron99identitiesand,HaimanVan}.
In degree $n$ the elementary, complete, Schur and monomial bases are
indexed by the partitions $\lambda\vdash n$, so the dimension is $p(n)$.
We use the ordinary Hall inner product, for which the Schur functions
are orthonormal and $\langle h_\lambda,m_\mu\rangle=\delta_{\lambda,\mu}$.
Let $\omega$ be the algebra involution of $\Lambda$ defined by
$\omega(h_r)=e_r$ for $r\ge1$, or equivalently by
$\omega(p_r)=(-1)^{r-1}p_r$. Since $\omega$ is an isometry, the
forgotten symmetric functions $\omega m_\lambda$ form the basis
dual to the elementary basis, so
$\langle\omega m_\lambda,e_\mu\rangle=\delta_{\lambda,\mu}$ \cite{Mac}.

Consequently a symmetric function $\gensymmetric$ of degree $n$ is determined by its
pairings with the $e_\nu$, and $\gensymmetric=\sum_\nu\langle \gensymmetric,e_\nu\rangle\,\omega m_\nu$. All
our generating functions are written in this form: the coefficient of $\omega m_\nu$
records objects of type $\nu$. For $n=2$, $\omega m_{2}=s_{11}-s_2$ and $\omega m_{11}=s_2$.

We also use the usual plethystic conventions, 
defined as the algebra
homomorphisms given in the power sum generators by
\[
 p_r[X/(1-t)]=\frac{p_r[X]}{1-t^r},\quad
 p_r[1-u]=1-u^r,\quad
 p_r[(1-q)(1-t)]=(1-q^r)(1-t^r).
\]
Thus $X/(1-t)=X+tX+t^2X+\cdots$ as a formal $t$-series, and $\gensymmetric\mapsto
\gensymmetric[X/(1-t)]$ is a degree-preserving automorphism of $\Lambda\otimes_{\QQ}\QQ[[t]]$. We write
\[
 E_\mu=e_\mu\!\left[\frac X{1-t}\right]=\prod_ie_{\mu_i}\!\left[\frac X{1-t}\right],
\]
also for compositions $\mu$ with zero parts ($e_0=1$). The $E_\mu$, $\mu\vdash
n$, form a basis of the degree-$n$ symmetric functions over $\QQ[[t]]$. Two Cauchy identities are used
repeatedly: $\langle \gensymmetric,h_n[XA]\rangle=\gensymmetric[A]$ for $\gensymmetric$ homogeneous of degree $n$, and
$e_n[ZY]=\sum_{\lambda\vdash n}e_\lambda[Z]\,m_\lambda[Y]$.

A partition $\lambda\vdash n$ is identified with
its diagram, so that the cell in row $i$ and column $j$ (in English notation, counted
from one) has weight $b=q^{j-1}t^{i-1}$. Let $B_\lambda$ be the alphabet of
these $n$ weights,
\[
 B_\lambda=\sum_{(i,j)\in\lambda}q^{j-1}t^{i-1}=\sum_{i\ge1}t^{i-1}[\lambda_i]_q,
 \qquad T_\lambda=\prod_{b\in B_\lambda}b=q^{n(\lambda')}t^{n(\lambda)},
\]
with $[k]_q=1+q+\cdots+q^{k-1}$ and $n(\lambda)=\sum_i(i-1)\lambda_i$. Thus
$B_{(n)}=[n]_q$ and $B_{(1^n)}=[n]_t$. For a symmetric polynomial $f$ in $n$
variables, $f[B_\lambda]$ is $f$ evaluated at the $n$ cell weights.

The modified Macdonald polynomials
$\Ht_\lambda=\Ht_\lambda(X;q,t)$, $\lambda\vdash n$, of Garsia and Haiman
\cite{garsia1993graded,GHT} form a basis of the degree-$n$ symmetric functions over $\QQ(q,t)$. They are
characterized by the triangularity conditions
$\Ht_\lambda[X(1-q)]\in\QQ(q,t)\{s_\mu:\mu\ge\lambda\}$,
$\Ht_\lambda[X(1-t)]\in\QQ(q,t)\{s_\mu:\mu\ge\lambda'\}$ and the normalization
$\langle\Ht_\lambda,s_{(n)}\rangle=1$ (see \cite{HaimanJAMS}). For $n=2$,
\[
 \Ht_{(2)}=s_2+q\,s_{11},\qquad \Ht_{(11)}=s_2+t\,s_{11}.
\]
For a symmetric polynomial $f$ in $n$ variables, define $\Delta_f$ and
$\nabla$ by their eigenvalues on this basis.
We also record the evaluation of $\Ht_\lambda$ at the alphabet $1-u$:
\begin{equation}
\label{eq:delta-definition}
 \Delta_f\Ht_\lambda=f[B_\lambda]\Ht_\lambda,\quad
 \nabla\Ht_\lambda=T_\lambda\Ht_\lambda,\quad
 \Ht_\lambda[1-u]=\prod_{b\in B_\lambda}(1-ub)
\end{equation}
\cite{GHT}. In particular $\Delta_{e_n}=\nabla$ in degree $n$.
Since $h_n[X(1-u)]=\sum_{j=0}^n(-u)^je_jh_{n-j}$, pairing with $\Ht_\lambda$ and
comparing coefficients of $u$ gives
\begin{equation}\label{eq:H-ejhnj}
 \langle\Ht_\lambda,e_jh_{n-j}\rangle=e_j[B_\lambda],\qquad\text{in particular}\qquad
 \langle\Ht_\lambda,h_n\rangle=1,\quad \langle\Ht_\lambda,e_n\rangle=T_\lambda .
\end{equation}

Following Haiman, we use the scalar product
\[
 \langle F,G\rangle_*=
 \left\langle F[X],(\omega G)[X(1-q)(1-t)]\right\rangle .
\]
The modified Macdonald polynomials satisfy \cite{GHT}
\[
 \langle\Ht_\lambda,\Ht_\mu\rangle_*=
 \delta_{\lambda,\mu}\,T_\lambda D_\lambda,\quad
 D_\lambda=\prod_{s\in\lambda}
 (1-t^{l(s)+1}q^{-a(s)})(1-q^{a(s)+1}t^{-l(s)}),
\]
where $a(s)$ and $l(s)$ are the arm and leg lengths of $s$.
The Cauchy identity for this inner product reads
\begin{equation}
\label{eq:cauchy-macdonald}
 e_n\!\left[\frac{XY}{(1-q)(1-t)}\right]
 =\sum_{\lambda\vdash n}
 \frac{\Ht_\lambda[X]\Ht_\lambda[Y]}{T_\lambda D_\lambda}.
\end{equation}

\begin{remark}\label{rem:ground-ring}
The operators $\Delta_f$ have matrix entries in $\QQ(q,t)$. They preserve
the space of degree-$n$ symmetric functions over $\QQ(q)[[t]]$.
Indeed, the transition matrix from $\{\Ht_\lambda\}$ to
the Schur basis has entries in $\mathbb Z[q,t]$, and at $t=0$ it is invertible
over $\QQ(q)$, since $\Ht_\lambda(X;q,0)=\Ht_{\lambda'}(X;0,q)$ is unitriangular
up to the factor $q^{n(\lambda')}$ with respect to dominance order. Hence the
inverse matrix has entries in $\QQ(q)[[t]]$, and this remains true after
specializing $q$ to any nonzero number, in particular to $q=Q^{-1}$.
\end{remark}

For $n=2$, solving for $s_2,s_{11}$ in terms of $\Ht_{(2)},\Ht_{(11)}$ gives
\begin{equation}\label{eq:rank-two-delta}
 \Delta_{e_1}s_2=s_2-qt\,s_{11},\qquad \Delta_{e_1}s_{11}=s_2+(1+q+t)\,s_{11},\qquad
 \nabla e_2=s_2+(q+t)\,s_{11}.
\end{equation}

\subsection{Polygraphs and derived characters on the Hilbert scheme}

\label{hilbbg}

Following \cite{HaimanJAMS}, let
$H_n=\operatorname{Hilb}^n(\mathbb C^2)$
denote the Hilbert scheme of points in
$\mathbb{C}^2$, and let $Z_n$ denote the punctual Hilbert scheme.
Let $B$ be the tautological
bundle, $P$ the Procesi bundle,
and write $f[B]$ for the tautological $K$-class
associated to a symmetric polynomial $f$ in $n$ variables, so for instance
$\mathcal O(1)=\det B=e_n[B]$. The symmetric group $S_n$
acts fiberwise by the regular representation on $P$, and for each
$\mu\vdash n$, we put $P_\mu=(P\otimes\mathrm{sgn})^{S_\mu}$, so
$P_{(n)}=\mathcal O(1)$.
If
$T=(\mathbb{C}^*)^2$ acts on $H_n$ by
the induced action of $(q^{-1},t^{-1})$
on $\mathbb{C}^2$, then the characters
of $P$, $B$ and $\mathcal O(1)$ at a monomial ideal $I_\lambda$
are $\Ht_\lambda$, $B_\lambda$ and $T_\lambda$, respectively.
Here $\Ht_\lambda$ is the Frobenius character, so
$\chi_T(P_\mu|_{I_\lambda})=\langle\Ht_\lambda,e_\mu\rangle$.
The factors in $D_\lambda$ are $1-u$ for the weights $u$ of the
cotangent space $T^*_{I_\lambda}H_n$. Thus
$D_\lambda=\sum_i(-1)^i\chi_T(\bigwedge^i T^*_{I_\lambda}H_n)$.

For any locally free sheaf $F$ on $H_n$,
let $\chi_T(H_n,F)$ denote the equivariant Euler characteristic
\begin{equation}
\label{eq:chiT_definition}
\chi_T(H_n,F)=\sum_{i\geq 0}(-1)^i \ch_{q,t} H^i(H_n,F),
\end{equation}
where $H^i$ are the \v{C}ech cohomology groups and $\ch_{q,t}$
denotes the character.
The localization formula \cite[Proposition~3.2]{HaimanVan}
gives, for example,
\begin{equation}
\label{eq:localization}
 \chi_T(H_n,P\otimes f[B])
   =\sum_{\lambda\vdash n}\frac{\Ht_\lambda[X]f[B_\lambda]}{D_\lambda}.
\end{equation}
Here we use the Frobenius character for the Procesi factor.
Equation \eqref{eq:localization}
also computes the derived pushforward
of more general classes
$F\in K_T(H_n)$, such as $f[B]$ for
a symmetric polynomial $f$ that is not Schur positive.
When $F$ is a sheaf with vanishing higher cohomology groups
in \eqref{eq:chiT_definition}, the expression of
\eqref{eq:localization} computes the character of the actual space of sections
$\Gamma(H_n,F)$.

Two particular instances where we have this vanishing are
$P\otimes B^\ell$
\cite[Theorem~2.1]{HaimanVan},
whose sections
are the polygraph modules $R(n,\ell)$,
and $P\otimes P$ (conjectured in
\cite{CM,carlsson2021gkm} and proved in \cite[Proposition~3.1]{BoixedaAlvarezLosev2024}), whose sections are the module $M$ described in
Section~\ref{sec:nabla-shuffle}. The vanishing does not hold, for instance,
for $F=P\otimes P\otimes B\otimes\mathcal{O}(-1)$ and $n=6$. To see this, take the
invariants of the Young subgroup $S_{(3,3)}$ on both Procesi factors. This is a
direct summand of $F$, and by \eqref{eq:localization} and
\eqref{eq:cauchy-macdonald} its Euler characteristic is
\[
 \sum_{\lambda\vdash 6}\frac{e_1[B_\lambda]\,\langle\Ht_\lambda,h_{33}\rangle^2}{T_\lambda D_\lambda}
 =\left\langle\Delta_{e_1}e_{33}\!\left[\frac{X}{(1-q)(1-t)}\right],h_{33}\right\rangle
 =-1-q-t+7q^2+19qt+7t^2+\cdots .
\]
A negative coefficient cannot occur in the character of the
$S_{(3,3)}\times S_{(3,3)}$-invariants of $\Gamma(H_6,F)$, so $H^i(H_6,F)\neq0$ for
some odd $i$. We do not appear to see this negativity when pairing 
the Procesi factors with $e_\mu$, as would be consistent
with our convention with 
the sign twists in $P_\mu$.

The Delta operators give succinct descriptions of
\eqref{eq:localization}. For instance,
on the punctual Hilbert scheme $Z_n$, Haiman's resolution \cite{HaimanVan} gives
$\chi_T(Z_n,P|_{Z_n})=\nabla e_n$.
The following two characters on the full Hilbert scheme
are of particular interest, and will be given special notation:
\begin{equation}
\label{eq:chi}
 \chi_f(\mu,\nu)
 =\left\langle\Delta_f h_\mu\left[\frac{X}{(1-q)(1-t)}\right],
 e_\nu[X]\right\rangle,\quad
  \bar\chi_f(\mu,\nu)
 =\left\langle\Delta_f h_\mu\!\left[\frac{X}{1-t}\right],e_\nu[X]\right\rangle.
\end{equation}
Applying $\Delta_f$ in $X$ and pairing
\eqref{eq:cauchy-macdonald}
with $e_\mu[Y]e_\nu[X]$
identifies the first character with
$\chi_T(H_n,P_\mu\otimes P_\nu\otimes\mathcal O(-1)\otimes f[B])$,
while the second is obtained from the first by substituting $(1-q)Y$ in the
Frobenius character of the input Procesi factor before pairing with
$e_\mu[Y]$.
For $\nu=(n)$ the determinant twists cancel, and
$\chi_{e_\kappa}(\mu,(n))$ becomes the $S_n\times S_{\ell}$
Frobenius character
of the polygraph module
$\Gamma(H_n,P \otimes B^{\otimes\ell})=R(n,\ell)$, paired with
$e_\kappa=e_{\kappa_1}e_{\kappa_2}\cdots$ along the $S_{\ell}$
action. The polygraph module is free over
$\mathbb{C}[x_1,\ldots,x_n]$ \cite{HaimanJAMS}, and we find that
$\bar\chi_{e_\kappa}(\mu,(n))$ gives the same pairing for
$\goodbar R(n,\ell)=R(n,\ell)/(x_1,\ldots,x_n)R(n,\ell)$.
The module $M=\Gamma(P\otimes P)$ has a similar freeness property \cite{BoixedaAlvarezLosev2024},
and the characters of $M$ and $\goodbar{M}$ are encoded by
$\chi_f(\mu,\nu)$ and $\goodbar{\chi}_f(\mu,\nu)$ for $f=e_n$.

\subsection{Affine permutations}

\label{windows}

The extended affine symmetric group $W=W_n$ consists of bijections
$w:\mathbb Z\to\mathbb Z$ satisfying $w(i+n)=w(i)+n$. The window
$[w(1),\ldots,w(n)]$ determines $w$, and multiplication is composition. For
$\lambda\in\mathbb Z^n$ the translation $t_\lambda$ is given by
$t_\lambda(i)=i+n\lambda_i$ for $1\le i\le n$, and the rotation $\rho$ is given
by $\rho(i)=i+1$. The \emph{degree} is the homomorphism $d:W\to\Z$,
$d(w)=\frac1n\sum_{i=1}^n(w(i)-i)$. Recall from the introduction that the set
$W_+$ of positive windows consists of the $w$ with $w(i)\ge1$ for
$1\le i\le n$. It is a monoid, as is
stable under left and right multiplication by
$S_n$.

For $1\le i\le n-1$ the simple reflection
$s_i$ exchanges $i+kn$ and $i+1+kn$ for all $k$, while the affine reflection $s_0$
exchanges $kn$ and $kn+1$, so that $s_0=[0,2,\ldots,n-1,n+1]$. Conjugation by
$\rho$ permutes the $s_i$ cyclically, and $W=\langle\rho\rangle\ltimes W_{\rm aff}$,
where $W_{\rm aff}=\langle s_0,\ldots,s_{n-1}\rangle=\ker d$ is the affine Weyl
group of type $\tilde A_{n-1}$. The length of $w$ is its number of inversions in
one period,
\[
 \ell(w)=\#\{(i,j)\in\{1,\ldots,n\}\times\Z:\ i<j,\ w(i)>w(j)\}
 =\sum_{1\le i<j\le n}\left|\left\lfloor\frac{w(j)-w(i)}n\right\rfloor\right| .
\]
On $W_{\rm aff}$ this is the Coxeter length \cite{Bjrner1996AffinePO}, and in
general $\ell(w)=\ell(\rho^{-d(w)}w)$, since $\rho^{-d(w)}w$ has degree zero and
the same inversions as $w$. Thus $\ell(\rho)=0$, $\ell(ws_i)=\ell(w)+1$ if
$w(i)<w(i+1)$ and $\ell(w)-1$ otherwise, and $\ell(s_iw)=\ell(w)+1$ if and only
if $w^{-1}(i)<w^{-1}(i+1)$. For a dominant translation,
$\lambda_1\ge\cdots\ge\lambda_n$, one has
$\ell(t_\lambda)=\sum_{i<j}(\lambda_i-\lambda_j)$.

We write $u\le w$ for the Bruhat order on $W$: $u\le w$ if
$u$ and $w$ have the same image in $\langle\rho\rangle$ and $u$ is obtained from a
reduced expression of $w$ by deleting some simple reflections. Equivalently,
$u\le w$ if $u$ can be reached from $w$ by a sequence of moves $w\mapsto w\,r$,
where $r$ exchanges two positions $a<b$ (and their translates) with
$w(a)>w(b)$, putting the larger value in the later position.

Write $w(i)=\sigma(i)+n\alpha_i$ for $1\le i\le n$, with
$\sigma\in S_n$ and $\alpha=(\alpha_1,\ldots,\alpha_n)\in\mathbb Z^n$
giving the semidirect product decomposition
\[
 W=S_n\ltimes\mathbb Z^n,\quad w=\sigma t_\alpha,\quad
 \sigma t_\alpha \sigma^{-1}=t_{\sigma \alpha},\quad
 (\sigma \alpha)_i=\alpha_{\sigma^{-1}(i)}.
\]
Then $d(w)=\sum_i \alpha_i$, and $w\in W_+$ precisely when all $\alpha_i\ge0$.
In particular, the elements of $W_+$ of degree $d$ are the
$n!\binom{n+d-1}{d}$ pairs $(\sigma,\alpha)$ with $|\alpha|=d$. Left multiplication by $S_n$ permutes the residues and leaves the
heights $\alpha_i$ unchanged, giving bijections
\[
 S_n\backslash W\simeq\mathbb Z^n,\quad
 S_n\backslash W_+\simeq\mathbb N^n,\quad S_n w\longmapsto \alpha .
\]
Similarly, $W/S_n\simeq\mathbb Z^n$ via $wS_n\mapsto\sigma \alpha$,
since $w=t_{\sigma \alpha}\sigma$.

For a composition
$\nu=(\nu_1,\ldots,\nu_s)$ of $n$, let $S(\nu)=\{\nu_1+\cdots+\nu_r:0\le r<s\}+n\Z$.
The \emph{blocks} of $\nu$ are the intervals $\{a+1,\ldots,b\}$ between
consecutive elements $a<b$ of $S(\nu)$, and $\lfloor m\rfloor_\nu$ is the first
element of the block containing $m$. The Young subgroup $S_\nu\subseteq S_n$
consists of the permutations preserving each block. Each coset has a unique
element of minimal length, and we write ${}^\nu W$, $W^\mu$ and ${}^\nu W^\mu$ for the
sets of minimal-length representatives of $S_\nu\backslash W$, $W/S_\mu$ and
$S_\nu\backslash W/S_\mu$, and also write 
${}^\nu W_+$, $W_+^\mu$ and ${}^\nu W_+^\mu$ for
the corresponding subsets of $W_+$. Since $\ell(s_iw)>\ell(w)$ if and only if
$w^{-1}(i)<w^{-1}(i+1)$,
\[
 w\in{}^\nu W\iff w^{-1}(a)<w^{-1}(a+1)\ \text{whenever $a$ and $a+1$ lie in the same block,}
\]
that is, the values in each block appear in increasing order of position. As in
the introduction, $w\sqsupseteq_\nu v$ means that $w(i)\ge\lfloor v(i)\rfloor_\nu$
for $1\le i\le n$. For $\nu=(n)$ this simply compares the height vectors
coordinatewise.

For $\alpha\in\mathbb Z^n$ write $x_\alpha$ for the shortest representative of
$S_nt_\alpha$. Ordering positions by decreasing $\alpha_i$, breaking ties
by increasing $i$, and writing $r_i$ for the rank of $i$, we obtain
from the increasing order of $x_\alpha^{-1}(1),\ldots,x_\alpha^{-1}(n)$
\[
 x_\alpha(i)=r_i+n\alpha_i,\quad
 (x_\alpha)^{-1}(r_i)=i-n\alpha_i.
\]
For a partition $\lambda$, $x_\lambda=t_\lambda$. Right multiplication by
$S_\mu$ permutes positions within each consecutive $\mu$-block, so the
representatives in ${}^{(n)}W_+^\mu$ are precisely the $x_\alpha$ with
$\alpha\in\mathbb N^n$ weakly increasing within each such block.

Let $v_1,\ldots,v_n$ be the standard basis of
$F^n$, and put $v_{i+kn}=z^kv_i$ for $k\in\Z$, so that $\OO^n$ is the
$\OO$-span of the $v_a$ with $a\ge1$. An affine permutation $w=\sigma t_a$ acts
on $F^n$ by the monomial matrix
\begin{equation}\label{eq:affine-matrix}
 \dot w=\bigl(z^{a_i}\delta_{j,\sigma(i)}\bigr)_{1\le j,i\le n}\in G,
 \qquad \dot w v_i=v_{w(i)}=z^{a_i}v_{\sigma(i)} .
\end{equation}
Thus $\dot t_a=\mathrm{diag}(z^{a_1},\ldots,z^{a_n})$,
$\dot\rho^n=z\cdot\mathrm{id}$ and $\val\det\dot w=d(w)$.

\subsection{Lattices, chains and Haar measure}\label{sec:lattices}

Fix a prime power $Q$, and put $\OO=\fq[[z]]$,
$F=\fq((z))$, $G=\mathrm{GL}_n(F)$, $K=\mathrm{GL}_n(\OO)$,
$K_1=1+z\Mat_n(\OO)$ and $G_+=G\cap\Mat_n(\OO)$. Elements of $G_+$ map $\OO^n$
into itself, so $G_+$ is a monoid. Let $V=\OO^n/z\OO^n\cong\fq^n$, and for
$X\in\Mat_n(\OO)$ write $\goodbar X\in\End(V)$ for its reduction modulo $z$.

A \emph{lattice} is an $\OO$-submodule $L\subset F^n$ such that
$L\cap\OO^n$ has finite index in both $L$ and $\OO^n$, or equivalently, a free
$\OO$-submodule of rank $n$. For lattices $L\subseteq L'$ we write
$\dim(L'/L)=\dim_{\fq}(L'/L)$. For the monomial matrices \eqref{eq:affine-matrix}
we have
\[
 \dot w\in K\iff w\in S_n,\qquad \dot w\in G_+\iff w\in W_+ .
\]

For a composition $\nu=(\nu_1,\ldots,\nu_s)$ of $n$, a
\emph{periodic chain of type $\nu$} is a sequence of lattices
$L_0\supset L_1\supset\cdots\supset L_s=zL_0$ with $\dim(L_{i-1}/L_i)=\nu_i$,
extended to all $i\in\Z$ by $L_{i+s}=zL_i$. We write $\chains_\nu$ for the set of
these, and $L_\bullet\subseteq M_\bullet$ if $L_i\subseteq M_i$ for all $i$. A
chain of type $(n)$ is a single lattice $L_0$, while a chain of type $(1^n)$ is a
periodic complete flag of lattices. The group $G$ acts on chains termwise. The
\emph{standard chain} of type $\nu$ is
\[
 \Lstd=\Lstd(\nu),\qquad L^{\std}_r=\textstyle\sum_{a>r}\OO\,v_a
 \quad\text{for}\ r\in S(\nu),
\]
indexed by the block endpoints, so that $L^\std_0=\OO^n$ and
$L^\std_r/z\OO^n$ is spanned by the images of $v_{r+1},\ldots,v_n$ for
$0\le r\le n$. The group $G$ acts transitively on $\chains_\nu$, so
$\chains_\nu\cong G/P_\nu$, where $P_\nu$ is the stabilizer of $\Lstd$, the
\emph{standard parahoric subgroup} of type $\nu$. Writing $\ev_{z=0}:K\to
\mathrm{GL}(V)$ for reduction modulo $z$,
\[
 P_\nu=\ev_{z=0}^{-1}(\goodbar P_\nu),
\]
where $\goodbar P_\nu\subseteq\mathrm{GL}(V)$ is the stabilizer of the flag
$\{L^\std_r/z\OO^n\}$, the standard parabolic subgroup containing the
lower-triangular Borel subgroup. In particular $P_{(n)}=K$, and the Iwahori
subgroup $I=P_{(1^n)}$ consists of the elements of $K$ whose reduction is lower
triangular. Since $P_\nu$ is open, $\chains_\nu$ is a discrete $G$-set.

By the Bruhat--Iwahori decomposition
$G=\bigsqcup_{w\in W}I\dot wI$ \cite{IM}, the $G$-orbits on pairs of complete
chains $(h\Lstd,k\Lstd)$ are indexed by $W$: the pair has \emph{relative position}
$w$ if $k^{-1}h\in I\dot wI$. More generally $P_\nu\backslash G/P_\mu$ is
indexed by $S_\nu\backslash W/S_\mu$.

For single chains we use the inverse-position convention: the chains
$\dot w^{-1}\Lstd$, $w\in{}^\nu W$, represent the $I$-orbits on $\chains_\nu$,
and the $I$-orbit of $\dot w^{-1}\Lstd$ has $Q^{\ell(w)}$ elements. Left
multiplication of $w$ by $S_\nu$ does not change the chain $\dot w^{-1}\Lstd$,
and inversion identifies $S_\nu\backslash W$ with $W/S_\nu$. Write
$b_j=\nu_1+\cdots+\nu_j$, so that $L^\std_{b_j}=\sum_{m>b_j}\OO v_m$ is the
$j$-th lattice of the standard chain. For $w=\sigma t_a$ the chain
$L_\bullet=\dot w^{-1}\Lstd$ satisfies
\[
 v_i\in L_j\iff w(i)>b_j\quad(i\in\Z),\qquad
 L_0=\dot w^{-1}\OO^n=\bigoplus_{i=1}^n z^{-a_i}\OO v_i .
\]
Thus $w\sqsupseteq_\nu v$ means $\dot v^{-1}\Lstd\subseteq\dot w^{-1}\Lstd$, and
\begin{equation}\label{eq:positivity-window}
 w\in W_+\iff L_0\supseteq\OO^n,\qquad \dim(L_0/\OO^n)=d(w),
\end{equation}
where both conditions are constant on $I$-orbits since $I\subseteq K$ fixes
$\OO^n$.

\label{haar} We normalize the Haar measure $dg$ on $G$ by
$\vol(I)=1$. A compact open set that is a finite union of cosets of $I$ then has
volume equal to the number of cosets. For instance,
$\vol(I\dot wI)=Q^{\ell(w)}$ and
\[
 \vol(P_\mu)=[P_\mu:I]=\sum_{\sigma\in S_\mu}Q^{\ell(\sigma)}=\frac{|\goodbar P_\mu|}{|\goodbar I|} .
\]
The probability measure $\one_{P_\mu}(g)\,dg/\vol(P_\mu)$ pushes forward to the
uniform measure on $\goodbar P_\mu$. We also use the additive Haar measure $dX$
on $\Mat_n(F)$, normalized by $\vol(\Mat_n(\OO))=1$. On the invertible matrices,
\begin{equation}\label{eq:haar-density}
 dg=\frac{Q^{n^2}}{|\goodbar{I}|}\,|\det g|^{-n}\,dX,\qquad |z|=Q^{-1}.
\end{equation}
Indeed both sides are bi-invariant measures on $G$, and both give $K$ the volume
$|\mathrm{GL}_n(\fq)|/|\goodbar I|$: on the left this is $[K:I]$, and on the
right it is $Q^{n^2}|\goodbar I|^{-1}\cdot|\mathrm{GL}_n(\fq)|Q^{-n^2}$, since
$|\det g|=1$ on $K$ and $K$ is the set of integral matrices with invertible
reduction. We use the group Haar measure for Hecke convolution, and the
additive Haar measure for averaging over the lifts of a residue.

\subsection{The Iwahori--Hecke algebra}\label{heckebg}

The Iwahori--Hecke algebra $\mathcal H$ has basis $\{T_w:w\in W\}$
over $\mathbb Q(q)$ with relations \cite{IM,Haines}
\[
 T_uT_v=T_{uv}\quad\text{if }\ell(uv)=\ell(u)+\ell(v),
 \quad (T_s-q^{-1})(T_s+1)=0
\]
for affine simple reflections $s$. Thus $T_wT_s=T_{ws}$ if $\ell(ws)>\ell(w)$ and
$T_wT_s=(q^{-1}-1)T_w+q^{-1}T_{ws}$ otherwise. Each $T_s$ is invertible with
$T_s^{-1}=qT_s+q-1$, and we have $T_\rho T_x=T_{\rho x}$, $T_xT_\rho=T_{x\rho}$ since
$\rho$ has length zero. The structure constants are polynomials in $q^{-1}$.
We write $[T_w]h$ for the coefficient of $T_w$ in $h$. The standard trace
$\tau(h)=[T_{\mathrm{id}}]h$ satisfies
$\tau(T_{w^{-1}}T_v)=q^{-\ell(w)}\delta_{w,v}$, and the algebra homomorphism
$\chi_0:\cH\to\QQ(q)$ with $\chi_0(T_w)=q^{-\ell(w)}$ is the
\emph{trivial character}.

Let $C_c(I\backslash G/I)$ be the
algebra of compactly supported $I$-bi-invariant functions on $G$ under
convolution $(\phi*\psi)(g)=\int_G\phi(h)\psi(h^{-1}g)\,dh$, with unit $\one_I$.
At $q=Q^{-1}$ the quadratic relation becomes $(T_s-Q)(T_s+1)=0$, which is the
relation satisfied by $\one_{I\dot sI}$. By the theorem of Iwahori and
Matsumoto \cite{IM}, $T_w\mapsto\one_{I\dot wI}$ identifies the specialization
of $\cH$ at $q=Q^{-1}$ with $C_c(I\backslash G/I)$. Under this identification
\[
 [T_w]\phi=\phi(\dot w),\qquad \int_G\phi(g)\,dg=\chi_0(\phi),
\]
and $\Hp$ is the subalgebra of functions supported in $G_+$: since $I$ preserves
$\OO^n$, the double coset $I\dot wI$ lies in $G_+$ exactly when $\dot w\OO^n
\subseteq\OO^n$, that is, when $w\in W_+$.

For a composition $\mu$, the trivial and sign idempotents of the finite Hecke
subalgebra associated to $S_\mu$ are
\[
 a_\mu=\frac{1}{c_\mu}\sum_{\sigma\in S_\mu}T_\sigma,\quad
 b_\mu=
 \frac{\sum_{\sigma\in S_\mu}(-q)^{\ell(\sigma)}T_\sigma}
      {\sum_{\sigma\in S_\mu}q^{\ell(\sigma)}},
 \quad c_\mu=\sum_{\sigma\in S_\mu}q^{-\ell(\sigma)}.
\]
At $q=Q^{-1}$ we have $c_\mu=\vol(P_\mu)$, so $a_\mu=\one_{P_\mu}/\vol(P_\mu)$
as in the introduction. Moreover $T_sa_\mu=a_\mu T_s=q^{-1}a_\mu$ for simple
reflections $s\in S_\mu$, and $a_{(1^n)}=T_1=\one_I$.

By \eqref{eq:affine-matrix}, the translation $t_\lambda$ is represented by
$\operatorname{diag}(z^{\lambda_1},\ldots,z^{\lambda_n})$. For dominant $\lambda$ define the Bernstein element
\[
 Y^\lambda=q^{\sum_{i=1}^n(n-i)\lambda_i}T_{t_\lambda}
 \quad(\lambda_1\ge\cdots\ge\lambda_n).
\]
For arbitrary $\lambda=\alpha-\beta$ with $\alpha,\beta$ dominant, set
\[
 Y^\lambda=Y^\alpha(Y^\beta)^{-1}
 =q^{\sum_i(n-i)\lambda_i}T_{t_\alpha}T_{t_\beta}^{-1}.
\]
Additivity on the dominant chamber makes this independent of the
decomposition. The elements $Y_i=Y^{\varepsilon_i}$ commute,
and $Y^\lambda=\prod_iY_i^{\lambda_i}$. The Bernstein and Satake
isomorphisms \cite{Haines,Ion,Mac} identify
\[
 \mathbb Q(q)[z_1^{\pm1},\ldots,z_n^{\pm1}]^{S_n}
 \ \xrightarrow{\ \sim\ }\ Z(\mathcal H)
 \ \xrightarrow{\ \sim\ }\ a_{(n)}\mathcal H a_{(n)},
 \quad f\longmapsto f(Y)\longmapsto f(Y)a_{(n)} .
\]
The Hall--Littlewood polynomials of Section~\ref{sec:hall-littlewood} give a basis
of the polynomial part of the center. In our normalization,
\[
 \one_K P_\mu(Y;q)=q^{\sum_i(n-i)\mu_i}\one_{K\dot t_\mu K}
 \quad(\mu_1\ge\cdots\ge\mu_n\ge0).
\]
Here $\one_K=c_{(n)}a_{(n)}$. We recover this formula in
Section~\ref{poly-pieri} by summing over the distinct rearrangements of $\mu$.

Our normalization is characterized by $\chi_0(Y_1)=1$,
so that $\chi_0(Y_i)=q^{i-1}$
and
\begin{equation}\label{eq:trivial-character}
 \chi_0\bigl(f(Y)\bigr)=f(1,q,\ldots,q^{n-1})=f[B_{(n)}].
\end{equation}
For $n=2$, writing $[3,2]=\rho s_1$ and using $T_{s_1}^{-1}=qT_{s_1}+q-1$,
\[
 Y_1=q\,T_{[3,2]},\qquad Y_2=q\,T_{[1,4]}+(q-1)\,T_{[2,3]} .
\]

The element $e_j(Y)$ is a scalar multiple of the
Bernstein function attached to the minuscule coweight $\omega_j=(1^j,0^{n-j})$.
Its support is the admissible set
\[
 \Adm(\omega_j)=\{w\in W:\ w\le t_{\one_J}\ \text{for some}\ J\subseteq\{1,\ldots,n\},\ |J|=j\},
\]
where $\one_J$ is the indicator vector of $J$ \cite{Haines,HainesNgo}. We use
this in the following form.

\begin{lemma}\label{lem:admissible-bounds}
Every $w\in\Adm(\omega_j)$ satisfies $a\le w(a)\le a+n$ for all $a\in\Z$, and
$d(w)=j$. In particular $\Adm(\omega_j)\subseteq W_+$, and $f(Y)\in\Hp$ for every
symmetric polynomial $f$.
\end{lemma}
\begin{proof}
The bounds hold for $t_{\one_J}$, where the values are $a$ or $a+n$. Let $w$ satisfy
the bounds and let $w'=wr$ be obtained by a Bruhat move at positions $a<b$ with
$w(a)>w(b)$, so $w'(a)=w(b)$ and $w'(b)=w(a)$. Then
$w'(a)=w(b)\ge b>a$ and $w'(a)<w(a)\le a+n$, 
while similarly $w'(b)=w(a)>w(b)\ge b$ and
$w'(b)=w(a)\le a+n<b+n$. So the bounds are preserved by Bruhat moves, and they
hold on all of $\Adm(\omega_j)$. The degree is constant on Bruhat intervals.
Finally $w(a)\ge a\ge1$ for $1\le a\le n$ gives $w\in W_+$, and the
$e_\alpha(Y)$ span the symmetric polynomials in $Y$.
\end{proof}

For $j=1$ the coefficients can be computed directly. For a nonempty subset
$J\subseteq\{1,\ldots,n\}$ let $w_J\in W$ be the affine permutation that sends
each element of $J+n\Z$ to the next larger element of $J+n\Z$ and fixes every
other integer. For example $w_{\{1\}}=t_{\varepsilon_1}$, $w_{\{n\}}=t_{\varepsilon_n}$
and $w_{\{1,\ldots,n\}}=\rho$.

\begin{lemma}\label{lem:e1Y}
For $1\le i\le n$,
\begin{equation}\label{eq:Yi-explicit}
 Y_i=q^{n-i}\,T_\rho\,T_{s_{i-2}}^{-1}\cdots T_{s_1}^{-1}T_{s_0}^{-1}\,
     T_{s_{n-1}}T_{s_{n-2}}\cdots T_{s_i},
\end{equation}
where the product of inverses is empty for $i=1$ and the last product is empty
for $i=n$. Moreover $\ell(w_J)=n-|J|$, and
\begin{equation}\label{eq:e1Y}
 e_1(Y)=\sum_{\emptyset\neq J\subseteq\{1,\ldots,n\}}q^{n-|J|}(q-1)^{|J|-1}\,T_{w_J}
       =\sum_{J}q^{\ell(w_J)}(q-1)^{n-1-\ell(w_J)}\,T_{w_J}.
\end{equation}
\end{lemma}

\begin{proof}
The inversions starting at $a\in J$ end precisely at the indices
strictly between $a$ and $w_J(a)$, and no inversion starts outside
$J+n\Z$, so $\ell(w_J)=n-|J|$.
Setting $\omega_k=(1^k,0^{n-k})$, we see that both products
\[
 (s_0\cdots s_{i-2})\rho^{-1}t_{\omega_i}
   =(s_{n-1}\cdots s_i)t_{\omega_{i-1}}
\]
have window notation $[n+1,\ldots,n+i-1,n,i,\ldots,n-1]$ and length
$i(n-i)+i-1$ by the inversion formula. Then both are length additive,
and \eqref{eq:Yi-explicit} follows by solving the corresponding Hecke
identity for $T_{t_{\omega_i}}T_{t_{\omega_{i-1}}}^{-1}=q^{i-n}Y_i$.

Now move $T_\rho$ past the inverses in \eqref{eq:Yi-explicit} and use
$\rho s_{n-1}\cdots s_i=w_{\{1,\ldots,i\}}$. Expanding
$T_{s_k}^{-1}=qT_{s_k}+q-1$ for $k=1,\ldots,i-1$ in that order,
the term $qT_{s_k}$ removes $k$ from the current set $J$, since
$k,k+1\in J$ and $s_kw_J=w_{J\setminus\{k\}}$ increases length by one.
The scalar term keeps $k$. Thus $Y_i$ contributes once for each
$J$ with $\max J=i$, with coefficient
$q^{n-i}q^{i-|J|}(q-1)^{|J|-1}$. Summing over $i$ proves \eqref{eq:e1Y}.
\end{proof}

In the literature,
the elements $w_J$ are exactly the elements $w$ with $w(a)\ge a$ for all $a$ and
$\sum_{a=1}^n(w(a)-a)=n$, that is, the admissible set $\Adm(\omega_1)$ of
\cite{KottwitzRapoport}, and \eqref{eq:e1Y} agrees with Haines' description of
minuscule Bernstein functions \cite{Haines}. The proof above does not use these
results.
For $n=2$ this is $e_1(Y)=qT_{[3,2]}+qT_{[1,4]}+(q-1)T_{[2,3]}$. By
\eqref{eq:trivial-character} the coefficients of $e_j(Y)$ satisfy
$\sum_wq^{-\ell(w)}[T_w]e_j(Y)=e_j(1,q,\ldots,q^{n-1})=q^{\binom j2}\sbinom nj_q$.

\subsection{Finite Fourier transform and flag functions}\label{sec:finite-flags}

Let $G_0=\mathrm{GL}(V)$ and recall the flag vector
$F(A)=\sum_\nu \omega m_\nu F_\nu(A)$ from \eqref{eq:flag-vector}.
On $G_0$, $F_\nu$ is the permutation character of
$G_0/\goodbar{P}_\nu$.

\begin{lemma}
\label{lem:finite-flag-space}
The restrictions $F_\nu|_{G_0}$, $\nu\vdash n$, form a basis of the
character space generated by the permutation modules
$\mathbb C[G_0/\goodbar{P}_\mu]$.
\end{lemma}
\begin{proof}
We have
\begin{equation}
\label{eq:flag-pairing}
 \langle F_\mu,F_\nu\rangle_{G_0}
   =|\goodbar{P}_\mu\backslash G_0/\goodbar{P}_\nu|
   =|S_\mu\backslash S_n/S_\nu|.
\end{equation}
The first equality is Burnside's lemma,
while the second follows from the Bruhat decomposition
for parabolic subgroups \cite[Ch.~IV, \S2, no.~5, Remark~2]{BourbakiLie}. The resulting Gram matrix is
$\langle h_\mu,h_\nu\rangle$, which is invertible, so the $F_\nu|_{G_0}$
are linearly independent. Every partial flag module
is a quotient of the full flag permutation module
$\mathbb C[G_0/\goodbar{I}]$. Its commuting algebra is the finite Hecke algebra
of $S_n$, which is semisimple and has one simple module for each partition
of $n$. Hence the full flag module has at most $p(n)$ distinct irreducible
constituents, while the $p(n)$ independent characters above already lie in
the generated character space, so they form a basis of it.
\end{proof}

Fix a nontrivial additive character $\psi:\fq\to\mathbb C^\times$.
For $u:\End(V)\to\mathbb C$ its additive Fourier transform with respect
to the trace pairing is
\begin{equation}\label{eq:additive-fourier}
 \widehat u(B)=\sum_{A\in\End(V)}u(A)\,\psi\!\left(\operatorname{tr}(AB)\right),
 \quad B\in\End(V).
\end{equation}

This transform is invertible (we have
${\widehat v}(A)=|\End V|\,u(-A)$ for $v=\widehat{u}$), commutes with
conjugation by $\mathrm{GL}(V)$, and for a linear subspace $S\subseteq\End(V)$
satisfies $\widehat{\one_S}=|S|\,\one_{S^\perp}$, where $S^\perp$ is the
annihilator of $S$ under the trace pairing. If $\mathfrak p$ is the stabilizer
of a partial flag $V=V_0\supset V_1\supset\cdots\supset V_s=0$, then
$\mathfrak p^\perp=\{B:\ BV_{i-1}\subseteq V_i\text{ for all }i\}$ consists of
nilpotent endomorphisms.

For the Fourier transform of invariant functions on finite reductive Lie
algebras and its relation to nilpotent orbits, see
\cite{Kawanaka,Lehrer,Letellier}. We use the following elementary
consequence in type $A$.

\begin{lemma}
\label{lem:flag-fourier}
The functions $F_\nu$, $\nu\vdash n$, form a basis of the space of
conjugation-invariant functions $u$ on $\End(V)$ whose Fourier transform
is supported on the nilpotent cone.
\end{lemma}
\begin{proof}
Let $\mathfrak p$ be the algebra preserving a fixed flag $V_\bullet$.
By character orthogonality in \eqref{eq:additive-fourier},
$\hat{\one}_{\mathfrak p}=|\mathfrak p|\,\one_{\mathfrak p^\perp}$.
Under the trace pairing $\mathfrak p^\perp$ consists of the maps
sending $V_i$ into $V_{i+1}$ at each step. Summing over flags of type
$\nu$ gives nilpotent Fourier support for $F_\nu$.
Fourier inversion identifies the space in the statement with the space of
conjugation-invariant functions supported on the nilpotent cone. This space
has dimension $p(n)$, the number of nilpotent orbits. The $F_\nu$ are linearly independent by the preceding
lemma, so they form a basis.
\end{proof}

The flag vector of a nilpotent matrix is a Hall--Littlewood polynomial: if
$N_\lambda$ is nilpotent with Jordan blocks of sizes $\lambda_1,\lambda_2,\ldots$,
then $F(N_\lambda)=\omega\Ht_\lambda[X;0,Q]=\omega\Ht_{\lambda'}[X;Q,0]$ (see
Remark~\ref{rem:mellit-flags}). For example, a regular nilpotent has exactly
one invariant flag of each type, so 
\[F(N_{(n)})=\sum_\nu\omega m_\nu=e_n,\quad
F(0)=\sum_\nu\omega m_\nu\binom n\nu_Q=Q^{\binom n2}\Ht_{(n)}(X;Q^{-1},t).\]

\subsection{Hall--Littlewood polynomials and the elementary Pieri rules}
\label{poly-pieri}
We use the nonsymmetric Hall--Littlewood specialization of the
nonsymmetric Macdonald polynomials as in \cite{Ion}. We write
$y=(y_1,\ldots,y_n)$ for the polynomial variables, anticipating the
substitution $y_i\mapsto Y_i$. The finite Hecke generator acts by
\[
 \mathcal T_i g=
 \frac{(1-q)y_i g+(q y_i-y_{i+1})s_i g}{q(y_i-y_{i+1})}.
\]
For a decreasing vector $\lambda$ set $\mathcal E_\lambda=y^\lambda$, and define
$\mathcal E_{s_i\alpha}=\mathcal T_i^{-1}\mathcal E_\alpha$ when
$\alpha_i>\alpha_{i+1}$. In the spherical polynomial realization, we have
\[
 \one_K \mathcal E_\alpha(Y)=q^{N(\alpha)}C_\alpha,
 \quad C_\alpha=\one_{K\dot t_\alpha I},\quad
 N(\alpha)=\sum_{i<j}\max(\alpha_i,\alpha_j).
\]
This follows because at a descent $\alpha_i>\alpha_{i+1}$,
right multiplication by
$T_i^{-1}$ swaps the corresponding height entries. For the decreasing rearrangement
$\lambda$ of $\alpha$, the normalization exponent is
$N(\alpha)=\sum_{i=1}^n(n-i)\lambda_i$.

For $A\subseteq[n]$ let $\epsilon_A$ be its indicator vector and set
\[
 c(\alpha,A)=\#\{i<j:i\in A,\ j\notin A,\ \alpha_j=\alpha_i+1\}.
\]
Then the elementary Pieri rule in this normalization is
\begin{equation}\label{eq:ns-pieri}
 e_k(y)\mathcal E_\alpha=\sum_{|A|=k}q^{c(\alpha,A)}\mathcal E_{\alpha+\epsilon_A}.
\end{equation}
This is the $\sigma=w_0$ case of \cite[Lemma~4.5.1]{BHMPSunder},
with the parameter inverted. For $\kappa=(\kappa_1,\ldots,\kappa_m)$, let $T$
range over chains $\gamma=\gamma^0,\ldots,\gamma^m=\beta$ with
$\gamma^j-\gamma^{j-1}=\epsilon_{A_j}$ and $|A_j|=\kappa_j$. Iterating the
elementary Pieri rule \eqref{eq:ns-pieri} gives
\begin{equation}\label{eq:polygraph-chain}
 [\mathcal E_\beta]\bigl(e_\kappa(y)\mathcal E_\gamma\bigr)
 =\sum_T q^{c(T)},\quad c(T)=\sum_{j=1}^m c(\gamma^{j-1},A_j).
\end{equation}

For any symmetric polynomial $f$, the same multiplication coefficient
has the following Hecke expression:
\begin{equation}\label{eq:hecke-to-pieri}
 q^{N(\beta)-N(\gamma)}[\mathcal E_\beta]\bigl(f(y)\mathcal E_\gamma\bigr)
 =\sum_{w\in S_n x_\gamma}[T_{x_\beta}]\bigl(f(Y)T_w\bigr).
\end{equation}
Indeed, $C_\gamma=\sum_{w\in S_n x_\gamma}T_w$. Expand $f\mathcal E_\gamma$
in the $\mathcal E$-basis and use $\one_K \mathcal E_\delta(Y)=q^{N(\delta)}C_\delta$.
Since $f(Y)$ is central, taking $[T_{x_\beta}]$ gives
\eqref{eq:hecke-to-pieri}. For a Young subgroup $S_\mu$, the double
coset $S_n x_\alpha S_\mu$ is the disjoint union of the left cosets
$S_n x_\gamma$ over the distinct permutations $\gamma$ of $\alpha$
within its $\mu$-blocks. Summing \eqref{eq:hecke-to-pieri} over these
$\gamma$ gives the multiplication coefficient in
\eqref{eq:window} for $\nu=(n)$.

For a partition $\mu$ padded to $n$ parts, the symmetric
Hall--Littlewood polynomial of Section~\ref{sec:hall-littlewood} satisfies
\[
 P_\mu(y;q)=\sum_{\gamma\in S_n\mu}\mathcal E_\gamma(y),
\]
where the sum is over distinct rearrangements. Since $N(\gamma)=N(\mu)$
and $K\dot t_\mu K$ is the disjoint union of $K\dot t_\gamma I$
over these $\gamma$, summing the formulas for $\one_K \mathcal E_\gamma(Y)$
gives the Satake formula of Section~\ref{heckebg}.
In particular, for any rearrangement $b$ of
$\nu$, the coefficient $[P_\nu](fP_\mu)$ equals
$\sum_{\gamma\in S_n\mu}[\mathcal E_b](f\mathcal E_\gamma)$. The classical Pieri rule
\cite[Chapter~III, Section~3]{Mac} is
\begin{equation}\label{eq:symmetric-pieri}
 e_k P_\mu=\sum_{\nu/\mu\text{ vertical }k\text{-strip}}
 \prod_{h\ge1}\sbinom{m_h(\nu)}{\nu'_h-\mu'_h}_q\,P_\nu .
\end{equation}
Here $\sbinom{a}{b}_q=(q;q)_a/((q;q)_b(q;q)_{a-b})$.

\section{Weights and lattice counts}\label{sec:counts}

In this section we define the weights of pairs of chains and the counts
$\PP_f$, and we prove the elementary properties used in the proof of
Theorem~\ref{main}.
We conclude with Lemma~\ref{lem:fixed-lattice}, the main input for showing
(Lemma~\ref{primitive}) that $\PP^\circ_f(X)$ depends only on the reduction
$\goodbar{X}$, as the second identity in Theorem~\ref{main} predicts.
As above,
$Q$ is a prime power and $q=Q^{-1}$.

\subsection{Weights}

\label{sec:weights}

Fix a composition $\nu$ of $n$ and write $P=P_\nu$. For a symmetric polynomial
$f$ put
\[
 \varphi_f=f(Y)*\one_P\in C_c(P\backslash G/P).
\]
This function is bi-invariant under $P$: it is right $P$-invariant by
construction, and left $P$-invariant because $\one_P=\sum_{\sigma\in S_\nu}T_\sigma$
commutes with the central element $f(Y)$.

\begin{definition}\label{def:weight}
For chains $L_\bullet=h\Lstd$ and $M_\bullet=k\Lstd$ of type $\nu$, the
\emph{weight} of the pair is
\[
 \wt_f(L_\bullet,M_\bullet)=\varphi_f(k^{-1}h)=\int_{k^{-1}hP}f(Y)(v)\,dv
 =[T_w]\bigl(f(Y)*\one_{P}\bigr),
\]
where in the last expression $w\in W$ is the element with $k^{-1}h\in I\dot wI$.
\end{definition}

The definition does not depend on the choice of $h$ and $k$, since
$\varphi_f$ is bi-invariant under $P$, and $\wt_f(gL_\bullet,gM_\bullet)=
\wt_f(L_\bullet,M_\bullet)$ for $g\in G$: the weight depends only on the
relative position of the two chains. For complete chains ($\nu=(1^n)$, $P=I$)
the weight is simply the coefficient $[T_w]f(Y)$, where $w$ is the relative
position. The weight is $\QQ$-linear in $f$.

\begin{example}\label{ex:weights-trivial}
For $f=1$, $\varphi_1=\one_I*\one_P=\one_P$, so $\wt_1(L_\bullet,M_\bullet)=1$
if $L_\bullet=M_\bullet$ and $0$ otherwise. For $f=e_n^k$ we have
$e_n(Y)^k=q^{k\binom n2}T_{\rho^{kn}}=q^{k\binom n2}\one_{z^kI}$, since
$\dot\rho^{\,n}=z\cdot\mathrm{id}$. Hence $\varphi_f=q^{k\binom n2}\one_{z^kP}$
and $\wt_{e_n^k}(L_\bullet,M_\bullet)=q^{k\binom n2}$ if $M_\bullet=z^{-k}L_\bullet$,
and $0$ otherwise.
\end{example}

The next three lemmas describe the weights in general.

\begin{lemma}
\label{lem:weight-refinement}
Let $\widetilde L_\bullet$ be a complete chain refining $L_\bullet$. Then
\[
 \wt_f(L_\bullet,M_\bullet)=\sum_{\widetilde M_\bullet}\wt_f(\widetilde L_\bullet,\widetilde M_\bullet),
\]
the sum over all complete chains $\widetilde M_\bullet$ refining $M_\bullet$.
\end{lemma}
\begin{proof}
Write $\widetilde L_\bullet=h\Lstd(1^n)$, so that $L_\bullet=h\Lstd(\nu)$, and
$M_\bullet=k\Lstd(\nu)$. Since $f(Y)$ commutes with $\one_P$,
\[
 \varphi_f(k^{-1}h)=(\one_P*f(Y))(k^{-1}h)=\int_Pf(Y)(p^{-1}k^{-1}h)\,dp
 =\sum_{p\in P/I}f(Y)(p^{-1}k^{-1}h),
\]
where we used that $p\mapsto f(Y)(p^{-1}y)$ is right $I$-invariant, because
$f(Y)$ is left $I$-invariant, and $\vol(I)=1$. The term for $p$ is the weight
of the pair of complete chains $(h\Lstd(1^n),kp\Lstd(1^n))$, and as $p$ runs over
$P/I$ the chain $kp\Lstd(1^n)$ runs over the complete refinements of $M_\bullet$.
\end{proof}

\begin{lemma}
\label{lem:weight-composition}
For symmetric polynomials $f,h$ and chains $L_\bullet,M_\bullet$ of type $\nu$,
\[
 \wt_{fh}(L_\bullet,M_\bullet)=\sum_{N_\bullet\in\chains_\nu}
 \wt_h(L_\bullet,N_\bullet)\,\wt_f(N_\bullet,M_\bullet),
\]
a finite sum.
\end{lemma}
\begin{proof}
Since $f(Y)$ and $h(Y)$ are central and $\one_P*\one_P=\vol(P)\one_P$,
$\varphi_f*\varphi_h=\vol(P)\varphi_{fh}$. In the convolution
$(\varphi_f*\varphi_h)(y)=\int_G\varphi_f(x)\varphi_h(x^{-1}y)\,dx$ the
integrand is right $P$-invariant in $x$, so
$\varphi_{fh}(y)=\sum_{x\in G/P}\varphi_f(x)\varphi_h(x^{-1}y)$. Take
$y=k^{-1}h_L$ with $L_\bullet=h_L\Lstd$, $M_\bullet=k\Lstd$, and write $x=k^{-1}m$
with $N_\bullet=m\Lstd$. Then $\varphi_f(x)=\wt_f(N_\bullet,M_\bullet)$ and
$\varphi_h(x^{-1}y)=\varphi_h(m^{-1}h_L)=\wt_h(L_\bullet,N_\bullet)$. The sum is
finite because $\varphi_f$ and $\varphi_h$ have compact support.
\end{proof}

\begin{lemma}
\label{lem:weight-support}
For every symmetric polynomial $f$ and every pair of chains
$L_\bullet,M_\bullet$ of the same type,
\begin{equation}\label{eq:weight-inclusion}
 \wt_f(L_\bullet,M_\bullet)\ne0\quad\Longrightarrow\quad
 L_i\subseteq M_i\quad\text{for every }i.
\end{equation}
If $f=e_j$, then moreover $M_i\subseteq z^{-1}L_i$ and $\dim(M_i/L_i)=j$ for
every $i$.
\end{lemma}
\begin{proof}
First let $f=e_j$ and let the chains be complete, with relative position $w$.
By Section~\ref{heckebg}, $[T_w]e_j(Y)\neq0$ implies $w\in\Adm(\omega_j)$, and
by Lemma~\ref{lem:admissible-bounds} then $a\le w(a)\le a+n$ for all $a$ and
$d(w)=j$. Translating by $G$ we may assume $L_\bullet=\Lstd$, and then
$M_\bullet=u\dot w^{-1}\Lstd$ with $u\in I$. Now
$\dot w^{-1}L^\std_i$ is spanned by the $v_b$ with $w(b)>i$, while $L^\std_i$
and $z^{-1}L^\std_i$ are spanned by the $v_b$ with $b>i$ and $b>i-n$. Since
$b\ge w(b)-n$ and $w(b)\ge b$, we get $L^\std_i\subseteq\dot w^{-1}L^\std_i
\subseteq z^{-1}L^\std_i$, with quotient of dimension $\val\det\dot w=d(w)=j$.
Applying $u$, which fixes $L^\std_i$, gives the claims for complete chains.

For partial chains of type $\nu$ and $f=e_j$, Lemma~\ref{lem:weight-refinement}
shows that some pair of complete refinements has nonzero weight,
while the claims for
the refining chains restrict to the members $L_i,M_i$ of the partial chains.
For a product $f=e_{j_1}\cdots e_{j_r}$, Lemma~\ref{lem:weight-composition} gives
a sequence of intermediate chains, each pair of consecutive chains having
nonzero weight for some $e_{j_k}$, so the inclusions compose. These products
span the symmetric polynomials, and the support of a sum lies in the union of
the supports.
\end{proof}

\begin{example}
\label{ex:weights-spherical}
Let $\nu=(n)$, so that chains are single lattices and $P=K$. Set
$c_j=\binom n2-\binom{n-j}2$. Then
\[
 \wt_{e_j}(L,M)=\begin{cases} q^{c_j},& L\subseteq M\subseteq z^{-1}L,\ \dim(M/L)=j,\\
 0,&\text{otherwise.}\end{cases}
\]
Indeed, by Lemma~\ref{lem:weight-support} only such $M$ occur, and the
stabilizer of $L$, which is a conjugate of $K$, acts transitively on the
$\Ga nj$ subspaces $M/L$ of $z^{-1}L/L$. In particular,
all these targets have the same
weight. Their total weight is
\[
 \sum_{M\in G/K}\varphi_{e_j}(m^{-1}h)=\frac1{\vol(K)}\int_G\varphi_{e_j}(g)\,dg
 =\chi_0(e_j(Y))=q^{\binom j2}\sbinom nj_q
\]
by \eqref{eq:trivial-character}, and $\Ga nj=q^{-j(n-j)}\sbinom nj_q$ gives the
value $q^{\binom j2+j(n-j)}=q^{c_j}$. For $n=2$, $j=1$, each of the $Q+1$
lattices $M$ with $L\subset M\subset z^{-1}L$ has weight $q$.
\end{example}

\begin{example}
\label{ex:weights-complete}
Let $n=2$, $\nu=(1,1)$ and $f=e_1$. By Lemma~\ref{lem:weight-support} the
nonzero weights occur only for pairs with $L_i\subset M_i\subseteq z^{-1}L_i$ and
$\dim M_i/L_i=1$, $i=0,1$. From $e_1(Y)=qT_{[3,2]}+qT_{[1,4]}+(q-1)T_{[2,3]}$, the
weight is $q$ if the relative position is $[3,2]$ or $[1,4]$, and $q-1$ if it is
$[2,3]=\rho$. Geometrically, consider the two maps $M_1/L_1\to M_0/L_0$ and
$M_2/L_2\to M_1/L_1$ induced by inclusion, between one-dimensional spaces. The
relative position is $\rho$ exactly when both vanish, i.e.\ when $M_1=L_0$ and
$M_0=z^{-1}L_1$, so that the target is the source shifted by one step.
In the
other two positions exactly one of the maps vanishes.
Lemma~\ref{breaks} gives the corresponding parabolic coefficient.
\end{example}

\subsection{The weighted lattice counts}

\label{sec:counts-def}

Recall the definition \eqref{eq:chain-sum} of $\PP_f(X)$ for
$X\in\Mat_n(\OO)$, and of $\chains^+_\nu$ and $d(L_\bullet)$. By
Lemma~\ref{lem:weight-support}, every target of nonzero weight contains its
source and therefore lies in $\chains^+_\nu$ automatically.

\begin{lemma}
\label{lem:counts-basic}
We have
\begin{enumerate}[label=\textup{(\alph*)}]
\item Each coefficient of $t^d$ in $\PP_f(X)$ is a finite sum.
\item $\PP_f(kXk^{-1})=\PP_f(X)$ for $k\in K$.
\item Each coefficient of $t^d$ in $\PP_f(X)$ is a locally constant function of
$X\in\Mat_n(\OO)$.
\item $\PP_f(0)=f(1,q,\ldots,q^{n-1})\,\PP(0)$, and
$\PP(0)=F(0)\prod_{i=0}^{n-1}(1-Q^it)^{-1}$.
\end{enumerate}
\end{lemma}
\begin{proof}
(a) There are finitely many lattices $L_0$ with $\OO^n\subseteq L_0$ and
$\dim(L_0/\OO^n)=d$, each with finitely many chains of each type, and for a fixed
source only finitely many targets have nonzero weight, since $\varphi_f$ has
compact support. (b) Conjugation by $k\in K$ preserves $\OO^n$, maps chains in
$\chains^+_\nu$ to chains in $\chains^+_\nu$ of the same colength, and preserves
weights and incidences. (c) Each incidence condition $XL_i\subseteq M_i$ is an
open condition on $X$, and (a) gives finitely many of them in each degree. (d)
At $X=0$ every pair with nonzero weight counts. For a fixed source,
$\sum_{M_\bullet}\wt_f(L_\bullet,M_\bullet)=\frac1{\vol(P)}\int_G\varphi_f=\chi_0(f(Y))$,
which is $f(1,q,\ldots,q^{n-1})$ by \eqref{eq:trivial-character}. For $f=1$, the
chains with given $L_0$ correspond to the partial flags in $L_0/zL_0\cong\fq^n$,
and the lattices $L_0\supseteq\OO^n$ of colength $d$ are counted by the
coefficient of $t^d$ in $\prod_{i=0}^{n-1}(1-Q^it)^{-1}$.
\end{proof}

Since $F(0)=Q^{\binom n2}\Ht_{(n)}(X;q,t)$ (Section~\ref{sec:finite-flags}) and
$\Delta_f\Ht_{(n)}=f(1,q,\ldots,q^{n-1})\Ht_{(n)}$, part (d) is the case $X=0$ of
Theorem~\ref{main}.

\subsection{Cores and primitive chains}\label{sec:cores}

Fix $X\in\Mat_n(\OO)$ and put $A=\goodbar X\in\End(V)$. For a lattice
$L_0\supseteq\OO^n$, the sum of all $X$-stable lattices between $\OO^n$ and
$L_0$ is again $X$-stable, and will be called the \emph{core} $C_X(L_0)$. 
A source chain
$L_\bullet$ is \emph{primitive} if $C_X(L_0)=\OO^n$. Identify
$z^{-1}\OO^n/\OO^n$ with $V$ by multiplication by $z$, and put
\[
 B_{L_\bullet}=(L_0\cap z^{-1}\OO^n)/\OO^n\subseteq V .
\]
Equivalently, $B_{L_\bullet}$ is the kernel of the map $V=\OO^n/z\OO^n\to
L_0/zL_0$ induced by the inclusion $\OO^n\subseteq L_0$, 
which is the socle of $L_0/\OO^n$.

\begin{lemma}
We have
\label{lem:primitive-criterion}
\begin{enumerate}[label=\textup{(\alph*)}]
\item $L_\bullet$ is primitive if and only if $B_{L_\bullet}$ contains no nonzero
$A$-invariant subspace. In particular primitivity depends only on $A$ and $L_0$.
\item $B_{kL_\bullet}=B_{L_\bullet}$ for $k\in K_1$.
\item If $L_\bullet$ is $X$-stable and primitive, then $L_0=\OO^n$. Consequently
$\PP^\circ(X)=F(\goodbar X)$.
\end{enumerate}
\end{lemma}
\begin{proof}
(a) If $C=C_X(L_0)\neq\OO^n$, then $(C\cap z^{-1}\OO^n)/\OO^n$ is the nonzero
socle of $C/\OO^n$. It is $X$-stable, $X$ acts on it through $A$, and it lies in
$B_{L_\bullet}$. Conversely, if $W\subseteq B_{L_\bullet}$ is a nonzero $A$-invariant
subspace, its preimage in $z^{-1}\OO^n$ is an $X$-stable lattice $C$ with
$\OO^n\subsetneq C\subseteq L_0$. (b) An element $k=1+zY$ of $K_1$ preserves $z^{-1}\OO^n$ and
acts trivially on $z^{-1}\OO^n/\OO^n$, so
$(kL_0\cap z^{-1}\OO^n)/\OO^n=k\bigl((L_0\cap z^{-1}\OO^n)\bigr)/\OO^n=B_{L_\bullet}$.
(c) An $X$-stable $L_0$ is its own core. The $X$-stable chains with $L_0=\OO^n$
are the preimages of the $A$-stable partial flags in $V$, and they have
colength zero.
\end{proof}

The number of $X$-stable chains of a given type does not depend on the order of
the parts of the type. This is implicit in the definition of $\PP$, where chains
are indexed by partitions, and it is used when chains are split or reordered.

\begin{lemma}\label{lem:type-symmetry}
Let $L_0$ be an $X$-stable lattice and let $\alpha,\alpha'$ be compositions of $n$
that are rearrangements of each other. The numbers of $X$-stable chains of types
$\alpha$ and $\alpha'$ with top lattice $L_0$ are equal. The same holds for
$A$-stable partial flags in $V$, for every $A\in\End(V)$.
\end{lemma}
\begin{proof}
It suffices to treat an exchange of two adjacent parts $\alpha_i,\alpha_{i+1}$
with $1\le i<s$. Fix all members of the chain except $L_i$. Then $L_{i-1}\supseteq
L_{i+1}\supseteq zL_{i-1}$, so $U=L_{i-1}/L_{i+1}$ is an $\fq$-vector space with an
endomorphism $\bar X$ induced by $X$, and the possible $L_i$ are the
$\bar X$-invariant subspaces of $U$ of codimension $\alpha_i$. Their number equals
the number of $\bar X$-invariant subspaces of dimension $\alpha_i$: taking
annihilators matches invariant subspaces of $U$ of codimension $k$ with
invariant subspaces of $U^*$ of dimension $k$ for the transpose, and the
transpose is similar to $\bar X$. The case of flags in $V$ is the same argument.
\end{proof}

\begin{proposition}
\label{prop:core}
For every symmetric polynomial $f$ and $X\in\Mat_n(\OO)$,
\begin{equation}\label{eq:core}
 \PP_f(X)=\sum_{\substack{C\supseteq\OO^n\\XC\subseteq C}}
 t^{\dim(C/\OO^n)}\PP_f^\circ(X_C),
\end{equation}
where $X_C=g_C^{-1}Xg_C$ for any $g_C\in G$ with $g_C\OO^n=C$.
\end{proposition}
Note that $\mathcal{P}^\circ_f(X)$ is invariant under conjugation of
$X$, so this expression is well-defined.
\begin{proof}
Group the source chains by their core $C$, an $X$-stable lattice containing
$\OO^n$. The matrix $X_C$ is integral since $X$ preserves $C$, and it is
well defined up to $K$-conjugacy, which does not change $\PP^\circ_f$ by
Lemma~\ref{lem:counts-basic}(b). The map $L_\bullet\mapsto g_C^{-1}L_\bullet$ is a
bijection from the sources with core $C$ onto the primitive sources for $X_C$,
and $M_\bullet\mapsto g_C^{-1}M_\bullet$ preserves weights and incidences.
By \eqref{eq:weight-inclusion}, $M_0\supseteq L_0\supseteq C$, so the transformed
targets lie in $\chains^+_\nu$, and the colength splits as
$\dim(L_0/C)+\dim(C/\OO^n)$.
\end{proof}

For $f=1$, Lemma~\ref{lem:primitive-criterion}(c) and \eqref{eq:core} give
\begin{equation}\label{eq:primitive-one}
 \PP^\circ(X)=F(\goodbar{X}),\qquad
 \PP(X)=\sum_{\substack{C\supseteq\OO^n\\XC\subseteq C}}t^{\dim(C/\OO^n)}F(\goodbar X_C).
\end{equation}

\begin{example}
\label{ex:primitive-rank-two}
Let $n=2$ and $\nu=(2)$. A lattice $L_0\supsetneq\OO^2$ has $B_{L_\bullet}=V$ if
$L_0/\OO^2$ is not cyclic. 
Otherwise we have $L_0=\OO^2+\OO z^{-d}u$ with $\bar u\neq0$,
and $B_{L_\bullet}$ is the line $\fq\bar u$. Hence, by
Lemma~\ref{lem:primitive-criterion}(a), the primitive lattices are $\OO^2$ and the
cyclic ones generated by $z^{-d}u$ with $\bar u$ not an eigenvector of $A$. 
There
are $Q^{d-1}(Q+1-c)$ of these in colength $d\ge1$, where $c$ is the number of
$A$-invariant lines. This is the input of Example~\ref{ex:rank-two-pointwise}.
\end{example}

\subsection{Fibers over primitive lattices}

\label{sec:fixed-lattice}

We give a second characterization of primitivity in terms of the lifts of
$A\in\End(V)$. Write $E=\Mat_n(\OO)$, $\mathcal L(A)=\{X\in E:\goodbar X=A\}$
and $K_1=1+zE$. For $L\supseteq\OO^n$, let $B_L=\ker(V\to L/zL)$ as in
Section~\ref{sec:cores} and put
\[
 M_L=\Hom_\OO(L,\OO^n)=\{T\in E:TL\subseteq\OO^n\},\quad D_L=zM_L.
\]
By Lemma~\ref{lem:primitive-criterion}(a), we may call $L$ primitive for
$A$ if $B_L$ contains no nonzero $A$-invariant subspace.

\begin{lemma}\label{lem:fixed-lattice}
A lattice $L\supseteq\OO^n$ is primitive for $A$ if and only if for
every two lifts $X,Y$ of $A$ there exist $k\in K_1$ and $N\in D_L$ with
\begin{equation}\label{eq:lift-transitivity}
 Y=k^{-1}Xk+N.
\end{equation}
Moreover, if $L$ is primitive, then for every lift $X$ of $A$ each
fiber of the surjective map
\[
 \pi_{X,L}:K_1\longrightarrow\mathcal L(A)/D_L,\quad
 k\longmapsto k^{-1}Xk+D_L
\]
has Haar probability $Q^{-n\dim_{\fq}(L/\OO^n)}$.
\end{lemma}

\begin{proof}
Let $M=M_L$ and fix $X,Y\in\mathcal L(A)$.
Since $kD_L=D_L$, the condition $\pi_{X,L}(k)=Y+D_L$ is equivalent
to $kY-Xk\in D_L$. Writing $k=1+zT$, we obtain the linear equation
\[
 \psi_{X,Y}(T)=\frac{X-Y}{z}+M,\quad
 \psi_{X,Y}:E\longrightarrow E/M,\quad T\longmapsto TY-XT+M.
\]
The reduction $\goodbar M$ consists of the maps killing $B_L$.
Indeed, $B_L$ is the kernel of $V\to L/zL$, so every map killing
$B_L$ extends along this map to $L/zL\to V$ and lifts since $L$
is free. Modulo $z$, $\psi_{X,Y}$ therefore sends $\bar T$ to
$[\bar T,A]+\goodbar M$. Under the trace pairing,
\[
 \bigl([A,\End(V)]+\goodbar M\bigr)^\perp
 =\{C\in\End(V):CA=AC,\ \operatorname{im}C\subseteq B_L\}.
\]
If $L$ is primitive, every such image is zero. Thus $\psi_{X,Y}$ is
surjective modulo $z$ and hence surjective by Nakayama's lemma.
This proves \eqref{eq:lift-transitivity}.

The map $T\mapsto 1+zT$ carries additive Haar probability on $E$ to
Haar probability on $K_1$, as is clear by reduction modulo each $z^m$.
The fiber over $Y+D_L$ therefore has the measure of a coset of
$\ker\psi_{X,Y}$, namely $|E/M|^{-1}$. In a basis with
$L=\bigoplus_i z^{-a_i}\OO v_i$ and $\OO^n=\bigoplus_i\OO v_i$,
membership in $M$ requires the $i$th column to be divisible by $z^{a_i}$.
Thus $\dim_{\fq}(E/M)=n\sum_i a_i=n\dim_{\fq}(L/\OO^n)$.

Conversely, if $L$ is nonprimitive, choose a simple $\fq[A]$-submodule
$U\subseteq B_L$. By the elementary divisor decomposition of $V$ as an
$\fq[x]$-module with $x$ acting by $A$, some cyclic summand has simple
quotient isomorphic to $U$. Composing $V\twoheadrightarrow U$ with
$U\hookrightarrow V$ gives a nonzero $C$ in the displayed annihilator.
Since the reduction of $(X-Y)/z$ ranges over all of $\End(V)$ as $Y$
varies, the linear equation cannot be solvable for every $Y$.
\end{proof}

Thus the obstruction to reaching every lift is a nonzero endomorphism
commuting with $A$ whose image lies in $B_L$.
Appendix~\ref{app:two-averages} illustrates the lemma for $n=2$ 
and $Q=2$.

\section{Proof of the pointwise Delta theorem}\label{sec:pointwise-proof}

We now carry out the three steps outlined in Section~\ref{sec:strategy}: the
construction of the operators $D_f$
(Section~\ref{sec:existence}), their composition
(Section~\ref{sec:composition}), and their identification with the Delta
operators (Sections~\ref{sec:first-delta}--\ref{sec:diagonalization}). Since the
$e_j$ generate the symmetric polynomials, for the last step it suffices to show
$D_{e_j}=\Delta_{e_j}$ for $1\le j\le n$. We first identify $D_{e_1}$ with
$\Delta_{e_1}$. Since $\Delta_{e_1}$ has simple spectrum and commutes with every $D_f$,
each $D_f$ is then diagonal in the modified Macdonald basis, and a spherical identity comparing
$D_{e_j}$ with $D_{e_n}$ at a single lattice determines the eigenvalues.
Macdonald polynomials enter only through the constant-term formula for
$\Delta_{e_1}$, the distinctness of its eigenvalues, and the evaluation
$\Ht_\lambda[1-u]=\prod_{b\in B_\lambda}(1-ub)$.

\subsection{Existence of the operators \texorpdfstring{$D_f$}{D\_f}}\label{sec:existence}

For a locally constant function $H$ on $E=\Mat_n(\OO)$ and $A\in\End(V)$,
define the average over the lifts of $A$ by
\begin{equation}\label{eq:residual-average}
 (\operatorname{Av}_{\mathrm{fib}}H)(A)
 =\int_E H(X_0+zY)\,dY,\quad \goodbar{X_0}=A,
\end{equation}
where $dY$ is additive Haar probability measure on $E$. Translation
invariance makes this independent of the lift $X_0$. Let
\[
 \mathcal B_f(A)=(\operatorname{Av}_{\mathrm{fib}}\PP_f)(A),\quad
 \mathcal B_f^\circ(A)=(\operatorname{Av}_{\mathrm{fib}}\PP_f^\circ)(A),
\]
taking both averages coefficientwise. For an indicator function the average is
the probability that a lift of $A$ lies in the indicated set. In each
$t$-degree, $\PP_f$ and $\PP_f^\circ$ are finite weighted sums of indicators of
the incidence modules
\begin{equation}\label{eq:incidence-lattice}
 S_{L_\bullet,M_\bullet}
 =\{X\in\Mat_n(\OO):XL_i\subseteq M_i\text{ for every }i\}
\end{equation}
of pairs of nonzero weight, which are $\OO$-submodules of $\Mat_n(\OO)$.
Throughout the proof we use that targets of nonzero weight contain their
sources \eqref{eq:weight-inclusion}.

\begin{lemma}
\label{lem:residual-lattice}
Write $E=\Mat_n(\OO)$, and let a bar denote reduction modulo $z$.
\begin{enumerate}[label=\textup{(\alph*)}]
\item For every $\OO$-submodule $S\subseteq E$ of finite index,
\[
 \Av_{\mathrm{fib}}\one_S
 =Q^{-\dim_{\fq}(zE/(S\cap zE))}\,\one_{\goodbar{S}}.
\]
\item For a pair of chains $(L_\bullet,M_\bullet)$ of type $\nu=(\nu_1,\ldots,\nu_s)$,
let $S=S_{L_\bullet,M_\bullet}$. There is an $\OO$-basis $v_1,\ldots,v_n$ of
$\OO^n$ in which $L_i=\bigoplus_j z^{a_{ij}}\OO v_j$ for all $i$, with
$a_{i1}\ge\cdots\ge a_{in}$ for every $i$. Then $S$ has finite index in $E$.
\end{enumerate}
\end{lemma}
\begin{proof}
(a) The fiber above $A$ misses $S$ unless $A\in\goodbar{S}$. Given a lift
$X\in S$ of $A$, the intersection of the fiber $X+zE$ with $S$ is
$X+(S\cap zE)$, and all cosets of $S\cap zE$ in $zE$ have the same measure.

(b) Write $L_\bullet=u\dot w^{-1}\Lstd$ with $u\in I$ (Section~\ref{sec:lattices}).
The chain $\dot w^{-1}\Lstd$ is spanned by multiples of the standard basis
vectors, so the basis $uv_1,\ldots,uv_n$ of $\OO^n$ diagonalizes every $L_i$. Along
one period $L_0\supset\cdots\supset L_s=zL_0$, each exponent $a_{ij}$ is
nondecreasing in $i$ and increases by exactly one in total, so it increases at a
single step $i_j\in\{1,\ldots,s\}$. Order the basis by decreasing $a_{0j}$, and
among equal $a_{0j}$ by increasing $i_j$. Then $a_{ij}\ge a_{ij'}$ for $j<j'$ and
every $i$: if $a_{0j}>a_{0j'}$ then $a_{ij}\ge a_{0j}\ge a_{0j'}+1\ge a_{ij'}$,
and if $a_{0j}=a_{0j'}$ and $i_j\le i_{j'}$ then $a_{ij}=a_{0j}+[i\ge i_j]\ge
a_{0j'}+[i\ge i_{j'}]=a_{ij'}$.


For $b$ sufficiently large, $z^b E$ sends $L_i$ into $M_i$ for
$0\le i<s$, hence for all $i$ by periodicity. Thus $z^b E\subseteq S$,
so $S$ has finite index.
\end{proof}

\begin{lemma}\label{lem:flag-average}
For every $\nu\vdash n$, $\langle \mathcal B_f,e_\nu\rangle$ lies in the $\mathbb Q[[t]]$-span
of the flag functions $F_\mu$.
\end{lemma}
\begin{proof}
At fixed degree, the coefficient of $\langle\PP_f,e_\nu\rangle$ is a finite
weighted sum of indicators $\one_S$ of the incidence modules
$S=S_{L_\bullet,M_\bullet}$ of \eqref{eq:incidence-lattice}, over pairs of
nonzero weight (Lemma~\ref{lem:counts-basic}(a)). By
Lemma~\ref{lem:residual-lattice}(a), $\Av_{\mathrm{fib}}\one_S$ is a multiple of
$\one_{\goodbar S}$.

Let us show that $\one_{\goodbar S}$ has nilpotent Fourier support. Choose the
basis $v_1,\ldots,v_n$ of Lemma~\ref{lem:residual-lattice}(b). Since
$a_{i1}\ge\cdots\ge a_{in}$, every matrix over $\OO$ that is lower triangular in
this basis preserves each $L_i$, hence maps $L_i$ into $M_i$ by
\eqref{eq:weight-inclusion}, and its reduction lies in $\goodbar S$. Thus
$\goodbar S$ contains the lower triangular matrices in the basis
$\bar v_1,\ldots,\bar v_n$, and $\goodbar S^\perp$ is contained in the space of
strictly lower triangular matrices. Since
$\widehat{\one_{\goodbar S}}=|\goodbar S|\,\one_{\goodbar S^\perp}$, the averaged
coefficient has nilpotent Fourier support. It is also conjugation-invariant, by
Lemma~\ref{lem:counts-basic}(b) and the surjectivity of $K\to\mathrm{GL}(V)$, so
Lemma~\ref{lem:flag-fourier} applies.
\end{proof}

For primitive lattices the fixed-lattice lemma identifies the average
over lifts with an average over conjugates.

\begin{corollary}\label{cor:conjugation-average}
Suppose $L$ is primitive for $A$ and $H:E\to\mathbb C$ is invariant
under translations by $D_L$. Then for every lift $X$ of $A$,
\begin{equation}\label{eq:conjugation-average}
 \int_{K_1}H(k^{-1}Xk)\,dk
 =(\operatorname{Av}_{\mathrm{fib}}H)(A).
\end{equation}
\end{corollary}

\begin{proof}
By Lemma~\ref{lem:fixed-lattice}, both sides are the uniform average
of $H$ on the finite set $\mathcal L(A)/D_L$.
\end{proof}

We can now show that the primitive count depends only on the residue.

\begin{lemma}\label{primitive}
For every $X\in E$ we have $\PP_f^\circ(X)=\mathcal B_f^\circ(\goodbar X)$.
\end{lemma}
\begin{proof}
Fix $A=\goodbar X$, $d$ and $\nu$. For a source chain $L_\bullet$ put
\[
 H_{L_\bullet}(X)=\sum_{M_\bullet\in\chains_\nu^+}
 \wt_f(L_\bullet,M_\bullet)\one_{S_{L_\bullet,M_\bullet}}(X).
\]
Let $\mathcal C$ be the set of sources in $\chains_\nu^+$ of degree
$d$ with $L_0$ primitive for $A$. Since $B_{kL_0}=B_{L_0}$ for
$k\in K_1$, this finite set is a union of $K_1$-orbits. Choosing one
representative $L_\bullet$ in each orbit $O$, we obtain
\begin{equation}\label{eq:primitive-orbit-sum}
\begin{aligned}
 {}[t^d]\langle \PP_f^\circ(X),e_\nu\rangle
 &=\sum_{L_\bullet\in\mathcal C}H_{L_\bullet}(X)\\
 &=\sum_{O\in K_1\backslash\mathcal C}|O|
      \int_{K_1}H_{kL_\bullet}(X)\,dk\\
 &=\sum_{O\in K_1\backslash\mathcal C}|O|
      \int_{K_1}H_{L_\bullet}(k^{-1}Xk)\,dk .
\end{aligned}
\end{equation}
The second equality holds because Haar probability on $K_1$ pushes forward to
the uniform measure on $O$, and the last one follows by writing each target for
$kL_\bullet$ as $kM_\bullet$, since simultaneous change of basis preserves the
weight.

For $N\in D_{L_0}$ and any target of nonzero weight,
$NL_i\subseteq z\OO^n\subseteq zL_0\subseteq L_i\subseteq M_i$
by \eqref{eq:weight-inclusion}. Thus translation by $N$ preserves each
incidence condition and hence $H_{L_\bullet}$. By
Corollary~\ref{cor:conjugation-average}, the last integral in
\eqref{eq:primitive-orbit-sum} equals
$(\operatorname{Av}_{\mathrm{fib}}H_{L_\bullet})(A)$.
Each orbit contribution therefore depends only on $A$, and so do
$\mathcal C$ and the orbit sizes. Hence $\PP_f^\circ(X)$ depends only on $A$,
and it equals its average $\mathcal B_f^\circ(A)$ over the lifts of $A$.
\end{proof}

To compare the unrestricted and primitive averages, we group the sources by
their core as in Proposition~\ref{prop:core}. We also need the parahoric
averages of $\PP$.

\begin{lemma}\label{lem:parahoric}
For every composition $\mu$ of $n$,
\begin{equation}\label{basis}
 E_\mu=\int_G a_\mu(g)\PP(g)\,dg
 =\sum_{\nu\vdash n}\omega m_\nu\sum_{v\in{}^\nu W_+^\mu}t^{d(v)}
 =e_\mu\!\left[\frac{X}{1-t}\right].
\end{equation}
In particular the $E_\mu$, $\mu\vdash n$, form a basis of the degree-$n$
symmetric functions over $\mathbb Q[[t]]$.
\end{lemma}
\begin{proof}
Pairing with $e_\nu$, the integral is
\[
 \frac1{\vol(P_\mu)}\sum_{L_\bullet\in\chains^+_\nu}t^{d(L_\bullet)}
 \vol\{g\in P_\mu: gL_\bullet\subseteq L_\bullet\}
 =\sum_{L_\bullet}t^{d(L_\bullet)}\frac{\vol(\operatorname{Stab}_{P_\mu}L_\bullet)}{\vol(P_\mu)}
 =\sum_{\text{$P_\mu$-orbits}}t^{d},
\]
since $gL_\bullet\subseteq L_\bullet$ forces equality for $g\in P_\mu\subseteq K$.
By \eqref{eq:positivity-window} and the decomposition
$P_\mu\backslash G/P_\nu\cong S_\mu\backslash W/S_\nu$, the $P_\mu$-orbits on
$\chains^+_\nu$ correspond to ${}^\nu W^\mu_+$, with colength $d(v)$.

On the other hand, $\langle e_\mu[X/(1-t)],e_\nu\rangle$ is the coefficient of
$\mathbf z^\nu$ in $\prod_ih_{\mu_i}[X/(1-t)]$. Expanding
$h_{\mu_i}[X+tX+t^2X+\cdots]$, it is the generating function, by total height,
of the ways to assign to the $i$-th block of $\mu$ a multiset of $\mu_i$ pairs
(label, height) $\in\{1,\ldots,\ell(\nu)\}\times\N$, in which the label $a$ is
used $\nu_a$ times in total. Writing $v(i)=\sigma(i)+n\alpha_i$, such assignments
are exactly the double cosets $S_\nu\backslash W_+/S_\mu$, with total height
$d(v)$. The last statement holds because substitution by $X/(1-t)$ is
invertible.
\end{proof}

\begin{lemma}
\label{lem:primitive-plethysm}
The coefficients of the primitive average $\mathcal{B}^\circ_f$
also live in the flag span. They are related to the
non-primitive ones by
\begin{equation}
\label{eq:primitive-plethysm}
 \langle \mathcal B_f^\circ,e_\nu\rangle=\sum_{\lambda\vdash n}\beta_\lambda^\circ(t)F_\lambda,
 \quad
 \langle \mathcal B_f,e_\nu\rangle =\sum_{\mu\vdash n}\beta_\mu(t)F_\mu,\quad
 \beta_\lambda^\circ(t)=\sum_{\mu\vdash n}
 \bigl([e_\lambda]e_\mu[(1-t)X]\bigr)\beta_\mu(t).
\end{equation}
\end{lemma}
\begin{proof}
On the full space of conjugation-invariant functions on $\End(V)$
with values in $\mathbb Q[[t]]$, define
\[
 (\mathcal T h)(A)=\operatorname{Av}_{\mathrm{fib}}(\tilde{h})(A),
 \quad
 \tilde{h}(X)=
 \sum_{\substack{C\supseteq\OO^n\\XC\subseteq C}}
 t^{\dim(C/\OO^n)}h(\goodbar{X}_C).
\]
By Lemma~\ref{primitive}, $\PP_f^\circ(X_C)=\mathcal B_f^\circ(\goodbar{X}_C)$
for every stable $C$, so averaging \eqref{eq:core} gives
$\mathcal B_f=\mathcal T \mathcal B_f^\circ$. For $f=1$, \eqref{eq:primitive-one} gives
$\mathcal T F_\mu=\langle \mathcal B_1,e_\mu\rangle$, so $\mathcal T$ preserves the flag span
by Lemma~\ref{lem:flag-average}. On the full space $\mathcal T=1+O(t)$,
since only $C=\OO^n$ contributes in degree zero. Hence $\mathcal{T}$ is invertible
and
$\mathcal T^{-1}=\sum_{j\ge0}(1-\mathcal T)^j$ also preserves the flag span.

By Frobenius reciprocity and \eqref{basis}, we have
\[
 \langle F_\lambda,\mathcal T F_\mu\rangle_{G_0}
 =\int_G a_\lambda(g)\langle\PP(g),e_\mu\rangle\,dg
 =\left\langle e_\lambda\!\left[\frac X{1-t}\right],e_\mu\right\rangle .
\]
Indeed, averaging $\mathcal B_1$ over $\goodbar P_\lambda$ amounts to averaging
$\PP$ over $P_\lambda$, since the Haar density in \eqref{eq:haar-density}
is constant over it. Substitution by $X/(1-t)$ is self-adjoint in the
Hall pairing, being diagonal on power sums. Since the Gram matrices of
the $F_\lambda$ and $e_\lambda$ agree by \eqref{eq:flag-pairing},
the matrix of $\mathcal T$ in the flag basis is the matrix of this
substitution in the elementary basis. The inverse substitution is
$X\mapsto(1-t)X$, giving \eqref{eq:primitive-plethysm}.
\end{proof}

We can now construct the operators $D_f$.

\begin{proposition}
\label{existence}
For every symmetric polynomial $f$ in $n$ variables, there is a
$\mathbb Q[[t]]$-linear operator $D_f$ on degree-$n$ symmetric functions
over $\mathbb Q[[t]]$ satisfying
\begin{equation}
\label{eq:descent}
D_f\PP(X)=\PP_f(X),\quad
 \PP_f^\circ(X)=D_f\PP^\circ(X)
 =D_fF(\goodbar{X}).
 \end{equation}
It is uniquely determined by either condition.
\end{proposition}
\begin{proof}
By Lemmas~\ref{primitive} and \ref{lem:primitive-plethysm} we have
$\PP_f^\circ(X)=\sum_{\mu\vdash n}F_\mu(\goodbar X)D_f(\omega m_\mu)$,
where we define $D_f$ on the forgotten basis by taking $D_f(\omega m_\mu)$
to be the coefficient of $F_\mu$ in $\mathcal B_f^\circ$. By \eqref{eq:primitive-one}
this gives the primitive identity, and independence of the $F_\mu$
gives uniqueness. Applying \eqref{eq:core} twice gives
\[
 \PP_f(X)=\sum_C t^{\dim(C/\OO^n)}D_f\PP^\circ(X_C)=D_f\PP(X).
\]
Conversely, any operator satisfying the unrestricted identity satisfies
\begin{equation}\label{eq:D-on-E}
 D_fE_\mu=\int_G a_\mu(g)\PP_f(g)\,dg,
\end{equation}
and the $E_\mu$ form a basis by Lemma~\ref{lem:parahoric}. This proves
uniqueness in the unrestricted case.
\end{proof}

\subsection{Composition}\label{sec:composition}

For the adjunction below we use \eqref{eq:chain-sum} to define
$\PP_f(g)$ and $\PP(g)$ for all $g\in G$. In each $t$-degree there are
only finitely many sources and, for each source, finitely many targets
of nonzero weight, independently of $g$. We apply the pointwise identity
only on $G_+$.

Let $\mathcal S_\nu$ be the set of
elements of $G$ preserving the standard chain by inclusion. For a fixed
source $L_\bullet=hL_\bullet^{\rm std}\in\chains_\nu^+$, the contribution at this
source is
\[
 R^f_{L_\bullet}(g)=
 \sum_{\substack{M_\bullet\in\chains_\nu^+\\gL_\bullet\subseteq M_\bullet}}
 \wt_f(L_\bullet,M_\bullet)
 =\int_G f(Y)(v)\one_{\mathcal S_\nu}(vh^{-1}gh)\,dv .
\]
By \eqref{eq:weight-inclusion}, every target of nonzero weight contains the source, so lies in $\chains_\nu^+$. The $v$ giving target $hv^{-1}L_\bullet^{\rm std}=M_\bullet$
form the left coset $P_\nu k^{-1}h$ for $M_\bullet=kL_\bullet^{\rm std}$, and the
integral of $f(Y)$ over it is $(\one_{P_\nu}*f(Y))(k^{-1}h)=\wt_f(L_\bullet,M_\bullet)$.
To compose the pointwise operators we integrate the counts, coefficientwise in
$t$, against test functions on $G$.

\begin{lemma}\label{convolution}
For any compactly supported $I$-bi-invariant $\psi$,
\[
 \int_G\psi(g)\PP_f(g)\,dg
 =\int_G (f(Y)*\psi)(g)\PP(g)\,dg.
\]
\end{lemma}
\begin{proof}
Write $a=f(Y)$ and $S=\mathcal S_\nu$, and fix a source $L_\bullet=hL_\bullet^{\rm std}$.
Let $x=h^{-1}gh$ and $\psi_h(x)=\psi(hxh^{-1})$. Conjugation preserves
$dg$, so the integral for this source is
\[
 \int_G \psi(g)R^f_{L_\bullet}(g)\,dg
 =\int_G\!\int_G a(v)\psi_h(x)\one_S(vx)\,dx\,dv
 =\int_G (a*\psi_h)(y)\one_S(y)\,dy .
\]
The last equality substitutes $y=vx$ at fixed $v$. The integral
in $v$ is then $\int_G a(v)\psi_h(v^{-1}y)\,dv=(a*\psi_h)(y)$.

It remains to relate $a*\psi_h$ to the conjugate of $a*\psi$.
Write $e=\one_I$ and $B_h=\one_{IhI}/\vol(IhI)$. For any
$I$-bi-invariant test $\eta$, averaging its conjugate
$\eta_h(x)=\eta(hxh^{-1})$ gives
\[
 e*\eta_h*e=B_{h^{-1}}*\eta*B_h .
\]
Indeed the left side averages $\eta(hi_1xi_2h^{-1})$ over independent
$i_1,i_2\in I$. The extra outer $I$-factors in the two double coset
averages on the right disappear by the bi-invariance of $\eta$.
Since $a$ is central in the Iwahori--Hecke algebra, we obtain
\[
 e*(a*\psi_h)*e
 =a*B_{h^{-1}}*\psi*B_h
 =B_{h^{-1}}*(a*\psi)*B_h
 =e*(a*\psi)_h*e .
\]
Integration against $\one_S$ gives the same value before and after
averaging on either side by $I$, since $ISI=S$. We can therefore use
$(a*\psi)_h(y)$ in the source integral. Returning to $g=hyh^{-1}$
gives $\int_G(a*\psi)(g)\one_S(h^{-1}gh)\,dg$, the integral for
the same source with $f=1$. Multiplying by its original factor
$t^{d(L_\bullet)}\omega m_\nu$ and summing coefficientwise proves the lemma.
\end{proof}

\begin{proposition}\label{composition}
The assignment $f\mapsto D_f$ is a homomorphism of algebras from
$\mathbb Q[y_1,\ldots,y_n]^{S_n}$ to the $\mathbb Q[[t]]$-linear
endomorphisms of degree-$n$ symmetric functions over $\mathbb Q[[t]]$.
In particular, the pointwise operators commute:
\[
                         D_fD_h=D_{fh}=D_hD_f .
\]
\end{proposition}
\begin{proof}
Every test function $\psi$ in the positive Hecke algebra is supported
in $G_+$. Proposition~\ref{existence}
and Lemma~\ref{convolution} therefore give
\[
 D_f\!\int_G\psi(g)\PP(g)\,dg
 =\int_G(f(Y)*\psi)(g)\PP(g)\,dg.
\]
Apply this first to $a_\mu$ with operator $D_h$, then to
$h(Y)*a_\mu$ with operator $D_f$. Both tests belong to the positive
algebra, so
\[
 D_fD_h E_\mu
 =\int_G(f(Y)*h(Y)*a_\mu)(g)\PP(g)\,dg
 =D_{fh}E_\mu.
\]
The $E_\mu$ form a basis by Lemma~\ref{lem:parahoric}. The defining averages give linearity in $f$
and send the constant polynomial $1$ to the identity by \eqref{eq:descent} and uniqueness.
Finally $fh=hf$ gives commutativity.
\end{proof}

\subsection{The Macdonald operator case}

\label{sec:first-delta}

The goal of this subsection
is to compute $D_{e_1}E_\mu$ and show that it equals $\Delta_{e_1}E_\mu$.

\begin{lemma}\label{breaks}
Let $\Omega$ be the set of $g\in G$ preserving the standard $\mu$-chain
with $\val\det g=1$. For $g\in\Omega$ let $J(g)$ index the singular
diagonal blocks of $\bar g$ in the corresponding flag. Then
\[
 (e_1(Y)*\one_{P_\mu})(g)=
 \begin{cases}
 q^{n-1}(1-q^{-1})^{|J(g)|-1},&g\in\Omega,\\
 0,&g\notin\Omega.
 \end{cases}
\]
\end{lemma}
\begin{proof}
By centrality the product is bi-$P_\mu$-invariant. Each term $w_B$ of
\eqref{eq:e1Y}, $\emptyset\neq B\subseteq\{1,\ldots,n\}$, preserves the chain
and has degree one, so the support
lies in $\Omega$. Conversely, take a monomial representative of a
$P_\mu$-double coset in $\Omega$. Exactly one nonzero entry has
valuation one. The unit entries move weakly forward in block order.
Since each block has as many incoming as outgoing entries, the moves
between distinct blocks form a single increasing path closed by the
entry of valuation one, allowing a loop at a single block. The blocks
on this cycle are precisely those in $J(g)$.

Permuting rows and columns within blocks, we may therefore take the
representative $w_A$ with $A$ consisting of the last positions of the
blocks in $J(g)$. It is increasing on each block, so
$T_{w_A}\one_{P_\mu}=\sum_{\sigma\in S_\mu}T_{w_A\sigma}$.
Moreover, $w_A S_\mu$ contains no other $w_B$. Indeed, for a block $I'$
meeting $B$, the unique element of $I'$ missing from $w_B(I')$ is
$\min(B\cap I')$. For $w_A$ this is the last position of $I'$, forcing
$B=A$ block by block. Thus only the term $T_{w_A}$ contributes to
the coefficient at $w_A$, and \eqref{eq:e1Y} gives the result.
\end{proof}

Fix a composition $\mu$ of $n$
with $\ell$ parts, let $L_i=L_i^{\rm std}$ be the members of the standard
$\mu$-chain, so that $L_0=\OO^n$ and $L_\ell=z\OO^n$, and write $P=P_\mu$. By
\eqref{eq:D-on-E} and Lemma~\ref{convolution},
\[
 D_{e_1}E_\mu=\int_G a_\mu(g)\,\PP_{e_1}(g)\,dg
 =\int_G\bigl(e_1(Y)*a_\mu\bigr)(g)\,\PP(g)\,dg .
\]
Since $a_\mu=\one_P/\vol(P)$, Lemma~\ref{breaks} gives
\begin{equation}\label{eq:D1-Omega}
 D_{e_1}E_\mu=\frac{q^{n-1}}{\vol(P)}
 \int_\Omega(1-q^{-1})^{|J(g)|-1}\,\PP(g)\,dg .
\end{equation}

To evaluate \eqref{eq:D1-Omega}, we lift the decomposition of $\bar g$
into its generalized zero eigenspace and its invertible complement.
This will allow us to compute the contribution of the first summand explicitly
and average over the second.
Let $g\in\Mat_n(\OO)$, and write the characteristic polynomial of $\bar g$ as
$x^R\bar u(x)$ with $\bar u(0)\neq0$. By Hensel's lemma $\chi_g=pu$ with monic
polynomials $p\equiv x^R$ and $u\equiv\bar u$ modulo $z$. The ideal $(p,u)$ of
$\OO[x]$ is the unit ideal. Indeed, $\OO[x]/(p,u)$ is a quotient of the
finitely generated $\OO$-module $\OO[x]/(p)$, and it vanishes modulo $z$
because $x^R$ and $\bar u$ are coprime, so it is zero by Nakayama's lemma. Choose
$\phi,\psi\in\OO[x]$ with $\phi p+\psi u=1$. By the Cayley--Hamilton theorem,
$e_N=\psi(g)u(g)$ and $e_U=\phi(g)p(g)$ are complementary idempotents in
$\OO[g]$, and $\OO^n=N\oplus U$ with $N=e_N\OO^n=\ker p(g)$ and
$U=e_U\OO^n=\ker u(g)$, free of ranks $R$ and $n-R$. Let $g_{\rm nil}=g|_N$ and
$g_{\rm unit}=g|_U$. Every $g$-stable lattice $L$ is stable under $e_N$ and
$e_U$, so $L=(L\cap N_F)\oplus(L\cap U_F)$, where $N_F=N\otimes F$ and
$U_F=U\otimes F$.

For $g\in\Omega$ we put $V_i=L_i/z\OO^n$, so that $V=V_0\supseteq\cdots\supseteq
V_\ell=0$ is the residue flag of type $\mu$, and we let $\bar N=\ker\bar g^{\,n}$ be
the generalized zero eigenspace of $\bar g$. The \emph{nil profile} of $g$ is the
vector $\mathbf r=(r_1,\ldots,r_\ell)$ with
$r_i=\dim(\bar N\cap V_{i-1})/(\bar N\cap V_i)$. It depends only on $\bar g$, and
$\sum_ir_i=\dim\bar N=R$.

\begin{lemma}\label{lem:nil-unit}
Let $g\in\Mat_n(\OO)$ with $\val\det g=1$.
The reduction of $g_{\rm nil}$ is regular nilpotent, and
\begin{equation}\label{eq:nil-unit-split}
 \PP(g)=\frac{e_R[X]}{1-t}\,\PP(g_{\rm unit}),
\end{equation}
where $\PP(g_{\rm unit})$ is computed in rank $n-R$ relative to the lattice $U$.
\end{lemma}

\begin{proof}
Since $\det\bar g=0$ we have $R\ge1$, and since $\det g_{\rm unit}=\pm u(0)$
is a unit, $\val\det g_{\rm nil}=1$, so $p$ is an Eisenstein polynomial. Hence
$\mathcal D=\OO[g_{\rm nil}]\cong\OO[x]/(p)$ is a discrete valuation ring with
uniformizer $\pi=g_{\rm nil}$ and residue field $\fq$, and $z$ is a unit
multiple of $\pi^R$ in $\mathcal D$. The $\mathcal D$-module $N$ is finitely
generated and torsion free of rank one, hence free. So the $g_{\rm nil}$-stable
lattices in $N_F$ are the $\pi^kN$, $k\in\Z$, and those containing $N$ are the
$\pi^{-k}N$, $k\ge0$, of colength $k$. Each quotient
$\pi^{-k}N/z\pi^{-k}N\cong\mathcal D/\pi^R$ is cyclic, so $g_{\rm nil}$ acts on
it as a single nilpotent Jordan block of size $R$, whose invariant subspaces form
one chain. Thus $\pi^{-k}N$ is the top of exactly one $g_{\rm nil}$-stable chain
of each type, and the reduction of $g_{\rm nil}$ is regular nilpotent.

The $g$-stable chains of type $\nu$ whose top contains $\OO^n$ are therefore the
pairs consisting of a $g_{\rm nil}$-stable chain in $N_F$ with top containing
$N$ and a $g_{\rm unit}$-stable chain in $U_F$ with top containing $U$, of types
$\boldsymbol\alpha$ and $\boldsymbol\beta$ with
$\boldsymbol\alpha+\boldsymbol\beta=\nu$. Here $\boldsymbol\alpha$ and
$\boldsymbol\beta$ are weak compositions, a zero part meaning a repeated member,
and colengths add. The nil factor contributes $\sum_{k\ge0}t^k=1/(1-t)$ for every
$\boldsymbol\alpha$, and the unit factor contributes
$\langle\PP(g_{\rm unit}),e_{\boldsymbol\beta}\rangle$, with zero parts omitted
(Lemma~\ref{lem:type-symmetry}). Since $\langle e_R,e_{\boldsymbol\alpha}\rangle=1$
for every weak composition $\boldsymbol\alpha$ of $R$, and
$\langle FG,e_\nu\rangle=\sum_{\boldsymbol\alpha+\boldsymbol\beta=\nu}
\langle F,e_{\boldsymbol\alpha}\rangle\langle G,e_{\boldsymbol\beta}\rangle$ for $F$
and $G$ of degrees $R$ and $n-R$, this gives \eqref{eq:nil-unit-split}.
\end{proof}

Let $\Omega_{\mathbf r}$ be the set of $g\in\Omega$ with nil profile
$\mathbf r$, and put $s=\#\{i:r_i>0\}$ and $\mathbf d=\mu-\mathbf r$.
Since the Hensel projectors preserve the flag, the generalized zero
eigenspace on $V_{i-1}/V_i$ has dimension $r_i$. Thus the $i$-th diagonal
block of $\bar g$ is singular exactly when $r_i>0$, so
$J(g)=\{i:r_i>0\}$ on $\Omega_{\mathbf r}$. Substituting
\eqref{eq:nil-unit-split} into \eqref{eq:D1-Omega} gives
\begin{equation}\label{eq:profile-integral}
 D_{e_1}E_\mu=\sum_{\mathbf r}q^{n-1}(1-q^{-1})^{s-1}
 \frac{e_R[X]}{1-t}\,
 \frac1{\vol(P)}\int_{\Omega_{\mathbf r}}\PP(g_{\rm unit})\,dg ,
\end{equation}
where $0\le r_i\le\mu_i$ and $R=\sum_i r_i>0$ since $\det\bar g=0$.
It remains to average the unit contribution on each stratum.

\begin{lemma}\label{lem:stratum-volume}
For each such $\mathbf r$ we have
\begin{equation}\label{eq:stratum-volume}
 \frac1{\vol(P)}\int_{\Omega_{\mathbf r}}\PP(g_{\rm unit})\,dg=Q^{n-R}E_{\mathbf d},
 \qquad E_{\mathbf d}=\prod_ie_{d_i}\!\left[\frac X{1-t}\right].
\end{equation}
\end{lemma}

\begin{proof}
Fix a $t$-degree $k$ and work modulo $z^a$ with $a\ge\max(2,k+1)$.
Write $P_\alpha(a)$ for the image of $P_\alpha$ in
$\mathrm{GL}_{|\alpha|}(\OO/z^a)$, omitting zero parts.
Membership in $\Omega_{\mathbf r}$ is determined modulo $z^2$.
The splitting modulo $z^a$ is intrinsic, since its two summands are the
kernel and image of $g^{aR}$ on $(\OO/z^a)^n$:
$g_{\rm nil}^R N\subseteq zN$ and $g_{\rm unit}$ is invertible.
Thus the unit block is determined up to change of basis modulo $z^a$.
This suffices to determine $[t^k]\PP(g_{\rm unit})$, since a chain
contributing in degree $k$ has every member between $zU$ and $z^{-k}U$,
and a change of the matrix by a multiple of $z^a$ maps $z^{-k}U$ into $zU$.

The compatible splittings of profile $\mathbf r$ form one $P_\mu(a)$-orbit
with stabilizer $P_{\mathbf r}(a)\times P_{\mathbf d}(a)$. Indeed, choose
bases of the two summands adapted modulo $z$ to their induced flags and
combine them in block order. For the coordinate splitting the matrices
are precisely $h\oplus y$ with $y\in P_{\mathbf d}(a)$ and
$h\in\mathcal N_{\mathbf r}(a)$, where $\mathcal N_{\mathbf r}(a)$ consists
of matrices modulo $z^a$ preserving the standard chain of type $\mathbf r$
with nilpotent reduction and determinant of valuation one.

By \eqref{eq:haar-density}, each residue class in $\Omega_{\mathbf r}$
has measure $Q^n/\lvert P_\mu(a)\rvert$ relative to $\vol(P)$, since
$|\det g|=Q^{-1}$ there and $|\det g|=1$ on $P$. Multiplying by the
orbit size and averaging over $y$ by Lemma~\ref{lem:parahoric} gives,
in degree $k$,
\[
 \frac1{\vol(P)}\int_{\Omega_{\mathbf r}}\PP(g_{\rm unit})\,dg
 =Q^n\frac{|\mathcal N_{\mathbf r}(a)|}{|P_{\mathbf r}(a)|}\,E_{\mathbf d}.
\]

It remains to count $\mathcal N_{\mathbf r}(a)$. By Lemma~\ref{lem:nil-unit},
applied in rank $R$ to a lift of $h$, every $h\in\mathcal N_{\mathbf r}(a)$ has
regular nilpotent reduction. A regular nilpotent $R\times R$ matrix has exactly
one invariant flag of each type, and its centralizer in $\mathrm{GL}_R(\fq)$ is
$\fq[\bar h]^\times$, of order $(Q-1)Q^{R-1}$. Counting pairs consisting of a
regular nilpotent matrix and an invariant flag of type $\mathbf r$ in two ways,
we find $|\goodbar P_{\mathbf r}|/((Q-1)Q^{R-1})$ regular nilpotent matrices in
the parabolic subalgebra of type $\mathbf r$. Fix one, $\bar h$, with constant lift $h_0$.
The lifts of $\bar h$ modulo $z^a$ are the $h_0+zY$ with $Y$
arbitrary modulo $z^{a-1}$, and
$\det(h_0+zY)\equiv z\tr(\operatorname{adj}(\bar h)\,\bar Y)\pmod{z^2}$, since
$\det h_0=0$. As $\bar h$ has corank one, $\operatorname{adj}(\bar h)\neq0$, so a
fraction $1-Q^{-1}$ of the lifts has $\val\det=1$. Therefore
\[
 |\mathcal N_{\mathbf r}(a)|=\frac{|\goodbar P_{\mathbf r}|}{(Q-1)Q^{R-1}}\,
 Q^{R^2(a-1)}(1-Q^{-1})=Q^{-R}|P_{\mathbf r}(a)|.
\]
Substitution gives \eqref{eq:stratum-volume} in every degree $k$.
\end{proof}

\begin{lemma}\label{lem:first-delta}
We have
$D_{e_1}=\Delta_{e_1}$.
\end{lemma}

\begin{proof}
Since
$q^{n-1}(1-q^{-1})^{s-1}Q^{n-R}=q^{R-s}(q-1)^{s-1}$,
substituting \eqref{eq:stratum-volume} into \eqref{eq:profile-integral}
gives
\begin{equation}\label{eq:valuation}
D_{e_1}E_\mu= \sum_{\mathbf r}q^{R-s}(q-1)^{s-1}\,\frac{e_R[X]}{1-t}
 \prod_ie_{d_i}\!\left[\frac X{1-t}\right],
\end{equation}
where $\mathbf r$ ranges over the vectors with $0\le r_i\le\mu_i$ and
$R=\sum_ir_i>0$, and $s=\#\{i:r_i>0\}$ and $d_i=\mu_i-r_i$.
It remains to show that $\Delta_{e_1}E_\mu$ is given by the same expression
since the $E_\mu$ form a basis. 

For this, let $M=(1-q)(1-t)$. 
By the constant-term formula of Garsia,
Haiman and Tesler \cite[Theorem~1.2(a)]{GHT}, for every $\gensymmetric$ of degree $n$,
we have
\[
 M\Delta_{e_1}\gensymmetric=\gensymmetric-[u^0]\,\gensymmetric\!\left[X+\frac Mu\right]\sum_{a\ge0}(-u)^ae_a[X],
\]
where the constant-term operator is denoted by $D_0$ in \cite[(1.8a)]{GHT}.
Taking $\gensymmetric=E_\mu$, we have
\[
 E_\mu\!\left[X+\frac Mu\right]=\prod_i\sum_{r_i=0}^{\mu_i}
 e_{\mu_i-r_i}\!\left[\frac X{1-t}\right]u^{-r_i}e_{r_i}[1-q].
\]
The term $\mathbf r=0$ cancels $E_\mu$. For $R>0$, the factor
$u^{-R}$ pairs with $(-u)^R e_R[X]$. Since $e_r[1-q]=(-q)^{r-1}(1-q)$
for $r>0$, the coefficient of $e_R[X]E_{\mathbf d}$ contributed by
$\mathbf r$ is
\[
 -\frac{(-1)^R}{M}\prod_i e_{r_i}[1-q]
 =-\frac{(-1)^R(-q)^{R-s}(1-q)^s}{(1-q)(1-t)}
 =\frac{q^{R-s}(q-1)^{s-1}}{1-t}.
\]
This gives \eqref{eq:valuation} for $\Delta_{e_1}E_\mu$.

\end{proof}

\subsection{Diagonalization and a spherical identity}\label{sec:diagonalization}

By Proposition~\ref{composition} and Lemma~\ref{lem:first-delta},
$D_fD_{e_1}=D_{fe_1}=D_{e_1}D_f$, so each $D_f$ commutes with $\Delta_{e_1}$. Let
us show that this forces $D_f$ to be diagonal in the modified Macdonald basis.

Fix $q=Q^{-1}$ and work over the field $\QQ((t))$. By
Remark~\ref{rem:ground-ring} the specializations $\Ht_\lambda(X;Q^{-1},t)$ are
well defined, and they are nonzero because $\langle\Ht_\lambda,h_n\rangle=1$.
They are eigenvectors of $\Delta_{e_1}$ with eigenvalues
$B_\lambda(Q^{-1},t)=\sum_{i\ge1}t^{i-1}[\lambda_i]_{Q^{-1}}\in\QQ[t]$. These are
pairwise distinct, because $k\mapsto[k]_{Q^{-1}}=1+Q^{-1}+\cdots+Q^{1-k}$ is
strictly increasing, so the coefficient of $t^{i-1}$ determines $\lambda_i$.
Eigenvectors for distinct eigenvalues are linearly independent, so the $p(n)$
vectors $\Ht_\lambda$ form a basis of the degree-$n$ symmetric functions
over $\QQ((t))$ in which
$\Delta_{e_1}$ is diagonal with distinct eigenvalues. 
An operator commuting with
$\Delta_{e_1}$ preserves each of its eigenlines, hence is diagonal in this
basis. Thus
\[
 D_f\Ht_\lambda=a_f(\lambda)\Ht_\lambda,\qquad a_f(\lambda)\in\QQ((t)),
\]
and $f\mapsto a_f(\lambda)$ is a ring homomorphism for each $\lambda$. It remains
to determine the eigenvalues, for which a single identity suffices.
Recall that $D_{e_0}=1$ and for convenience
set $c_j=\binom{n}{2}-\binom{n-j}{2}$.
\begin{lemma}\label{spherical}
For every degree-$n$ symmetric function $\gensymmetric$ and $0\le j\le n$,
\begin{equation}\label{eq:spherical}
 \langle D_{e_j}\gensymmetric,e_n\rangle=\langle D_{e_n}\gensymmetric,e_jh_{n-j}\rangle.
\end{equation}
\end{lemma}

The $\Delta_j$ operators of course also satisfy this.
For example, for $n=2$, $j=1$ and $\gensymmetric=s_2$, both sides of 
\eqref{eq:spherical} at $D_{e_1}=\Delta_{e_1}$
equal $-qt$: the left side by \eqref{eq:rank-two-delta}, and the right side
because $s_2=(q\Ht_{(11)}-t\Ht_{(2)})/(q-t)$ gives $\nabla s_2=-qt\,s_{11}$ and
$\langle s_{11},e_1h_1\rangle=1$.

\begin{proof}
Both sides are linear in $\gensymmetric$, and the $E_\mu$ form a basis, so it suffices to prove the identity for $\gensymmetric=\PP(g)$,
$g\in G_+$, and then average over $P_\mu$.

On the left, pairing with $e_n$ selects single lattices. By
Example~\ref{ex:weights-spherical}, $\langle D_{e_j}\PP(g),e_n\rangle=\langle\PP_{e_j}(g),e_n\rangle$
is the sum over lattices $L\supseteq\OO^n$ of $t^{d(L)}q^{c_j}$ times the number
of $M$ with $L\subseteq M\subseteq z^{-1}L$, $\dim(M/L)=j$ and $gL\subseteq M$. For
fixed $L$, the condition 
$gL\subseteq M\subseteq z^{-1}L$ requires $zgL\subseteq L$,
and we let
$A$ be the endomorphism of $L/zL$ induced by $zg$. It is nilpotent, since the
characteristic polynomial of $zg$ is congruent to $x^n$ modulo $z$. Sending $M$ to
$zM/zL$ identifies the admissible targets with the $j$-planes of $L/zL$ containing
$\operatorname{im}A$. Let $b=\dim\ker A$, and $m=n-j$.
These $j$-planes correspond to the
subspaces of dimension $j-\operatorname{rk}A=b-m$ of $(L/zL)/\operatorname{im}A$,
which has dimension $b$, so there are $\Ga b{b-m}=\Ga bm$ of them (zero if
$b<m$), and the contribution of $L$ is $t^{d(L)}q^{c_j}\Ga bm\cdot\one[zgL\subseteq L]$.

On the right, by Example~\ref{ex:weights-trivial},
$D_{e_n}\PP(g)=\PP_{e_n}(g)=q^{\binom n2}\PP(zg)$, and we expand
\[
 h_m=\sum_{\alpha\models m}(-1)^{m-\ell(\alpha)}e_\alpha
\]
over the compositions $\alpha$ of $m$. By Lemma~\ref{lem:type-symmetry}, $\langle\PP(zg),e_je_\alpha\rangle$
counts the $zg$-stable chains of type $(j,\alpha)$, read in this order. Such a
chain consists of a $zg$-stable lattice $L\supseteq\OO^n$, an $A$-invariant
$m$-plane $W=L_1/zL\subseteq L/zL$, and an $A|_W$-invariant flag of type $\alpha$
in $W$.

For fixed $L$ and $W$, the alternating sum over $\alpha$ of the numbers of
such flags is $(-1)^m\mu(0,W)$, where $\mu$ is the M\"obius function of the
lattice of $A|_W$-invariant subspaces of $W$ (P.~Hall's formula, \cite{Rota}). If
$A|_W=0$ this lattice is the lattice of all subspaces of $W$, and
$(-1)^m\mu(0,W)=Q^{\binom m2}$. If $A|_W\neq0$, then $\mu(0,W)=0$. Indeed, the
atoms of the lattice are the lines in $W_0=\ker(A|_W)\subsetneq W$, so $W$ is not
a join of atoms, and Rota's cross-cut theorem \cite{Rota} applies.
Alternatively, by induction on $\dim W$, only the subspaces $U$ of $W_0$
contribute to $\mu(0,W)=-\sum_{U\subsetneq W}\mu(0,U)$, and their contributions
add up to zero because $W_0\neq0$. For $m=0$ the contribution is $1$. Summing over the $\Ga bm$ subspaces $W\subseteq\ker A$ of dimension $m$,
the contribution of $L$ to the right side is
\[
 t^{d(L)}q^{\binom n2}Q^{\binom m2}\Ga bm\cdot\one[zgL\subseteq L]
 =t^{d(L)}q^{c_j}\Ga bm\cdot\one[zgL\subseteq L],
\]
since $q^{\binom n2}Q^{\binom m2}=q^{\binom n2-\binom m2}=q^{c_j}$. The two sides
agree lattice by lattice. Summing over $L$ and averaging over each $P_\mu$ gives
\eqref{eq:spherical} on the basis $E_\mu$.
\end{proof}

\begin{remark}[Flags of nilpotent matrices]\label{rem:mellit-flags}
If $A$ is nilpotent and $\lambda$ lists its Jordan block sizes,
Theorem~2.12 of \cite{MellitFlags} gives
$\omega F(A)=\Ht_{\lambda'}[X;Q,0]=\Ht_\lambda[X;0,Q]$.
This gives a second evaluation of the flag count in the proof of
Lemma~\ref{spherical}: there $\lambda'_1=b$, so only the first row contributes in
\eqref{eq:delta-definition}, and
\[
 \langle F(A),e_jh_m\rangle
 = [(-u)^m]\,\Ht_{\lambda'}[1-u;Q,0]
 = [(-u)^m]\prod_{i=0}^{b-1}(1-uQ^i)
 = Q^{\binom m2}\Ga bm .
\]
\end{remark}

\begin{proof}[Proof of Theorem~\ref{main}]
As shown above, each $D_{e_j}$ is diagonal in the basis
$\Ht_\lambda$ (over $\QQ((t))$ and so over $\QQ[[t]]$ by
Remark~\ref{rem:ground-ring}), so we may write
$D_{e_j}\Ht_\lambda=a_j(\lambda)\Ht_\lambda$. By
\eqref{eq:H-ejhnj},
$\langle\Ht_\lambda,e_n\rangle=T_\lambda$ and
$\langle\Ht_\lambda,e_jh_{n-j}\rangle=e_j[B_\lambda]$. Lemma~\ref{spherical} with
$\gensymmetric=\Ht_\lambda$ and $j=0$ gives $T_\lambda=a_n(\lambda)$, and for general $j$ it gives
$a_j(\lambda)T_\lambda=a_n(\lambda)e_j[B_\lambda]$. Hence $a_j(\lambda)=e_j[B_\lambda]$
and $D_{e_j}=\Delta_{e_j}$. Since $f\mapsto D_f$ and $f\mapsto\Delta_f$ are both algebra
homomorphisms and the $e_j$ generate the symmetric polynomials, $D_f=\Delta_f$ for
all $f$, and Proposition~\ref{existence} gives Theorem~\ref{main}.
\end{proof}

For nilpotent $\goodbar X$ of Jordan type $\lambda$,
the flag formula of Remark~\ref{rem:mellit-flags} shows that the primitive theorem evaluates
$\Delta_f$ on the Hall--Littlewood basis $\omega\Ht_\lambda[X;0,Q]$.
One Jordan block gives $e_n$, as in Corollary~\ref{cor:regular-nilpotent}.

\section{Hecke coefficients}

\label{sec:hecke-formula}

We deduce Theorem~\ref{thm:coset} from the pointwise identity of
Theorem~\ref{main} by integrating over each Iwahori double coset $IxI$
and expressing the resulting averages in the standard Hecke basis.

\subsection{Iwahori orbit counts}\label{coeffproof}

The following orbit-counting lemma isolates the geometric calculation
used in all the coefficient formulas. Let
$\mathcal S_\nu=\End(L_\bullet^{\rm std})\cap G$ and, for
$v\in{}^\nu W_+$, let $O_v^I$ be the $I$-orbit of
$\dot v^{-1}L_\bullet^{\rm std}$ in $\chains_\nu^+$.

\begin{lemma}
\label{lem:iwahori-orbit-count}
For $v\in{}^\nu W_+$ and $w\in W_+$, we have
\begin{equation}\label{eq:echelon-volume}
 \vol(I\dot wI\cap\mathcal S_\nu\dot v)
 =
 \begin{cases}
 Q^{\ex_\nu(v,w)},&w\sqsupseteq_\nu v,\\
 0,&\text{otherwise}.
 \end{cases}
\end{equation}
\end{lemma}

\begin{proof}
We use the periodic basis $v_{a+n}=zv_a$ of Section~\ref{windows}. For
$1\le a\le n$ and $b>a$ let $E_{b,a}$ be the $\OO$-linear endomorphism of $F^n$
with $E_{b,a}v_{a+kn}=v_{b+kn}$ for all $k$ and $E_{b,a}v_c=0$ for
$c\not\equiv a\pmod n$, which preserves every $L^\std_i$. Let
$\operatorname{Inv}(w)=\{(a,b)\in\{1,\ldots,n\}\times\Z:\ a<b,\ w(a)>w(b)\}$, a set
with $\ell(w)$ elements, and put
\[
 U_w=\Bigl\{u_c=1+\sum_{(a,b)\in\operatorname{Inv}(w)}c_{ab}E_{b,a}:\ c_{ab}\in\fq\Bigr\}\subseteq I .
\]
These are the echelon coordinates of the affine Bruhat cell \cite{IM}: $I\dot wI$ is
the disjoint union of the $Q^{\ell(w)}$ cosets $I\dot wu$, $u\in U_w$.

Since $\mathcal S_\nu$ is stable under left multiplication by $I$, the coset
$I\dot wu$ lies in $\mathcal S_\nu\dot v$ if and only if $\dot wu\dot v^{-1}\in
\mathcal S_\nu$, i.e.\ $u\dot v^{-1}L^\std_i\subseteq\dot w^{-1}L^\std_i$ for all
$i\in S(\nu)$. Here $\dot v^{-1}L^\std_i$ is spanned by the $v_a$ with $v(a)>i$,
and $\dot w^{-1}L^\std_i$ by the $v_b$ with $w(b)>i$. Since
$u_cv_a=v_a+\sum_bc_{ab}v_b$ (with the coefficients extended periodically), the
condition for a fixed $a$ is that $w(a)>i$ and $w(b)>i$ whenever $c_{ab}\neq0$,
for every block endpoint $i<v(a)$. The strongest of these conditions comes from
the largest endpoint below $v(a)$, namely $i=\lfloor v(a)\rfloor_\nu-1$. Hence
$I\dot wu_c\subseteq\mathcal S_\nu\dot v$ if and only if $w(a)\ge\lfloor
v(a)\rfloor_\nu$ for $1\le a\le n$, and $c_{ab}=0$ for every
$(a,b)\in\operatorname{Inv}(w)$ with $w(b)<\lfloor v(a)\rfloor_\nu$. If
$w\sqsupseteq_\nu v$, the remaining coefficients, indexed by the pairs counted in
\eqref{ex-definition}, are free, and there are $\ex_\nu(v,w)$ of them. Each choice
gives one coset of volume one.
\end{proof}

In terms of chains, the lemma says that $Q^{\ex_\nu(v,w)}$ is the number of
complete chains $M_\bullet$ in the Schubert cell $I\dot w^{-1}\Lstd(1^n)$ with
$M_i\supseteq\dot v^{-1}L^\std_i$ for all block endpoints $i$. For $\nu=(1^n)$
we have $\lfloor m\rfloor_\nu=m$, so $w\sqsupseteq v$ means $w(i)\ge v(i)$ for all
$i$, and
\[
 \ex(v,w)=\#\{(i,j):\ i<j,\ v(i)\le w(j)<w(i)\}.
\]
In general $0\le\ex_\nu(v,w)\le\ell(w)$.

\begin{proposition}\label{prop:test-window}
Let $\phi$ be a compactly supported $I$-bi-invariant
function on $G$ supported in $G_+$. Then, coefficientwise in $t$,
\begin{equation}\label{eq:test-window}
 \int_G\phi(g)\PP(g)\,dg
 =\sum_{\nu\vdash n} \omega m_\nu
   \sum_{v\in{}^\nu W_+}t^{d(v)}
   \sum_{\substack{w\in W_+\\w\sqsupseteq_\nu v}}
     Q^{\ex_\nu(v,w)}[T_w](T_v*\phi).
\end{equation}
\end{proposition}

\begin{proof}
With $f=1$ in \eqref{eq:chain-sum}, the term of $\PP(g)$ indexed by $L_\bullet$ is
$t^{d(L_\bullet)}\omega m_\nu\,\one_{\End(L_\bullet)}(g)$. Integrating this term and grouping
the sources into the $I$-orbits $O^I_v$ (Section~\ref{sec:lattices}) gives
\[
 \int_G\phi(g)\PP(g)\,dg=\sum_{\nu\vdash n} \omega m_\nu
 \sum_{v\in{}^\nu W_+} t^{d(v)}
 \sum_{L_\bullet\in O_v^I}
 \int_{\End(L_\bullet)\cap G}\phi(g)\,dg .
\]
The inner sum has $Q^{\ell(v)}$ terms, and they are equal: for $i\in I$,
$\End(iL_\bullet)=i\End(L_\bullet)i^{-1}$, and $\phi$ is invariant under
conjugation by $I$. At the representative $\dot v^{-1}\Lstd$ the integral is
$\int_{\mathcal S_\nu}\phi(\dot v^{-1}g\dot v)\,dg$. We claim that
\[
 Q^{\ell(v)}\int_{\mathcal S_\nu}\phi(\dot v^{-1}g\dot v)\,dg
 =\int_{\mathcal S_\nu\dot v}(T_v*\phi)(h)\,dh .
\]
Indeed, $(T_v*\phi)(h)=\int_{I\dot vI}\phi(a^{-1}h)\,da$.
Writing $a=i_1\dot vi_2$
and $h=i_1g\dot v$, we see that left $I$-invariance of $\phi$ removes $i_2$, and
$h\in\mathcal S_\nu\dot v$ if and only if $g\in\mathcal S_\nu$, because
$I\mathcal S_\nu=\mathcal S_\nu$. So for each $a$ the integral over $h$ equals
$\int_{\mathcal S_\nu}\phi(\dot v^{-1}g\dot v)\,dg$, and integrating over $a$
gives the factor $\vol(I\dot vI)=Q^{\ell(v)}$. Expanding
$T_v*\phi=\sum_w[T_w](T_v*\phi)\,T_w$ and applying
Lemma~\ref{lem:iwahori-orbit-count},
\begin{equation}\label{eq:iwahori-orbit-count}
 \sum_{L_\bullet\in O_v^I}
   \int_{\End(L_\bullet)\cap G}\phi(g)\,dg
 =
 \sum_{\substack{w\in W_+\\w\sqsupseteq_\nu v}}
 Q^{\ex_\nu(v,w)}[T_w](T_v*\phi).
\end{equation}
Only $w\in W_+$ occur, since $I\dot wI\cap\mathcal S_\nu\dot v\neq\emptyset$ forces
$\dot w\in G_+$. Substitution in the orbit sum proves \eqref{eq:test-window}.
\end{proof}

\begin{proof}[Proof of Theorem~\ref{thm:coset}]
Fix $x\in W_+$. First take $\phi=T_x$ in Proposition~\ref{prop:test-window}.
Comparison with \eqref{eq:Q-combinatorial} gives
\begin{equation}\label{eq:coset-integral}
 \int_G T_x(g)\PP(g)\,dg=q^{-\ell(x)}\mathcal Q_x .
\end{equation}
Since $\vol(I\dot xI)=q^{-\ell(x)}$, $\mathcal Q_x$ is the mean of $\PP$
on this double coset.
By linearity, $\int_Gh\,\PP=\Phi(h)$ for all $h\in\Hp$, which is
\eqref{eq:ov-Phi}.

Next take $\phi=f(Y)T_x$. Since $f(Y)\in\Hp$ by
Lemma~\ref{lem:admissible-bounds} and $\Hp$ is a subalgebra,
$f(Y)T_x\in\Hp$, so the index $y$ in its expansion ranges over $W_+$. In \eqref{eq:test-window} expand
$T_v*(f(Y)T_x)$ as the sum of $[T_y](f(Y)T_x)\,T_vT_y$ over $y\in W_+$.
The remaining $\nu,v,w$ sums are precisely the first specialization
with $x=y$. By Theorem~\ref{main} and Lemma~\ref{convolution} this gives
\[
 q^{-\ell(x)}\Delta_f\mathcal Q_x
 =\int_G T_x(g)\PP_f(g)\,dg
 =\int_G (f(Y)T_x)(g)\PP(g)\,dg
 =\sum_{y\in W_+}q^{-\ell(y)}[T_y](f(Y)T_x)\,\mathcal Q_y .
\]

Multiplying by $q^{\ell(x)}$ proves \eqref{eq:coset-action} at
$q=Q^{-1}$. In each $t$-degree both sides are rational functions of $q$: the
coefficients of $\cQ_y$ are Laurent polynomials, the Hecke coefficients are
polynomials in $q^{\pm1}$, and the matrix of $\Delta_f$ has entries in
$\QQ(q)[[t]]$ (Remark~\ref{rem:ground-ring}). Equality at $q=Q^{-1}$ for all
prime powers $Q$ therefore gives the identity over $\QQ(q)$.
Since the $E_\mu$ form a basis and \eqref{Q:specializations} expresses each
$E_\mu$ as a linear combination of the $\mathcal Q_x$, the $\mathcal Q_x$
span degree $n$ and \eqref{eq:coset-action} determines $\Delta_f$ uniquely.
\end{proof}

\subsection{Combinatorial specializations}

\label{punctual}

We now compute two specializations of the symmetric functions $\cQ_x$,
namely
\begin{equation}
\label{Q:specializations}
 \mathcal Q_\rho=\frac{e_n}{1-t},
 \quad
 \frac{1}{c_\mu}\sum_{\sigma\in S_\mu}q^{-\ell(\sigma)}\mathcal Q_\sigma
 =e_\mu\!\left[\frac{X}{1-t}\right].
\end{equation}
Equation~\eqref{eq:rational-rotation} in Section~\ref{sec:schedules-shuffle}
extends the first equality to the Hikita polynomials $H_{m,n}$ for $m>0$
coprime to $n$.

For the first identity, $T_vT_\rho=T_{v\rho}$, so the window formula
\eqref{eq:Q-combinatorial} requires $v(i+1)\ge\lfloor v(i)\rfloor_\nu$.
Within a block $v^{-1}$ is increasing, so this says $v(i+1)>v(i)$.
An increasing affine permutation is a shift $v=\rho^d$. There is one
positive shift in each degree $d\ge0$, and its exponent is zero.
Thus every $e_\nu$-pairing is $\sum_{d\ge0}t^d$, as claimed.

For the second identity, we average \eqref{eq:coset-integral} over $S_\mu$ and
obtain $\int_G a_\mu(g)\PP(g)\,dg=e_\mu[X/(1-t)]$ by \eqref{basis}.
Equivalently, for an individual $\sigma\in S_n$, Ram's finite Hecke
character formula \cite{Ram1991} gives
$q^{-\ell(\sigma)}\mathcal Q_\sigma
=\sum_{\lambda\vdash n}\chi^\lambda(T_\sigma)s_{\lambda'}[X/(1-t)]$
in the normalization of Section~\ref{heckebg}, and averaging
replaces $\chi^\lambda(T_\sigma)$ by
$\chi^\lambda(a_\mu)=K_{\lambda\mu}$ by Young's rule.

Conversely, the individual formula can be derived from the averaged one.
By \eqref{eq:ov-Phi} and the trace property of Appendix~\ref{sec:rank-two},
$h\mapsto\Phi(h)$ is a trace on the finite Hecke algebra of $S_n$. At
$q=Q^{-1}$ this algebra is semisimple, so the trace has the form
$\sum_\lambda\chi^\lambda(h)\,c_\lambda$ where each $c_\lambda$ is a symmetric
function of degree $n$ over $\QQ[[t]]$. Its
values on the idempotents $a_\mu$ are the functions $E_\mu$ of \eqref{basis}.
Young's rule gives $\chi^\lambda(a_\mu)=K_{\lambda\mu}$, and
$e_\mu=\sum_\lambda K_{\lambda\mu}s_{\lambda'}$, so
$E_\mu=\sum_\lambda K_{\lambda\mu}s_{\lambda'}[X/(1-t)]$. Since the Kostka matrix
is invertible, $c_\lambda=s_{\lambda'}[X/(1-t)]$, which is the formula
$q^{-\ell(\sigma)}\cQ_\sigma=\Phi(T_\sigma)=\sum_\lambda\chi^\lambda(T_\sigma)\,s_{\lambda'}[X/(1-t)]$.

\begin{proof}[Proof of Theorem~\ref{thm:hcpm}]
For $H$ in the finite Hecke algebra put
$\mathcal Q(H)=\sum_{\sigma\in S_n}[T_\sigma]H\,q^{-\ell(\sigma)}
\mathcal Q_\sigma$. By Ram's formula above, $\mathcal Q(H)$ has
$s_{\lambda'}[X/(1-t)]$-coefficient $\chi^\lambda(H)$.
For the sign idempotent this is $K_{\lambda'\mu}$ by Young's rule,
so $\mathcal Q(b_\mu)=h_\mu[X/(1-t)]$.

Write $K(v,w)=\mathbf1_{w\sqsupseteq_\nu v}q^{-\ex_\nu(v,w)}$.
For $w$ left minimal and $\sigma\in S_\nu$ we have
$K(v,\sigma w)=q^{-\ell(\sigma)}K(v,w)$, since permuting values
within blocks adds exactly the inversions of $\sigma$ on accepted pairs.
Since $a_\nu T_{\sigma w}=q^{-\ell(\sigma)}a_\nu T_w$ and
$[T_w](c_\nu a_\nu T_w)=1$, grouping the endpoints in
\eqref{eq:coset-window} by left cosets gives
\[
 \langle\Delta_f\mathcal Q(H),e_\nu\rangle
 =c_\nu\sum_{v,w\in{}^\nu W_+}t^{d(v)}K(v,w)
 [T_w]\!\left(a_\nu T_v f(Y)H\right).
\]
For homogeneous $f$ only $d(w)=d(v)+\deg f$ contributes, so the sum
is finite in each $t$-degree. Taking $H=b_\mu$ and using
$[T_w]A=q^{\ell(w)}\tau(T_{w^{-1}}A)$ gives \eqref{eq:hcpm}.
\end{proof}

We now turn to the rotation. By \eqref{Q:specializations},
multiplying the formula for $\Delta_{e_j}\mathcal Q_\rho$ by $1-t$
gives $\Delta_{e_j}e_n$. In the window sum this cancels the pairs
obtained by a simultaneous shift, leaving only parking functions.
Set
\[
 W_+^\circ=\{v\in W_+:v(n)\le n\},\quad
 \mathcal{PF}_+=\{v\in W_+^\circ:v(i)<v(i+1)+n\ \ (1\le i<n)\}.
\]
Write $ {}^\nu W_+^\circ$ and $ {}^\nu\mathcal{PF}_+$ for their intersections
with $ {}^\nu W_+$. The $(n+1)^{n-1}$ windows in $\mathcal{PF}_+$ index
the affine Springer cells in the parking-function model of
Gorsky--Mazin--Vazirani \cite{gorsky2014rational,carlsson2018affine}. The parabolic subset selects the $\nu$-shuffle reading words.
For $n=2$, $\PF=\{[1,2],[2,1],[3,2]\}$, of degrees $0,0,1$, and
${}^{(2)}\PF=\{[1,2],[3,2]\}$.

\begin{corollary}\label{cor:parking}
For $\nu\vdash n$ and $0\le j\le n$,
\[
 \langle\Delta_{e_j}e_n,e_\nu\rangle
 =\sum_{v\in{}^\nu\mathcal{PF}_+}t^{d(v)}
  \sum_{\substack{w\in W_+\\w\sqsupseteq_\nu v}}
   q^{-\ex_\nu(v,w)}[T_w](e_j(Y)T_{v\rho}).
\]
\end{corollary}
\begin{proof}
Take $x=\rho$ and $f=e_j$ in Corollary~\ref{cor:coset-window}.
Right multiplication of both windows $(v,w)$ by $\rho$ shifts their
positions by one. It preserves the block inequalities, the exponent
\eqref{ex-definition} and the Hecke coefficient, since $T_yT_\rho=T_{y\rho}$.
It increases $d(v)$ by one. Its image among contributing pairs is
exactly those with $v(n)>n$: the inverse shift has positive first entry
$v(n)-n$, and $w(n)\ge\lfloor v(n)\rfloor_\nu>n$ makes the inverse
endpoint positive as well. Thus multiplying by $1-t$ cancels precisely
this image. By \eqref{Q:specializations} the left side becomes
$\langle\Delta_{e_j}e_n,e_\nu\rangle$.

It remains to check the adjacent inequalities for the surviving windows.
Each $T_y$ in $e_j(Y)$ lies below a translation $t_{\one_J}$ in Bruhat
order \cite{Haines}. The simple-generator multiplication rule shows
that an endpoint of $T_yT_{v\rho}$ is $u v\rho$ for a subword $u\le y$
of a reduced expression (with the length-zero factor retained).
Every $u\le t_{\one_J}$ satisfies $u(a)\le a+n$: the translation
satisfies this bound, and removing an inversion by a Bruhat cover
preserves it, since the larger value moves to the later position
(Lemma~\ref{lem:admissible-bounds}).
Consequently an accepted endpoint satisfies
\[
 \lfloor v(i)\rfloor_\nu\le w(i)\le v(i+1)+n=v(i+n+1).
\]
If $v(i+n+1)<v(i)$, the two values lie in the same block, contradicting
the increasing order of $v^{-1}$ there. This gives exactly the required
parking-window restriction.
\end{proof}

In Corollary~\ref{cor:parking} the Hecke coefficients are not individually positive. For $n=2$ and
$j=1$, the source $v=[1,2]$ has the three endpoints $[2,5],[4,3],[3,4]$ of
$e_1(Y)T_\rho$, with coefficients $q,q,q-1$ and exponents $1,1,0$. The source
$[2,1]$ contributes $1$ through the endpoint $[3,4]$, and $[3,2]$ contributes $t$
through $[4,5]$ (the endpoints $[1,6]$ and $[2,7]$ fail the test). This gives
$\langle\Delta_{e_1}e_2,e_{11}\rangle=2+q+t$ and, omitting the non-left-minimal
source $[2,1]$, $\langle\Delta_{e_1}e_2,e_2\rangle=1+q+t$, in agreement with
\eqref{eq:rank-two-delta}.

\section{Polygraph characters}
\label{sec:polygraph-characters}

We apply the calculation in the proof of Theorem~\ref{thm:hcpm}
to the polygraph for $\nu=(n)$ and to $P\otimes P$ for $f=e_n$.
Taking $H=a_\mu$ in that proof and grouping by double cosets gives
\begin{equation}\label{eq:window}
 \left\langle\Delta_f e_\mu\!\left[\frac{X}{1-t}\right],e_\nu\right\rangle
 =\sum_{v\in{}^\nu W_+^\mu}t^{d(v)}
   \sum_{\substack{w\in{}^\nu W_+\\ w\sqsupseteq_\nu v}}
   q^{-\ex_\nu(v,w)}
   [T_w]\!\left(f(Y)\sum_{z\in S_\nu v S_\mu}T_z\right).
\end{equation}

\noindent
To see this, we retain the notation
$K(v,w)=\one_{w\sqsupseteq_\nu v}\,q^{-\ex_\nu(v,w)}=\one_{w\sqsupseteq_\nu v}\,Q^{\ex_\nu(v,w)}$
from the proof of Theorem~\ref{thm:hcpm}.
For a double coset $\mathcal{D}$ in $S_\nu\backslash W_+/S_\mu$, put
$\mathcal{D}_{\min}=\mathcal{D}\cap{}^\nu W_+$, the set of shortest representatives of
its individual left cosets. The following lemma allows us to group the sources by double coset.

\begin{lemma}
\label{lem:rearrangement}
Let $\mu,\nu$ be compositions of $n$, let $v,v'\in{}^\nu W_+$ lie in the same
double coset $S_\nu vS_\mu$, and let $\mathcal D\in S_\nu\backslash W/S_\mu$.
Then
\begin{equation}\label{eq:double-coset-kernel}
 \sum_{w\in\mathcal D\cap{}^\nu W_+}K(v,w)=\sum_{w\in\mathcal D\cap{}^\nu W_+}K(v',w).
\end{equation}
\end{lemma}
\begin{proof}
Number the blocks of $\nu$ in $\Z$ consecutively, and for a window $v$ let
$A_i$ be the index of the block containing $v(i)$, so that $A_{i+n}=A_i+s$, where $s$
is the number of parts of $\nu$. A left-minimal window is determined by its block
sequence, since the values in each block occupy their positions in increasing
order. Let $A$ and $B$ be the block sequences of $v$ and $w\in{}^\nu W_+$. Then
$w\sqsupseteq_\nu v$ if and only if $A_i\le B_i$ for $1\le i\le n$. For $i<j$ and
left-minimal $w$, $w(j)<w(i)$ holds exactly when $B_j<B_i$ (equal blocks are in
increasing order), so
\[
 \ex_\nu(v,w)=\#\{(i,j):1\le i\le n,\ i<j,\ A_i\le B_j<B_i\}
 =\operatorname{inv}(B)-c(A,B)
\]
for accepted pairs, where $\operatorname{inv}(B)=\#\{(i,j):1\le i\le n,\ i<j,\ B_j<B_i\}$
and $c(A,B)=\#\{(i,j):1\le i\le n,\ i<j,\ B_j<A_i\}$. Indeed,
$B_j<A_i\le B_i$
forces $B_j<B_i$.

Right multiplication by $S_\mu$ permutes positions within each $\mu$-block, and
the left-minimal elements of a double coset $S_\nu xS_\mu$ correspond to the
distinct rearrangements of the block sequence of $x$ within the $\mu$-blocks. It
therefore suffices to treat $v'$ whose block sequence $A'$ is obtained from $A$ by
exchanging the entries at two adjacent positions $p,p+1$ of one $\mu$-block. The
endpoints $w\in\mathcal D\cap{}^\nu W_+$ are paired off by exchanging $B_p$ and
$B_{p+1}$, with fixed points when $B_p=B_{p+1}$. We show that the sum of $K$ over
each pair or fixed point is the same for $A$ and $A'$.

Consider the pairs $(i,j)$ counted in $\operatorname{inv}(B)$ and $c(A,B)$, up to
simultaneous translation by $n$. If neither index is congruent to $p$ or $p+1$,
the comparison does not change. If exactly one is, then, since $p$ and $p+1$ are
adjacent, both $p+kn$ and $p+1+kn$ lie on the same side of the other index, and
both comparisons occur. Thus, the total depends on $\{A_p,A_{p+1}\}$ and
$\{B_p,B_{p+1}\}$ only as multisets. If both are, then for translates by a
positive multiple of $n$ all four comparisons between $\{p,p+1\}$ and
$\{p+kn,p+1+kn\}$ occur. The only remaining pair is $(p,p+1)$ itself, which
contributes $[B_{p+1}<B_p]$ to $\operatorname{inv}(B)$ and $[B_{p+1}<A_p]$ to
$c(A,B)$. Likewise the acceptance conditions at positions other than $p,p+1$ are
unchanged. So, up to a common factor, the contribution of a pair of endpoints is
\[
 S(a_1,a_2)=\sum_{(b_1,b_2)}[a_1\le b_1][a_2\le b_2]\,Q^{[b_2<b_1]-[b_2<a_1]},
\]
with $(a_1,a_2)=(A_p,A_{p+1})$ and $(b_1,b_2)$ running over the distinct orders of
$\{B_p,B_{p+1}\}$. We check that $S(a_1,a_2)=S(a_2,a_1)$.

If $B_p=B_{p+1}=b$, there is one order and $S=[a_1\le b][a_2\le b]$. If the
endpoint blocks are $b<c$, the order $(b,c)$ contributes $[a_1\le b][a_2\le c]$, and
the order $(c,b)$ contributes $[a_1\le c][a_2\le b]Q^{1-[a_1>b]}$. Hence $S=1+Q$ if
$a_1,a_2\le b$, whereas $S=1$ if one of $a_1,a_2$ is $\le b$ and the other lies in $(b,c]$
(through the order $(b,c)$ if $a_1\le b$, and through $(c,b)$ with weight $Q^0$ if
$a_2\le b$), and $S=0$ otherwise. In all cases $S$ is symmetric.
\end{proof}

We can now prove \eqref{eq:window}. By \eqref{Q:specializations},
we have
$\mathcal Q(a_\mu)=e_\mu[X/(1-t)]$. Setting $H_v=c_\nu f(Y)a_\nu T_v a_\mu$,
the two symmetrizers and centrality of $f(Y)$
make $[T_w]H_v$ constant on each $\mathcal{D}$. We may therefore apply
\eqref{eq:double-coset-kernel} on each $\mathcal{D}$ and replace $v$ in $K(v,w)$
by the shortest representative $v_0$ of $\mathcal{C}$. Since $d(v)=d(v_0)$,
it remains to sum the Hecke elements:
\[
 \sum_{v\in \mathcal{C}_{\min}}H_v
 =f(Y)\Bigl(\sum_{z\in \mathcal{C}}T_z\Bigr)a_\mu
 =f(Y)\sum_{z\in \mathcal{C}}T_z .
\]
Here length additivity expands $c_\nu a_\nu T_v$ over its left coset, and the
sum over $\mathcal{C}$ is fixed on the right by $a_\mu$. This gives \eqref{eq:window}.

\subsection{Character of the standard polygraph module}

\label{poly-character}

Recall that Haiman's polygraph module $R(n,\ell)$ \cite[Definition~4.1.1]{HaimanJAMS}
is the coordinate ring of configurations of $n$ ordered
points in the plane together with $\ell$ further points chosen from them.
It is free over $\mathbb C[x_1,\ldots,x_n]$ by \cite[Theorem~4.2]{HaimanJAMS}.
Haiman describes a homogeneous basis indexed by grids in \cite[Sections~4.3 and~5.1]{HaimanNotes}. The Hilbert series of the quotient is the weighted
sum over these grids with $q$-statistic $i(\alpha,\beta)$, where $\alpha$ is the initial height vector and $\beta$ lists the marked row in each column (see \cite[pp.~36--37 of the preprint]{HaimanNotes}).

We combine \eqref{eq:window} with Haiman's character
formula to recover the full bigraded Frobenius character of
$\goodbar R(n,\ell)$. The bijection $S_n\backslash W_+\to\mathbb N^n$
sends the coset of $w(i)=\sigma(i)+n\alpha_i$ to its height vector
$\alpha$. For the shortest windows $x_\alpha,x_\beta$, containment is
$\beta\ge\alpha$ coordinatewise. In these coordinates the Bernstein
normalization of Section~\ref{poly-pieri} and the exponent
$\ex(\alpha,\beta)=\ex_{(n)}(x_\alpha,x_\beta)$ are given by
\begin{equation}\label{eq:list-ex}
 N(\alpha)=\sum_{i<j}\max(\alpha_i,\alpha_j),\quad
 \ex(\alpha,\beta)=\sum_{i,j=1}^n
 \bigl((\beta_i-\beta_j-\mathbf1_{j<i})_+
       -(\alpha_i-\beta_j-\mathbf1_{j<i})_+\bigr),
\end{equation}
where $a_+=\max(a,0)$. Write $\gamma^{\downarrow\mu}$ for the decreasing
rearrangement within each consecutive $\mu$-block of $\gamma$, and
$|\gamma|=\sum_i\gamma_i$. The chains $T$ from $\gamma$ to $\beta$ and their weights are as in Section~\ref{poly-pieri}.

\begin{proposition}
\label{prop:hc-vectors}
For $\mu\vdash n$ and $\kappa\vdash\ell$, the Frobenius character of
$\goodbar R(n,\ell)$ is determined by the pairings
\begin{equation}\label{eq:polygraph-pieri}
 \left\langle\operatorname{Frob}_{X,U}\goodbar R(n,\ell),
                  h_\mu(X)e_\kappa(U)\right\rangle_{X,U}
 =\sum_{\substack{\gamma\in\mathbb N^n\\\alpha=\gamma^{\downarrow\mu}}}
 t^{|\gamma|}\sum_{\beta\ge\alpha}
 q^{N(\beta)-N(\alpha)-\ex(\alpha,\beta)}
 \sum_T q^{c(T)}.
\end{equation}
\end{proposition}
\begin{proof}
Replacing the input test $e_\mu[Y]$ by $h_\mu[Y]$ in the polygraph
specialization of $\bar\chi_{e_\kappa}$ gives Haiman's character formula
for the quotient (Section~\ref{hilbbg} and \cite[Theorem~3.18]{HaimanVan}),
\begin{equation}\label{eq:polygraph-delta}
 \left\langle\operatorname{Frob}_{X,U}\goodbar R(n,\ell),
                 h_\mu(X)e_\kappa(U)\right\rangle_{X,U}
 =\left\langle\Delta_{e_\kappa}\!\left(e_\mu\!\left[\frac{X}{1-t}\right]\right),
                e_n\right\rangle .
\end{equation}
Apply \eqref{eq:window} with $\nu=(n)$ and use
Section~\ref{poly-pieri} to convert the double-coset coefficient to
Pieri chains. Since $N(\gamma)=N(\alpha)$ for
$\alpha=\gamma^{\downarrow\mu}$, \eqref{eq:list-ex} gives the stated exponent.
\end{proof}

For $\mu=(1^n)$ and $\kappa=(1^\ell)$, each step of $T$ marks one row
in the next column of Haiman's grid, and the total exponent of $q$ in
\eqref{eq:polygraph-pieri} is $i(\alpha,\beta)$ for this grid, with $\beta$ read from the successive steps of $T$. For general $\mu$ and $\kappa$,
column $j$ marks $\kappa_j$ distinct rows, and the final heights must dominate
the decreasing rearrangement of the initial heights within each $\mu$-block.

The following proposition shows that the formula also gives positive
Schur coefficients in the $S_\ell$ alphabet $U$.

\begin{proposition}\label{prop:schur-multiplication}
For weak compositions $\alpha,\beta\in\mathbb N^n$ and a partition
$\lambda$, one has $[\mathcal E_\beta](s_\lambda \mathcal E_\alpha)\in\mathbb N[q]$.
\end{proposition}
\begin{proof}
Take $\sigma=w_0$ in \cite[Definition~4.4.1]{BHMPSunder}.
By the Pieri rule in Section~\ref{poly-pieri}, the coefficient in the
statement is $[s_\lambda]\mathcal L^{w_0}_{\beta/\alpha}(\mathbf z;q)_{\rm pol}$.
By \cite[Corollary~4.5.7]{BHMPSunder}, this polynomial part is a power
of $q$ times an LLT polynomial evaluated at $q^{-1}$
when $\alpha\le\beta$, and it is zero otherwise. LLT Schur positivity
\cite{GrojnowskiHaiman} therefore gives nonnegative Laurent coefficients.
The Jacobi--Trudi identity in the elementary functions and
\eqref{eq:polygraph-chain} put the coefficient in $\mathbb Z[q]$.
\end{proof}

\subsection{Symmetric Hall--Littlewood formula}

\label{sec:symmetric-hl}

In \cite[Theorem~A]{CarlssonHL} it was shown that the character of an arbitrary
polynomial functor of $B$ without a Procesi factor has the expansion below.
The symmetric analogue of Proposition~\ref{prop:schur-multiplication}
was proposed there as a termwise counting interpretation. The proof there expands the $K$-theoretic version of Nekrasov's contour integral
\cite{NekrasovInstanton} and uses Jing's vertex operators
\cite{JingHL} to collapse the sum over an intermediate partition.

We use the finite inner product of Section~\ref{sec:hall-littlewood}. By
\eqref{eq:finite-hl-norm},
\[
 \frac{[P_\nu](fP_\mu)}{v_\nu(q)}
 =(fP_\mu,P_\nu)_{q,n}.
\]
For partitions $\mu\subseteq\nu$ padded to $n$ parts, the two height
statistics can be read from the column lengths as follows.
\begin{equation}\label{eq:partition-ex}
 \ex(\mu,\nu)=\sum_{h\ge1}(\nu'_h-\mu'_h)(n-\nu'_h),\quad
 N(\mu)=\sum_{h\ge1}\left(\binom{n}{2}-\binom{n-\mu'_h}{2}\right).
\end{equation}
Indeed, $\mu_i<h\le\nu_i$ and $\nu_j<h$ force $i<j$ in the first count,
while the second counts pairs with $\max(\mu_i,\mu_j)\ge h$. Hence
$N(\nu)-N(\mu)-\ex(\mu,\nu)=\sum_{h\ge1}\binom{\nu'_h-\mu'_h}{2}$.

\begin{proposition}\label{prop:symmetric-hl}
For a symmetric polynomial $f$ in $n$ variables,
\[
 \chi_T(H_n,f[B])=\frac{1}{(1-q)^n}
 \sum_{\mu\subseteq\nu}t^{|\mu|}
 \frac{q^{\sum_{h\ge1}\binom{\nu'_h-\mu'_h}{2}}}{v_\nu(q)}
 [P_\nu](fP_\mu).
\]
\end{proposition}
\begin{proof}
Group \eqref{eq:window} with both parabolics equal to
$S_n$ by decreasing rearrangements $\mu,\nu$. Section~\ref{poly-pieri}
gives the coefficient $[P_\nu](fP_\mu)$. Placing equal endpoint
heights $h$ in increasing order of $h$ gives one $q$ per ascent and
the factor $\sbinom{m_h(\nu)+\nu'_{h+1}-\mu'_{h+1}}{m_h(\nu)}_q$.
By Section~\ref{hilbbg} this pairing computes $\chi_T(H_n,(Df)[B])$
for $D=\prod_i(1-qz_i)$. Applying \eqref{eq:symmetric-pieri} to
$D=\sum_k(-q)^ke_k$ on the proposed right side gives the same factor
at each height by the finite $q$-binomial theorem. Substitution of
$f/D$ as a power series in $q$ proves the formula.
\end{proof}

\subsection{Combinatorial nabla formula}

\label{sec:nabla-shuffle}

In \cite{CM} the first author and Mellit gave a combinatorial formula
for $\nabla^k$
in a plethystically transformed basis. For $k=1$ its two-alphabet kernel
is the Frobenius character of the polygraph-type module $M$, the coordinate
ring of the union of the graphs of the permutations of $(\mathbb C^2)^n$.
Equivalently, $M$ is the image of
\[
 \pi:\mathbb C[\mathbf x,\mathbf y,\mathbf z,\mathbf w]
 \to\bigoplus_{\sigma\in S_n}\mathbb C[\mathbf x,\mathbf y],
 \quad
 \pi(g(\mathbf x,\mathbf y,\mathbf z,\mathbf w))
 =\bigl(g(\mathbf x,\mathbf y,\sigma\mathbf x,\sigma\mathbf y)\bigr)_{\sigma\in S_n}.
\]
The identification $M=\Gamma(H_n,P\otimes P)$, the vanishing of higher
cohomology and freeness over $\mathbb C[\mathbf x]$ were conjectured in
\cite[Conjecture~5.8]{CM} and proved in \cite{BoixedaAlvarezLosev2024}.
Thus $\chi_{e_n}(\mu,\nu)$ and $\bar\chi_{e_n}(\mu,\nu)$ are the
$e_\mu[Y]e_\nu[X]$-pairings of the characters of $M$ and its
$x$-variable quotient, respectively.
With $Y$ indexing the action on $\mathbf x$, the quotient
$\goodbar M=M/(x_1,\ldots,x_n)M$ therefore has character
\begin{equation}\label{eq:nabla-reduced-character}
 \operatorname{Frob}_{Y,X}\goodbar M
 =\nabla_X e_n\!\left[\frac{XY}{1-t}\right].
\end{equation}

As in Corollary~\ref{cor:nabla-shift}, multiplication by $e_n(Y)^k$
sends $T_x$ to $q^{k\binom n2}T_{\rho^{kn}x}$. For $x\in{}^\nu W_+$,
left minimality removes the block floor in \eqref{ex-definition}, giving
\begin{equation}\label{eq:nabla-window-dinv}
 \ex_\nu(x,\rho^{kn}x)
 =\#\{(i,j):1\le i\le n,\ j>i,\ 0<x(i)-x(j)<kn\}.
\end{equation}
The following proposition is a window version of \cite[(18)]{CM}.

\begin{proposition}\label{prop:nabla-chromatic}
For $k\ge1$ and $\mu,\nu\vdash n$,
\begin{equation}\label{eq:nabla-parahoric-pairing}
 \left\langle\nabla^k e_\nu\!\left[\frac{X}{1-t}\right],e_\mu\right\rangle
 =\sum_{\substack{w\in{}^\mu W_+\\
       m>\lfloor m\rfloor_\nu\ \Rightarrow\ w(m-1)<w(m)+kn}}
       t^{d(w)}q^{\operatorname{dinv}_k(w)},
\end{equation}
where $\operatorname{dinv}_k(w)=k\binom{n}{2}-\ex_\mu(w,\rho^{kn}w)$.
\end{proposition}
\begin{proof}
Interchange $\mu,\nu$ in \eqref{eq:window}, take $f=e_n^k$ and reindex the
sum within each $\nu$-block by the windows satisfying the displayed
adjacent inequalities.
\end{proof}

\section{Punctual side combinatorics}

\label{sec:consequences-shuffle}

We use Corollary~\ref{cor:parking} to recover the shuffle theorem
and a shift identity for rational shuffle functions. We then propose a
parabolic Pieri rule which would give a schedules-type formula for
$\Delta_{e_j}e_n$.

\subsection{Shuffle theorems}\label{sec:schedules-shuffle}
Take $j=n$ in Corollary~\ref{cor:parking}. Since
$e_n(Y)=q^{\binom{n}{2}}T_{\rho^n}$, the only endpoint is
$v\rho^{n+1}$, which is accepted by the parking-window inequalities. Thus
\begin{equation}\label{eq:shuffle-parking}
 \langle\nabla e_n,e_\nu\rangle
 =\sum_{v\in{}^\nu\mathcal{PF}_+}
 t^{d(v)}q^{\binom{n}{2}-\ex_\nu(v,v\rho^{n+1})}.
\end{equation}
Here $d(v)$ is area and the exponent of $q$ is dinv: the cutoff in
$\ex_\nu$ counts inversions of distance at most $n$, whose complement
among pairs $1\le i<p\le n$ counts $v(p)-n<v(i)<v(p)$.
This is the parking-function formula of the shuffle theorem
\cite{HaglundHaimanLoehrRemmelUlyanov05,carlsson2015proof}.

The exponent equals $\sum_pd_p(v)$, where
$d_p(v)=\#\{r<p:\ v_p-n<v_r<v_p\}$. Indeed, put $m=n+1$. Of all inversions of
$v\rho^m$, the lower cutoff in $\ex_\nu$ omits exactly the pairs $i<h$ with
$v(h+m)<v(i)$: left-minimality removes the block floor since $h+m>i$. These are the
inversions of $v$ at distance greater than $m$, and there are none at distance $m$
by the parking condition. Thus $\ex_\nu$ counts the inversions of $v$ at distance
less than $m$, modulo the period. For $i<p$ the two comparisons are $v_i>v_p$ and
$v_p>v_i+n$, and their complement contributes exactly $\one_{v_p-n<v_i<v_p}$.

\begin{example}
\label{ex:shuffle-rank-two}
For $n=2$, $\PF=\{[1,2],[2,1],[3,2]\}$ with $d=0,0,1$, and the exponents
$\sum_pd_p(v)$ are $1,0,0$. For $\nu=(1,1)$ all three windows are left-minimal,
giving $\langle\nabla e_2,e_{11}\rangle=q+1+t$, 
while for $\nu=(2)$ only $[1,2]$ and $[3,2]$
are, giving $\langle\nabla e_2,e_2\rangle=q+t$. Hence $\nabla e_2=(q+t)\,\omega m_{2}+(1+q+t)\,\omega m_{11}
=s_2+(q+t)s_{11}$, in agreement with \eqref{eq:rank-two-delta}, and the $\omega m_{2}$-coefficient
is the $q,t$-Catalan number $C_2(q,t)=q+t$.
\end{example}

For coprime $m,n>0$, we use the Hikita
polynomial $H_{m,n}[X;q,t]$ of \cite[(2.11)]{bergeron2014rational,Hikita14}. In the monomial basis its defining sum is
\begin{equation}
\label{eq:rational-shuffle-definition}
 H_{m,n}[X]
 =\sum_{\nu\vdash n}m_\nu[X]
   \sum_{\substack{\pi\in\operatorname{Park}_{m,n}\\
        \sigma(\pi)\text{ increasing on each label block of }\nu}}
      t^{\operatorname{area}(\pi)}q^{\operatorname{dinv}(\pi)} .
\end{equation}
Here $\pi$ is an $(m,n)$-Dyck path with column-increasing labels
$1,\ldots,n$ on its north steps, and $\sigma(\pi)$ reads them in
decreasing rank. The block condition means that the labels of each
consecutive block occur in increasing order in this word, as in the
Hall pairing following \cite[(2.16)]{bergeron2014rational}.
We use their corrected $\operatorname{dinv}$, equation~(2.15), so that
$H_{1,n}=e_n$. The coprime rational shuffle
conjecture relates Hikita's parking-function polynomial \cite{Hikita14}
to the operators of Gorsky and Negut \cite{gorsky2015refined}.
For the compositional extension see \cite{bergeron2014rational}, for
the proof see Mellit \cite{Mellit16}, and for a survey see Bergeron
\cite{BergeronRectangularNotes}.
Additionally, Kim and Oh \(\cite{KimOh2026}\) recently proved a related shuffle theorem for torus link homology involving 
tuples of cyclic rational parking functions.

\begin{proposition}\label{prop:rational-rotation}
For coprime $m,n>0$, put $\delta_{m,n}=(m-1)(n-1)/2$. Then
\begin{equation}\label{eq:rational-rotation}
 (1-t)q^{\delta_{m,n}}\mathcal Q_{\rho^m}=H_{m,n}.
\end{equation}
\end{proposition}
\begin{proof}
We have $T_vT_{\rho^m}=T_{v\rho^m}$ in \eqref{eq:Q-combinatorial}.
For a left-minimal $v$, the endpoint condition
$v(i+m)\ge\lfloor v(i)\rfloor_\nu$ is equivalent to $v(i+m)>v(i)$:
within each block the positions of the values are increasing.
Right translation $v\mapsto v\rho$ preserves this condition and the
exponent and raises $d(v)$ by one. Its image consists of the windows
with $v(n)>n$, so multiplication by $1-t$ leaves the
windows with $v(n)\le n$ that are $m$-stable, that is, satisfy
$v(i+m)>v(i)$ for all $i$.

Under the affine parking-function bijection \cite{gorsky2014rational},
give the step of rank $n-v^{-1}(j)$ the label $n+1-j$.
Reading in decreasing rank now reads the indices $j$ in increasing
order of $v^{-1}(j)$. Left minimality therefore makes the labels in
each block of the reversed composition $(\nu_s,\ldots,\nu_1)$ occur
in decreasing order, where $s$ is the number of parts of $\nu$.
This is the elementary pairing of \eqref{eq:rational-shuffle-definition}:
applying $\omega$ complements the inverse descent set, and
$e_{(\nu_s,\ldots,\nu_1)}=e_\nu$.

The ranks have minimum zero by the window normalization, and their
sum is $\binom{n}{2}+nd(v)$. Writing the same ranks as $mi-na_i$ for $0\le i<n$, where $a_i$ is
the horizontal coordinate of the step in row $i$ counted from the bottom, gives
$d(v)=\delta_{m,n}-\sum_i a_i=\operatorname{area}$.
As in the ordinary shuffle computation above, the lower cutoff in
$\ex_\nu(v,v\rho^m)$ removes exactly the inversions of distance greater
than $m$, and stability excludes inversions of distance $m$.
The remaining count is rational co-dinv, so
$\delta_{m,n}-\ex_\nu(v,v\rho^m)=\operatorname{dinv}$.
Pairing the left side of \eqref{eq:rational-rotation} with $e_\nu$
therefore gives the rational parking-function sum of that content.
\end{proof}

\begin{corollary}
For coprime $m,n>0$ and $k\ge0$,
\[
 \nabla^k H_{m,n}=H_{m+kn,n}.
\]
\end{corollary}
\begin{proof}
Apply Corollary~\ref{cor:nabla-shift} to \eqref{eq:rational-rotation}
and use $\delta_{m+kn,n}-\delta_{m,n}=k\binom{n}{2}$.
\end{proof}
Thus one initial identity in each coprime residue class of $m$ modulo
$n$ propagates to the entire class. In particular,
$H_{1,n}=e_n$ gives the full family
$H_{kn+1,n}=\nabla^k e_n$.

\subsection{A schedules conjecture for Delta operators}

\label{sec:delta-schedules}

To extend the shuffle schedules to $\Delta_{e_j}e_n$, consider Corollary~\ref{cor:parking} for general $j$.
The source runs over parking windows of shape $\nu$, while writing the endpoint
as $w\rho$ leaves the incidence weight $q^{-\ex_\nu(v,w\rho)}$.
We group $v$ and $w$ separately and conjecture a positive Pieri rule
for the resulting coefficients.

For any composition $\nu$ of $n$ and source and endpoint double cosets
$\mathcal C,\mathcal D\in S_\nu\backslash W/S_n$ and $0\le j\le n$, set
\begin{equation}\label{eq:two-orbit-hecke}
 H^{(j)}_\nu(\mathcal C,\mathcal D)=
 \sum_{\substack{v\in{}^\nu\mathcal{PF}_+\\v\in\mathcal C}}
 \sum_{\substack{w\in\mathcal D\\w\rho\in W_+\\w\rho\sqsupseteq_\nu v}}
 q^{-\ex_\nu(v,w\rho)}[T_w]\bigl(T_v e_j(Y)\bigr).
\end{equation}
If $\mathcal C$ contains no parking window of type $\nu$, the sum is zero.
Since $e_j(Y)$ is central and $\rho$ has length zero, summing over $\mathcal D$
recovers the contribution of the sources in $\mathcal C$ to
Corollary~\ref{cor:parking} when $\nu\vdash n$
(see Proposition~\ref{prop:parabolic-schedules} below).

For $S\subseteq[n]$, let $t_S=t_{\one_S}$ be the translation by the
indicator vector of $S$. Write $\sigma\in S_n$ for the residue permutation
of $v$, so $v_i\equiv\sigma(i)\pmod n$. Marking the residues in $S$ raises
the corresponding entries by one period:
\[
 (t_Sv)_i=v_i+n\one_{\sigma(i)\in S}.
\]
Set
\[
 I(v,S)=\#\{(r,p):1\le r<p\le n,\ \sigma(r)\in S,\ v_p-n<v_r<v_p\}.
\]
The admissible markings of size $j$ are
\[
 \operatorname{Adm}_j(v)=
 \bigl\{S\subseteq[n]: |S|=j,\
 \{\sigma(p):2\le p\le n,\ v_{p-1}>v_p\}\subseteq S\bigr\}.
\]
\begin{conjecture}
\label{conj:two-orbit-pieri}
For every composition $\nu$ of $n$, every $0\le j\le n$,
and all $\mathcal C,\mathcal D\in S_\nu\backslash W/S_n$,
\begin{equation}\label{eq:two-orbit-pieri}
 H^{(j)}_\nu(\mathcal C,\mathcal D)=
 \sum_{\substack{v\in{}^\nu\mathcal{PF}_+\\v\in\mathcal C}}
 \sum_{\substack{S\in\operatorname{Adm}_j(v)\\t_S v\in\mathcal D}}q^{I(v,S)}.
\end{equation}
\end{conjecture}

At $j=n$ and $\nu=(1^n)$, the contributing source cosets
$\mathcal C_\tau$ are indexed by permutations $\tau\in S_n$.
Write $R_s,R_{s-1},\ldots,R_0$ for the maximal increasing runs of
$\tau$, from left to right. The windows $v\in\mathcal C_\tau$ have
entry set $\{hn+n+1-a:0\le h\le s,\ a\in R_h\}$ and
$d(v)=\operatorname{maj}(\tau)$. With $R_{-1}=\{0\}$ and
$[r]_q=1+q+\cdots+q^{r-1}$, we have
\begin{equation}\label{eq:full-flag-schedule}
 H^{(n)}_{(1^n)}(\mathcal C_\tau,\mathcal D)
 =\mathbf1_{\mathcal D=\rho^n\mathcal C_\tau}
 \prod_{h=0}^{s}\prod_{a\in R_h}
 \bigl[\#\{b\in R_h:b>a\}+\#\{b\in R_{h-1}:b<a\}\bigr]_q .
\end{equation}
Multiplied by $t^{\operatorname{maj}(\tau)}$, this product is the
schedules contribution of $\tau$ to the shuffle theorem \cite{HaglundSergel21}.

Let us prove \eqref{eq:full-flag-schedule}. For $v\in{}^\nu\PF$ write
$C_{v,\nu}=q^{\binom n2-\ex_\nu(v,v\rho^{n+1})}$ for the coefficient of $t^{d(v)}$
in \eqref{eq:shuffle-parking}. For $j=n$ we have $e_n(Y)=q^{\binom n2}T_{\rho^n}$,
so the only endpoint in \eqref{eq:two-orbit-hecke} is $w=v\rho^n=\rho^nv$, which
is accepted, and
$H^{(n)}_\nu(\mathcal C,\mathcal D)=\one_{\mathcal D=\rho^n\mathcal C}
\sum_{v\in{}^\nu\PF\cap\mathcal C}C_{v,\nu}$. For $\nu=(1^n)$ the double coset
$\mathcal C=vS_n$ consists of the orderings of the entry set of $v$, and the
following argument computes the sum.

For $\nu=(1^n)$, fix a positive window $x$ and let $A$ be its set of entries.
Right multiplication by $S_n$ permutes the positions, so $xS_n$ consists of the
orderings of $A$. The schedules product (compare \cite{HaglundSergel21}) is
\[
 \sum_{v\in xS_n\cap{}^{(1^n)}\PF} C_{v,(1^n)}
 =\prod_{b\in A}[w_b]_q,\qquad
 w_b=\one_{b\le n}+\#\{a\in A:\ b-n<a<b\},
 \qquad [s]_q=\sum_{0\le r<s}q^r .
\]
To see this, insert the entries in increasing order. The largest entry $b$ may be
placed just before any existing $a>b-n$, or at the end if $b\le n$. Deleting $b$
preserves admissibility, so these insertions are exhaustive and unique. In order
from left to right they increase $\sum_pd_p$ by $0,\ldots,w_b-1$, since the
increment counts the eligible smaller entries preceding $b$. This proves the
product, including the case of an empty set of orders.

To compare with \eqref{eq:full-flag-schedule}, write an entry of $A$ as
$b=hn+n+1-a$ with $a\in R_h$. Then $b\le n$ exactly when $h=0$, and an entry
$b'=h'n+n+1-c$ with $c\in R_{h'}$ satisfies $b-n<b'<b$ exactly when either
$h'=h$ and $c>a$, or $h'=h-1$ and $c<a$. Hence
$w_b=\#\{c\in R_h:c>a\}+\#\{c\in R_{h-1}:c<a\}$, where the convention
$R_{-1}=\{0\}$ accounts for the term $\one_{b\le n}$, and the product
$\prod_{b\in A}[w_b]_q$ is the product in \eqref{eq:full-flag-schedule}.

\begin{proposition}\label{prop:parabolic-schedules}
For $0\le j\le n$ and $\nu\vdash n$,
\begin{equation}\label{eq:delta-parabolic-schedules}
 \langle\Delta_{e_j}e_n,e_\nu\rangle=
 \sum_{\mathcal C}t^{d(\mathcal C)}
 \sum_{\mathcal D} H^{(j)}_\nu(\mathcal C,\mathcal D),
\end{equation}
where $\mathcal C,\mathcal D\in S_\nu\backslash W/S_n$,
$\mathcal C$ ranges over cosets meeting \({}^\nu\mathcal{PF}_+\), and
$d(\mathcal C)=d(v)$ for any $v\in\mathcal C$.
\end{proposition}
\begin{proof}
Apply Corollary~\ref{cor:parking}. Since $e_j(Y)$ is central and $\rho$ has length zero,
$[T_{w\rho}](e_j(Y)T_{v\rho})=[T_w](T_v e_j(Y))$.
Group the sources $v$ and the shifted endpoints $w$ by their double cosets.
The degree $d(v)=\operatorname{val}_z(\det\dot v)$ is constant on each
source coset, since finite permutations have degree zero. By
\eqref{eq:two-orbit-hecke} the resulting double sum is the pairing with
$e_\nu$.
\end{proof}

If Conjecture~\ref{conj:two-orbit-pieri} holds, each
$H^{(j)}_\nu(\mathcal C,\mathcal D)$ is the positive sum of monomials
$q^{I(v,S)}$ in \eqref{eq:two-orbit-pieri}. Summing over $\mathcal D$
counts every admissible marking
$S\in\operatorname{Adm}_j(v)$ once,
since $t_Sv$ determines its endpoint coset.

At $j=n$ the only marking is $S=\{1,\ldots,n\}$. It is admissible for every
parking window, $t_Sv=\rho^nv$, and $I(v,\{1,\ldots,n\})=\sum_pd_p(v)$ is the
exponent of $C_{v,\nu}$ in \eqref{eq:shuffle-parking}. In particular, 
the conjecture holds
for $j=n$, and for $\nu=(1^n)$ it reduces to \eqref{eq:full-flag-schedule}. The
relation of \eqref{eq:two-orbit-pieri} to the rise and valley versions of the
Delta theorem \cite{dadderio2022compositional,blasiak2023extended,bai2026theta}
remains to be worked out.

\appendix
\section{Illustration of fiberwise averages}
\label{app:two-averages}

We take $n=Q=2$ and $f=e_1$, so $V=\mathbb F_2^2$ and $q=Q^{-1}=1/2$. The six conjugacy classes
in $\End(V)$ are represented by
\[
 0,\quad 1,\quad J=\begin{pmatrix}0&1\\0&0\end{pmatrix},\quad
 1+J=\begin{pmatrix}1&1\\0&1\end{pmatrix},\quad D=\begin{pmatrix}0&0\\0&1\end{pmatrix},\quad
 C=\begin{pmatrix}0&1\\1&1\end{pmatrix}.
\]
The function $F_{(2)}$ is constant, and $F_{(1,1)}(A)$ counts the
$A$-invariant lines among the three lines in $V$. Thus
\[
\newcommand{\classcol}[1]{\makebox[2.2em]{$#1$}}
\begin{array}{c|*{6}{c}}
 A & \classcol{0} & \classcol{1} & \classcol{J} & \classcol{1+J} & \classcol{D} & \classcol{C}\\ \hline
 \text{Class size} & 1&1&3&3&6&2\\
 F_{(2)} & 1&1&1&1&1&1\\
 F_{(1,1)} & 3&3&1&1&2&0
\end{array}
\]

To illustrate the equal Haar probabilities in Lemma~\ref{lem:fixed-lattice},
take $L=z^{-1}\OO e_1\oplus\OO e_2$, $A=C$, and the constant lift $X=C$.
Then $L$ is primitive for $C$ since $B_L=\mathbb F_2 e_1$ is not
$C$-invariant. The map in the lemma is
\[
 \pi_{C,L}:K_1\longrightarrow\mathcal L(C)/D_L,\quad
 k\longmapsto k^{-1}Ck+D_L.
\]
Since $D_L$ consists of the matrices in $zE$ whose first column is
divisible by $z^2$, the four elements of the target are
\[
 C+zU_{u,v}+D_L,\quad
 U_{u,v}=\begin{pmatrix}u&0\\v&0\end{pmatrix},\quad u,v\in\mathbb F_2.
\]
For $k=1+zT$ with $\goodbar T=\left(\begin{smallmatrix}a&b\\c&d\end{smallmatrix}\right)$,
we have $\pi_{C,L}(k)=C+zU_{b+c,a+c+d}+D_L$. Thus
\[
 \pi_{C,L}^{-1}(C+zU_{u,v}+D_L)
 =\left\{k\in K_1:
 k\equiv 1+z\begin{pmatrix}a&u+c\\c&v+a+c\end{pmatrix}
 \pmod{z^2},\quad a,c\in\mathbb F_2\right\}.
\]
Each fiber consists of four of the sixteen residue classes in $K_1$
modulo $z^2$ and has Haar probability $1/4$. For $A=J$ the line $B_L$
is invariant. Here $\pi_{J,L}(k)=J+zU_{c,0}+D_L$, so only two of the
four cosets in $\mathcal L(J)/D_L$ occur in the image.

Let us now illustrate Lemma~\ref{lem:primitive-plethysm}. We order the
partitions as $(2),(1,1)$ and record the two choices of $\nu$ side by side, with
row
$\mu$ giving the coefficient of $F_\mu$ and column $\nu$ the coefficient
of $\omega m_\nu$. In this notation the two averages are
\[
\begin{aligned}
 \mathcal B_{e_1}(A)
 &=\begin{pmatrix}F_{(2)}(A)&F_{(1,1)}(A)\end{pmatrix}
 \underbrace{\begin{pmatrix}
 \dfrac{3}{2(1-t)}&\dfrac{3}{2(1-t)}\\[6pt]
 \dfrac{t}{(1-t)^2}&\dfrac{1+t}{(1-t)^2}
 \end{pmatrix}}_{\beta(t)}
 \begin{pmatrix}\omega m_{(2)}\\ \omega m_{(1,1)}\end{pmatrix},\\[6pt]
 \mathcal B_{e_1}^\circ(A)
 &=\begin{pmatrix}F_{(2)}(A)&F_{(1,1)}(A)\end{pmatrix}
 \underbrace{\begin{pmatrix}
 \tfrac32(1+t)&\tfrac32(1+t)\\[3pt]
 -\tfrac t2&1-\tfrac t2
 \end{pmatrix}}_{\beta^\circ(t)}
 \begin{pmatrix}\omega m_{(2)}\\ \omega m_{(1,1)}\end{pmatrix}.
\end{aligned}
\]
Here the fractions are expanded at $t=0$. To compute the primitive
average, use $\mathcal B_{e_1}^\circ(A)=\Delta_{e_1}F(A)$ by
Theorem~\ref{main}. In degree two, $\omega m_{(2)}=e_2-h_2$ and
$\omega m_{(1,1)}=h_2$, while $h_2+\tfrac12e_2$ and $h_2+te_2$ are the
modified Macdonald eigenvectors with eigenvalues $\tfrac32$ and $1+t$.

Finally, $e_2[(1-t)X]=(1-t^2)e_2-t(1-t)e_1^2$ and
$e_1^2[(1-t)X]=(1-t)^2e_1^2$. Thus the matrix in
Lemma~\ref{lem:primitive-plethysm} takes each column of $\beta(t)$ to the
corresponding column of $\beta^\circ(t)$, so that
\[
 M(t)=\bigl([e_\lambda]e_\mu[(1-t)X]\bigr)_{\lambda,\mu}
 =\begin{pmatrix}1-t^2&0\\-t(1-t)&(1-t)^2\end{pmatrix},
 \quad M(t)\beta(t)=\beta^\circ(t).
\]

The same table checks Lemma~\ref{lem:first-delta} for $n=Q=2$. By
\eqref{eq:D-on-E}, $D_{e_1}E_\mu=\int a_\mu\PP_{e_1}$, and Haar probability on
$P_\mu\subseteq K$ is the uniform measure on $\goodbar P_\mu$ times additive
probability measure on the fibers of reduction, by \eqref{eq:haar-density}.
Hence $D_{e_1}E_\mu$ is the average of $\mathcal B_{e_1}$ over $\goodbar P_\mu$.
For $\mu=(2)$, $\goodbar P_{(2)}=\mathrm{GL}_2(\mathbb F_2)$ consists of the
classes of $1$, $1+J$ and $C$, with $1,3,2$ elements, so the averages of $F_{(2)}$ and
$F_{(1,1)}$ are $1$ and $1$. For $\mu=(1,1)$, $\goodbar P_{(1,1)}=\goodbar I$
consists of $1$ and one conjugate of $1+J$, and the averages are $1$ and $2$.
Multiplying by $\beta(t)$,
\[
 D_{e_1}E_{(2)}=\frac{3-t}{2(1-t)^2}\,\omega m_{(2)}+\frac{5-t}{2(1-t)^2}\,\omega m_{(1,1)},
 \qquad
 D_{e_1}E_{(1,1)}=\frac{3+t}{2(1-t)^2}\,\omega m_{(2)}+\frac{7+t}{2(1-t)^2}\,\omega m_{(1,1)} .
\]
Since $e_1^2=\omega m_{(2)}+2\omega m_{(1,1)}$ and $e_2=\omega m_{(2)}+\omega m_{(1,1)}$,
these agree with \eqref{eq:valuation} at $q=\frac12$, namely
$D_{e_1}E_{(2)}=e_1^2/(1-t)^2+q\,e_2/(1-t)$ and
$D_{e_1}E_{(1,1)}=2e_1^2/(1-t)^2+(q-1)\,e_2/(1-t)$.

\section{Examples in rank two}\label{sec:rank-two}

We illustrate Theorems~\ref{thm:coset} and~\ref{main} for $n=2$.
Both examples can be verified by hand. We need one more property of the map $\Phi$ of
\eqref{eq:intertwiner}. Since $\PP$ is invariant under conjugation by $K$, the
restriction of $\Phi$ to the finite Hecke algebra is a trace: by
\eqref{eq:ov-Phi}, $\Phi(h_1h_2)=\Phi(h_2h_1)$ for $h_2\in\Hp$ whenever $h_1$ is
supported in $K$, because $\iint h_1(v)h_2(y)\PP(vy)\,dv\,dy$ is unchanged when
$\PP(vy)$ is replaced by $\PP(yv)=\PP(v^{-1}(vy)v)$.

\begin{example}[The Hecke side]\label{ex:rank-two-hecke}
For $n=2$ the positive windows of degree $d$ are $[a,2d+3-a]$ with
$1\le a\le 2d+2$, which has length $|d+1-a|$, while the one of length zero is
$\rho^d=[d+1,d+2]$. The simple reflections are $s_1=[2,1]$ and $s_0=[0,3]$, and
$\rho s_1=[3,2]=t_{(1,0)}$, $s_1\rho=[1,4]=t_{(0,1)}$, $s_1\rho s_1=[4,1]$,
$\rho^2=[3,4]=t_{(1,1)}$. The Bernstein elements are
\[
 Y_1=q\,T_{[3,2]},\qquad Y_2=q\,T_{[1,4]}+(q-1)\,T_{[2,3]},
\]
so $e_1(Y)=qT_{[3,2]}+qT_{[1,4]}+(q-1)T_{[2,3]}$ and $e_2(Y)=qT_{[3,4]}$.

The definition \eqref{eq:Q-combinatorial} gives
\[
 \cQ_{[1,2]}=\frac{e_1^2}{(1-t)^2},\quad
 \cQ_{[2,3]}=\frac{e_2}{1-t},\quad
 \cQ_{[2,1]}=e_2\!\left[\tfrac X{1-t}\right]-q\,h_2\!\left[\tfrac X{1-t}\right],\quad
 \cQ_{[3,2]}=\cQ_{[1,4]}=\frac{e_1^2}{(1-t)^2},
\]
and $\cQ_{[4,1]}=(1-q)\frac{e_1^2}{(1-t)^2}+q\frac{e_2}{1-t}$. To see how
\eqref{eq:Q-combinatorial} works, take $x=[3,2]$ and the coefficient of $t^0$.
For $\nu=(2)$ the only left-minimal positive window of degree $0$ is
$v=[1,2]$, and $T_vT_x=T_{[3,2]}$. The endpoint $w=[3,2]$ passes the test
$w\sqsupseteq_{(2)}v$, and the only pair counted by $\ex_{(2)}(v,w)$ is
$(i,j)=(1,2)$, so the contribution is $q^{1-1}=1=\langle e_1^2,e_2\rangle$. For
$\nu=(1,1)$ the windows $[1,2]$ and $[2,1]$ contribute $1$ each, through the
endpoints $[3,2]$ and $[4,1]$, giving $2=\langle e_1^2,e_1^2\rangle$.

In the Schur basis, $\Ht_{(2)}=s_2+qs_{11}$ and $\Ht_{(11)}=s_2+ts_{11}$, so
\[
 \Delta_{e_1}s_2=s_2-qt\,s_{11},\qquad \Delta_{e_1}s_{11}=s_2+(1+q+t)\,s_{11},
\]
and in particular $\Delta_{e_1}e_1^2=2e_1^2+(q-1)(1-t)e_2$. Theorem~\ref{thm:coset}
for $x=1$ and $f=e_1$ reads
\[
 \Delta_{e_1}\cQ_{[1,2]}=\cQ_{[3,2]}+\cQ_{[1,4]}+(q-1)\,\cQ_{[2,3]},
\]
and both sides equal $2e_1^2/(1-t)^2+(q-1)e_2/(1-t)$. For $x=s_1$ one has
$e_1(Y)T_{s_1}=qT_{[4,1]}+T_{[2,3]}$, and Theorem~\ref{thm:coset} reads
$\Delta_{e_1}\cQ_{[2,1]}=\cQ_{[4,1]}+q\,\cQ_{[2,3]}$, so both sides equal
$(1-q)e_1^2/(1-t)^2+2q\,e_2/(1-t)$.

Finally, the trace property of $\Phi$ explains $\cQ_{[3,2]}=\cQ_{[1,4]}$:
since $T_{[3,2]}=T_\rho T_{s_1}$ and $T_{[1,4]}=T_{s_1}T_\rho$, we have
$\Phi(T_{[3,2]})=\Phi(T_{[1,4]})$.
\end{example}

\begin{example}[The pointwise side]\label{ex:rank-two-pointwise}
Let $n=2$, $f=e_1$, and pair with $e_2$, so that only single lattices
$\nu=(2)$ contribute. For single lattices the weight of $e_1$ is $q$ for each
target $M\supset L$ with $\dim M/L=1$ and $M\subseteq z^{-1}L$, and zero otherwise
(Example~\ref{ex:weights-spherical}). Let $A=\goodbar X$ and let $c$ be the
number of $A$-invariant lines in $V=\fq^2$. Then $c=Q+1,1,2,0$ when $A$ is
scalar, regular nilpotent (or more generally has a single eigenvalue and is not
scalar), split regular semisimple, or elliptic. The flag vector is
$F(A)=\omega m_{2}+c\,\omega m_{11}$.

A lattice $L\supseteq\OO^2$ is primitive exactly when $L=\OO^2$ or
$L/\OO^2$ is cyclic, generated by the class of $z^{-d}u$ with $\bar u$ not an
eigenvector of $A$. Let us count the admissible targets for each primitive $L$.

If $L=\OO^2$, every one of the $Q+1$ targets contains $XL$,
contributing $q(Q+1)=1+q$. If $d=1$, the image of $XL=X\OO^2+\OO z^{-1}Xu$ in
$z^{-1}L/L$ is the line spanned by $z^{-1}Xu$, which is nonzero because $\bar u$
is not an eigenvector. Thus, exactly one target works, and there are $Q+1-c$ such
lattices. If $d\ge2$, then $XL\not\subseteq z^{-1}L$, again because $\bar u$ is
not an eigenvector, so there are no targets. Hence
\[
 \langle\PP^\circ_{e_1}(X),e_2\rangle=(1+q)+(1+q-qc)\,t .
\]
On the other hand, with $\omega m_{2}=s_{11}-s_2$ and $\omega m_{11}=s_2$, the formulas of
Example~\ref{ex:rank-two-hecke} give
$\Delta_{e_1}\omega m_{2}=(1+q)(1+t)s_{11}$ and $\Delta_{e_1}\omega m_{11}=s_2-qts_{11}$, so
\[
 \langle\Delta_{e_1}F(A),e_2\rangle=(1+q)(1+t)-qct=(1+q)+(1+q-qc)\,t,
\]
as Theorem~\ref{main} predicts. Observe that the left side was computed from
$X$, while the answer depends only on the number $c$ attached to $\goodbar X$.
\end{example}

\section{Index of notation}\label{sec:notation}

\begin{center}
\small
\renewcommand{\arraystretch}{1.15}
\begin{longtable}{@{}p{3.5cm}p{9.0cm}p{2.3cm}@{}}
\toprule
Symbol & Meaning & Where\\
\midrule
\endhead
\multicolumn{3}{@{}l}{\emph{Symmetric functions}}\\
$\Lambda$ & ring of symmetric functions over $\QQ$ & \S\ref{symbg}\\
$\omega m_\lambda$ & forgotten basis, dual to $e_\lambda$ & \S\ref{symbg}\\
$P_\mu(\mathbf z;q)$, $(\cdot,\cdot)_{q,n}$, $v_\nu(q)$ & Hall--Littlewood polynomials, finite inner product, norm & \S\ref{sec:hall-littlewood}\\
$B_\lambda$, $T_\lambda$, $D_\lambda$ & cell weights $q^{j-1}t^{i-1}$; their product; cotangent factor & \S\ref{symbg}\\
$\Ht_\lambda$, $\Delta_f$, $\nabla$ & modified Macdonald polynomial; $\Delta_f\Ht_\lambda=f[B_\lambda]\Ht_\lambda$; $\nabla=\Delta_{e_n}$ & \S\ref{symbg}\\
$E_\mu$ & $e_\mu[X/(1-t)]=\int a_\mu\PP$ & \eqref{basis}\\
$\chi_f(\mu,\nu)$, $\bar\chi_f(\mu,\nu)$ & characters of $P_\mu\otimes P_\nu\otimes\OO(-1)\otimes f[B]$; reduced version & \eqref{eq:chi}\\
$H_{m,n}$ & Hikita polynomial & \eqref{eq:rational-shuffle-definition}\\
\midrule
\multicolumn{3}{@{}l}{\emph{Affine permutations}}\\
$W=W_n$, $[w(1),\ldots,w(n)]$ & extended affine symmetric group; window & \S\ref{windows}\\
$\ell(w)$, $d(w)$ & length (inversions in one period); degree $\frac1n\sum(w(i)-i)$ & \S\ref{windows}\\
$\rho$, $s_i$, $t_a$ & rotation $i\mapsto i+1$; simple reflections; translations & \S\ref{windows}\\
$W_+$ & windows with positive entries & \S\ref{sec:intro-hecke}\\
$\lfloor m\rfloor_\nu$, $S_\nu$ & first element of the $\nu$-block of $m$; Young subgroup & \S\ref{sec:intro-Q}\\
${}^\nu W$, ${}^\nu W_+$, ${}^\nu W^\mu_+$ & shortest coset and double coset representatives & \S\ref{windows}\\
$w\sqsupseteq_\nu v$ & $w(i)\ge\lfloor v(i)\rfloor_\nu$ for $1\le i\le n$ & \S\ref{sec:intro-Q}\\
$\ex_\nu(v,w)$ & number of free echelon coordinates & \eqref{ex-definition}\\
$\Adm(\omega_j)$ & admissible set; support of $e_j(Y)$ & \S\ref{heckebg}\\
$W_+^\circ$, $\PF$ & windows with $v(n)\le n$; parking windows & \S\ref{punctual}\\
\midrule
\multicolumn{3}{@{}l}{\emph{Hecke algebra}}\\
$\cH$, $T_w$, $[T_w]h$ & affine Hecke algebra, $(T_s-q^{-1})(T_s+1)=0$; coefficient of $T_w$ & \S\ref{heckebg}\\
$Y_i$, $f(Y)$ & Bernstein elements; central element for symmetric $f$ & \S\ref{heckebg}\\
$\Hp$ & span of $T_w$, $w\in W_+$; functions supported on $G_+$ & \S\ref{heckebg}\\
$\chi_0$, $\tau$ & trivial character $\chi_0(T_w)=q^{-\ell(w)}$; standard trace & \S\ref{heckebg}\\
$a_\mu$, $b_\mu$, $c_\mu$ & trivial and sign idempotents; $c_\mu=\vol(P_\mu)$ & \S\ref{heckebg}\\
$\cQ_x$, $\Phi$ & degree-$n$ symmetric function, $\Phi(T_x)=q^{-\ell(x)}\cQ_x$ & \S\ref{sec:intro-Q}--\ref{sec:intro-main}\\
$\mathcal E_\alpha$, $N(\alpha)$ & nonsymmetric Hall--Littlewood polynomial; its normalization & \S\ref{poly-pieri}\\
\midrule
\multicolumn{3}{@{}l}{\emph{Lattices and counts}}\\
$Q$, $q$ & size of the residue field; $q=Q^{-1}$ & \S\ref{sec:lattices}\\
$\OO$, $F$, $G$, $K$, $K_1$, $G_+$ & $\fq[[z]]$, $\fq((z))$, $\mathrm{GL}_n(F)$, $\mathrm{GL}_n(\OO)$, $1+z\Mat_n(\OO)$, $G\cap\Mat_n(\OO)$ & \S\ref{sec:lattices}\\
$E$, $V$, $\goodbar X$ & $\Mat_n(\OO)$; $\OO^n/z\OO^n$; reduction of $X$ modulo $z$ & \S\ref{sec:lattices}\\
$\chains_\nu$, $\chains_\nu^+$, $d(L_\bullet)$ & periodic chains of type $\nu$; those with $L_0\supseteq\OO^n$; colength & \S\ref{sec:intro-pointwise}\\
$\Lstd$, $P_\nu$, $I$, $\mathcal S_\nu$ & standard chain; its stabilizer; Iwahori subgroup; elements preserving $\Lstd$ & \S\ref{sec:lattices}\\
$\wt_f(L_\bullet,M_\bullet)$ & weight of a pair of chains & Def.~\ref{def:weight}\\
$\PP_f(X)$, $\PP(X)$ & weighted count of compatible pairs; $\PP=\PP_1$ & \eqref{eq:chain-sum}\\
$C_X(L_0)$, $\PP_f^\circ$ & core; primitive count & \S\ref{sec:cores}\\
$F(A)$, $F_\nu(A)$ & flag vector; number of $A$-stable flags of type $\nu$ & \eqref{eq:flag-vector}\\
$\Av_{\rm fib}$, $\mathcal B_f$, $\mathcal B_f^\circ$ & fiberwise average; averaged counts & \eqref{eq:residual-average}\\
$S_{L_\bullet,M_\bullet}$ & incidence module $\{X:XL_\bullet\subseteq M_\bullet\}$ & \eqref{eq:incidence-lattice}\\
$\mathcal L(A)$, $B_L$ & lifts of $A$; socle of $L/\OO^n$, as a subspace of $V$ & \S\ref{sec:fixed-lattice}\\
$M_L$, $D_L$ & $\Hom_\OO(L,\OO^n)$; $zM_L$ & \S\ref{sec:fixed-lattice}\\
$\pi_{X,L}$ & $k\mapsto k^{-1}Xk+D_L$ on $K_1$ & L.~\ref{lem:fixed-lattice}\\
$\mathcal T$ & core operator on flag functions & L.~\ref{lem:primitive-plethysm}\\
$D_f$ & pointwise operator, $\PP_f=D_f\PP$ & Prop.~\ref{existence}\\
$w_J$ & the element of $\Adm(\omega_1)$ moving each element of $J+n\Z$ to the next & L.~\ref{lem:e1Y}\\
$J(g)$ & indices of singular diagonal blocks of $\bar g$ & \S\ref{sec:first-delta}\\
$\Omega$, $\Omega_{\mathbf r}$, $\mathbf r$, $R$, $s$, $\mathbf d$ & support of $e_1(Y)*a_\mu$; its strata; nil profile and its statistics & \S\ref{sec:first-delta}\\
\bottomrule
\end{longtable}
\end{center}

\bibliographystyle{amsplain}
\bibliography{refs}

\end{document}